\documentclass[11pt,leqno,a4paper]{amsart}
\usepackage[T1]{fontenc}
\usepackage{lmodern,amssymb,mathtools}
\usepackage[width=158mm,height=231mm,headheight=14pt,headsep=16pt,centering]{geometry}
\usepackage[expansion=false]{microtype}
\usepackage[loadonly]{enumitem}
\newlist{introquestions}{enumerate}{1}
\setlist[introquestions,1]{label=\textup{(\arabic*)},align=left,
  labelindent=0pt,leftmargin=*,labelsep=.55em,
  topsep=.45\baselineskip,itemsep=.2\baselineskip,
  parsep=0pt,partopsep=0pt}
\usepackage{xcolor}
\usepackage{tikz}
\definecolor{navy}{RGB}{24,57,93}
\usepackage[colorlinks=true,linkcolor=navy,citecolor=navy,urlcolor=navy,
  bookmarksnumbered=true,bookmarksdepth=2,pdfdisplaydoctitle=true,
  pdftitle={Maximal averages over variable plane disks and quantitative rectifiability}]{hyperref}
\newcommand{\R}{\mathbb R}
\newcommand{\C}{\mathbb C}
\newcommand{\Z}{\mathbb Z}

\newcommand{\one}{\mathbf 1}
\newcommand{\Lip}{\operatorname{Lip}}

\newcommand{\eps}{\varepsilon}
\newcommand{\HS}[1]{\lVert #1\rVert_{\mathrm{HS}}}
\newcommand{\supnorm}[1]{\lvert\!\lvert\!\lvert #1\rvert\!\rvert\!\rvert}

\newcommand{\HH}{\mathcal H}

\newtheorem{theorem}{Theorem}[section]
\newtheorem{proposition}[theorem]{Proposition}
\newtheorem{corollary}[theorem]{Corollary}
\newtheorem{lemma}[theorem]{Lemma}
\theoremstyle{definition}
\newtheorem{definition}[theorem]{Definition}
\newtheorem{introdef}[theorem]{Definition}

\newtheorem{remark}[theorem]{Remark}

\numberwithin{equation}{section}
\allowdisplaybreaks[1]
\newcommand{\smin}{\sigma_{\min}}
\newcommand{\diam}{\operatorname{diam}}
\newcommand{\dist}{\operatorname{dist}}

\newcommand{\Dg}{\mathcal D}
\newcommand{\Vol}{\mathcal H^k_\infty}
\newcommand{\Sspace}{\mathcal S}
\newcommand{\K}{\mathbb F}
\newcommand{\Quat}{\mathbb H}

\newcommand{\fracOn}[2]{\langle #1\rangle_{#2}}
\newcommand{\RowDens}{\mathsf R}
\newcommand{\ColDens}{\mathsf C}
\newcommand{\BandDens}{\mathsf D}
\newcommand{\FiberDens}{\mathsf V}
\newcommand{\CellDens}{\mathsf W}

\newcommand{\CenterImage}{\mathsf S}
\newcommand{\DiskImage}{\mathsf L}

\title[Variable plane disks and quantitative rectifiability]{Maximal averages over variable plane disks\\ and quantitative rectifiability}
\date{}
\hypersetup{pdfauthor={Xiaochun Li and Lingxiao Zhang}}
\newtagform{navy}{\color{navy}(}{)}
\usetagform{navy}
\begin{document}

\author{Xiaochun Li}
\address{
Department of Mathematics\\
University of Illinois at Urbana-Champaign\\
Urbana, IL, 61801, USA}
\email{xcli@illinois.edu}

\author{Lingxiao Zhang}
\address{
Center for Applied Mathematics, KL-AAGDM\\
Tianjin University\\
Tianjin, 300072, P.R. China}
\email{lingxiaoz@tju.edu.cn}


\begin{abstract}
We prove a local $L^2$ maximal inequality for averages over
$m$-dimensional disks in $\R^{m+d}$, $m\ge d\ge1$, under geometric
hypotheses on the planes containing the disks. For Lipschitz fields
satisfying these hypotheses in graph coordinates, the sharp range
of intrinsic radii is $r\Lip(P)\le1$, where $P(x)$ is the orthogonal
projection onto the plane at $x$. For real, complex and quaternionic
hyperplanes, Lipschitz continuity alone suffices. The maximal
inequality implies almost everywhere differentiation of locally
square-integrable functions.

We prove a packing estimate for transverse intersections of a fixed
disk with a family of smaller disks. In higher codimension the
difference of two distinct slopes may fail to have full rank, or its
least singular value may be arbitrarily small compared with its norm.
We give two criteria for estimating the contribution of these
exceptional intersections. One uses a characterization of uniform
rectifiability by the Carleson energy of a nonnegative kernel, together
with lower bounds on the sizes of certain projections. The other
uses affine approximation along each disk. In codimension one we
obtain another proof of Long's maximal inequalities for planar vector
fields and real hyperplanes.
\end{abstract}

\maketitle
\vspace{-1.2\baselineskip}
\tableofcontents
\vspace{-1.1\baselineskip}

\section{Introduction}\label{sec:main}

Zygmund asked whether one can recover a function almost everywhere
by averaging it over shrinking line segments whose directions are
prescribed by a Lipschitz vector field. For locally square-integrable
functions, a standard density argument shows that it suffices to
establish an $L^2$ bound for the associated local maximal operator.
Long \cite{Long} proved such a bound for line segments in $\R^2$
and obtained the analogous result for disks in real hyperplanes
in $\R^n$.

We study disks in $m$-planes in $\R^{m+d}$, where $m\ge d\ge1$.
We give two sufficient geometric conditions for the local $L^2$
maximal inequality (Theorems~\ref{thm:disk} and~\ref{thm:full}).
Under the chart hypotheses of Theorem~\ref{thm:real}, we obtain
the sharp range $r\Lip(P)\le1$ for disks of radius $r$ measured
in the plane itself. Here $P(x)$ is the orthogonal projection
onto the plane at $x$. In particular, for every $n\ge2$, this
bound holds for all Lipschitz fields of complex hyperplanes in
$\C^n$ and quaternionic hyperplanes in $\Quat^n$
(Corollary~\ref{thm:hyperplanes}).

A difficulty peculiar to higher codimensions arises when we consider
the intersection of two disks. Locally, we may represent the
$m$-planes as graphs of linear maps from $\R^m$ to $\R^d$, which
we call their \emph{slopes}. In codimension one, every nonzero
difference of slopes is surjective. In higher codimensions, however,
a nonzero difference of slopes may have rank less than $d$. Even
when it has full rank, its least singular value can be arbitrarily
small compared with its norm.

A key ingredient in our approach is a new packing argument for transverse intersections of disks. A natural starting point, as in Long's planar argument \cite{Long}, is to order the two intersecting disks by radius and fix the larger one. The two arguments differ, however, in the treatment of the smaller disks. Long's argument relies on two spatial tests \cite[Lemma 4.1]{Long}, one at the centers of the smaller disks and the other along the fixed disk. Our approach is to study the geometry of the entire family of transverse intersections. At a fixed angular scale, we use a dyadic partition of the larger disk to sum over the radii of the smaller disks. To sum over angular scales, we assign weights to the smaller disks and estimate the contributions of the corresponding tubes. This leads to a packing estimate in arbitrary codimension, which holds even when the planes containing the larger disks are chosen independently of the given field (Theorem~\ref{thm:inc}). The distinction between the two approaches is already apparent in the planar case. In Section~\ref{sec:example} we construct an example in which both of Long's spatial tests are arbitrarily large while the densities in our packing argument are arbitrarily small.

The study of exceptional intersections leads to a question of
independent interest in geometric measure theory. We introduce
a nonnegative kernel associated with a map $V:\R^k\to\R^n$
by comparing the average of $V$ on a line segment with the
average of its values at the endpoints. Under a diameter
condition on a single dyadic grid, we prove that the closure
of the graph of $V$ is uniformly rectifiable if and only if
the kernel has finite Carleson energy, or equivalently,
defines a bounded operator on $L^2$
(Theorem~\ref{thm:geometry}). For the application to disk
averages, we introduce an additional term in the kernel
to account for the separation of projected slopes. 

\subsection*{From lines to planes}
In the planar problem, one of the difficulties is to estimate how
often the direction of the vector field along a segment is close to
its direction at the center. Bourgain \cite{Bourgain} proved a local
maximal theorem for analytic vector fields using power decay of
angular sublevel measures. Zhang \cite[Theorem 1.2]{Zhang} obtained
a local $L^2$ bound under logarithmic decay of order greater than two.
Long \cite[Theorem 1.1]{Long} allows the slope to be merely Borel
measurable in the horizontal variable and uniformly Lipschitz in
the vertical variable. In particular, the slope may agree with its
value at the center on a set of positive length.

For the planar Hilbert transform
localized to a single frequency annulus, Lacey and Li \cite{LL06}
proved a weak $L^2$ estimate and strong $L^p$ estimates for $p>2$
for the associated maximal operator taken over all directions. In their memoir
\cite[Conjecture 1.2]{LL10} they formulated the local weak $(2,2)$
maximal inequality for positive segment averages along a Lipschitz
field. They also proved a weak $L^2$ bound for a Lipschitz Kakeya
maximal function \cite[Theorem 1.10]{LL10}. Its rectangles are
selected according to the fraction of their area where the field
points along the rectangle within its angular tolerance. Bateman
\cite{Bateman} obtained nearly sharp $L^2$ estimates for a restricted
rectangular maximal operator for one-variable fields.

For Lipschitz fields of $m$-planes in $\R^n$, De Pauw
\cite[Theorem 8.4]{DePauw} proved that the upper density of a Borel
set along the prescribed planes is at least $2^{-n}$ at almost every
point of the set. For measurable real hyperplane fields, Bakas,
Di Plinio, Parissis and Roncal \cite[Theorem 7.1]{BDPR} proved
differentiation by disk averages for functions in the Besov space $B^s_{p,1}$ with $s>0$
and $2\le p<\infty$.
Long \cite[Proposition 7.1]{Long} showed that the local
$L^p$ maximal inequality for $m$-planes in $\R^{m+d}$
is equivalent to the corresponding inequality for lines
in $\R^{d+1}$. In codimension one, this reduces the problem for disks in hyperplanes to that for line segments in $\mathbb{R}^2$. In higher codimensions, however, the
resulting line problem remains considerably more difficult.
Our approach exploits the geometry of the entire disk.
For instance, for complex lines in $\C^2$, we can take
advantage of both real parameters of the disk.

\subsection*{Disk averages}
Write $x=(a,b)\in\R^m\times\R^d$, where $m\ge d\ge1$.
We use $|\cdot|$ for the Euclidean norm and for Lebesgue measure,
writing $|E|_j$ when the dimension of the measure needs to be specified.
A cube $Q\subset\R^j$ of side length $\ell_Q$ has measure
$|Q|=\ell_Q^j$. We write $\omega_m$ for the volume of the unit
ball in $\R^m$.

Let $U:\R^{m+d}\to\R^{d\times m}$ be a Borel field of real matrices.
At $x$ we keep the slope $U(x)$ fixed and parametrize the plane
through $x$ by
\[
 X_x(t)=(a+t,b+U(x)t),\qquad t\in\R^m.
\]

\begin{samepage}
\noindent
We define the disk average by
\begin{equation}\label{eq:graph}
 \mathcal A_r f(x)=\frac{1}{\omega_m r^m}\int_{|t|<r} f(X_x(t))\,dt.
\end{equation}
The associated local maximal operator is defined by
\begin{equation}\label{eq:graphmax}
 M_\eps^U f(x)=\sup_{0<r\le\eps} \mathcal A_r(|f|)(x).
\end{equation}
Here $r$ is the radius in the horizontal variables and $\eps>0$
is the upper bound on the radii in the supremum. For differentiation
we let $\eps\downarrow0$.
\end{samepage}

For a linear map $D$ we write $D^*$ for its adjoint and
$\|D\|=\sup_{|t|=1}|Dt|$ for its operator norm.
We assume that $U$ is uniformly Lipschitz in the vertical variable,
\begin{equation}\label{eq:vertical}
 \|U(a,b)-U(a,b')\|\le L|b-b'|.
\end{equation}
No regularity in $a$ is assumed in \eqref{eq:vertical}.

\subsection*{The intersection equation}
Let the disks centered at $x=(a,b)$ and $z=(c,e)$ have
radii $h$ and $k$, respectively, with $h\ge k$. Following
the terminology of Section~\ref{sec:inc}, we call them
the \emph{long disk} and the \emph{short disk}, respectively.
Suppose that the two disks intersect at a point $y$. Then there
exist $t,s\in\R^m$, with $|t|<h$ and $|s|<k$, such that
\[
 y=X_x(t)=X_z(s),
\]
or equivalently,
\[
 a+t=c+s,\qquad b+U(x)t=e+U(z)s.
\]
The first identity gives $t=c-a+s$. Substituting this into the
second identity yields
\begin{equation}\label{eq:contact}
 e-b-U(x)(c-a)=-Ds,\qquad D=U(z)-U(x).
\end{equation}

When $D=0$, we have $U(x)=U(z)$, so the two affine planes have
the same direction. Moreover, \eqref{eq:contact} gives
\[
 e-b=U(x)(c-a),
\]
which means that $z=X_x(c-a)$ lies on the plane through $x$.
Thus the two planes coincide. The contribution of such intersections
can be estimated directly in Section~\ref{sec:transfer}.

Suppose now that $D\ne0$. In estimating the contribution of such
intersections, we fix the long disk and the horizontal coordinate
$c$ of the short center $z=(c,e)$. We would like to make a change
of variables from $d$ of the coordinates of $s$ to the $d$
coordinates of $e$, keeping the remaining $m-d$ coordinates fixed.
This leads us to solve \eqref{eq:contact} for $d$ of the coordinates
of $s$, which requires that $D$ have rank $d$.

Full rank alone, however, does not suffice. To control the change
of variables uniformly, we need to choose a $d\times d$ submatrix
$D_I$ of $D$ such that
\begin{equation}\label{eq:minor-target}
 \|D_I^{-1}\|\lesssim\frac{1}{\|D\|}.
\end{equation}
\begin{introdef}[Least singular value and transversality]\label{def:transversality}
The least singular value of $D\in\R^{d\times m}$~is
\begin{equation}\label{eq:least-singular-value}
 \abovedisplayskip=\abovedisplayshortskip
 \belowdisplayskip=\belowdisplayshortskip
 \smin(D)=\min_{\substack{\xi\in\R^d\\ |\xi|=1}}|D^*\xi|.
\end{equation}
For $0<\kappa\le1$, we call the intersection of two disks with
slopes $V_1,V_2\in\R^{d\times m}$ \emph{$\kappa$-transverse} if
\begin{equation}\label{eq:kappa-transversality}
 \smin(V_1-V_2)\ge\kappa\|V_1-V_2\|>0.
\end{equation}
A family of intersections is \emph{uniformly transverse} if there
exists a single $\kappa\in(0,1]$ for which every intersection in the
family is $\kappa$-transverse.
\end{introdef}

For a single pair of intersecting disks, such a $\kappa$ exists if
and only if $\operatorname{rank}(V_1-V_2)=d$, in which case any
$0<\kappa\le\smin(V_1-V_2)/\|V_1-V_2\|$ suffices. In each estimate
we fix $\kappa$ independently of the pair of slopes $(V_1,V_2)$ and
write \emph{transverse} for \emph{$\kappa$-transverse}.
In \eqref{eq:contact} the short and long disks have slopes $U(z)$
and $U(x)$, respectively. In Section~\ref{sec:inc} we allow the
long disk to have an arbitrary slope, while the short disk still
has slope $U(z)$.

Suppose now that the intersection in \eqref{eq:contact} is
$\kappa$-transverse.
For each $I\subset\{1,\ldots,m\}$ with $|I|=d$, let $D_I$ denote
the $d\times d$ submatrix of $D$ consisting of the columns indexed
by $I$. By the Cauchy--Binet formula,
\[
 \sum_{|I|=d}|\det D_I|^2
 =\det(DD^*)\ge\smin(D)^{2d}
 \ge\kappa^{2d}\|D\|^{2d}.
\]
Consequently, there exists an $I$ such that
\[
 |\det D_I|\ge\binom{m}{d}^{-1/2}\kappa^d\|D\|^d.
\]
Since the absolute value of the determinant is the product of the
singular values and each singular value of $D_I$ is bounded above
by $\|D\|$, we obtain
\[
 \smin(D_I)\ge\frac{|\det D_I|}{\|D\|^{d-1}}
 \gtrsim_\kappa\|D\|.
\]
It follows that
\[
 \|D_I^{-1}\|=\frac{1}{\smin(D_I)}
 \lesssim_\kappa\frac{1}{\|D\|},
\]
as desired.

For the same $\kappa$, we call the intersection of two disks with
slopes $V_1,V_2$ \emph{exceptional} if
\begin{equation}\label{eq:exceptional-intersection}
 \smin(V_1-V_2)<\kappa\|V_1-V_2\|.
\end{equation}
This strict inequality excludes the case $V_1=V_2$.

Two questions remain.
\begin{introquestions}
\item For a fixed long disk, how can we sum the contributions of
transverse intersections, first over the radii of the short disks
for which $\|D\|$ lies in a fixed dyadic interval, and then over
all such intervals?
\item Which geometric conditions allow us to control the exceptional
intersections?
\end{introquestions}
\noindent
The proof of Theorem~\ref{thm:inc} answers the first question. To answer the
second, we give two sufficient conditions. The first is based on
the theory of uniform rectifiability of David and Semmes \cite{DS}.
The second concerns how well the slope field can be approximated
by an affine map along each disk (see Section~\ref{sec:full}).

For real, complex and quaternionic hyperplanes, the second question
does not arise. Indeed, in orthonormal coordinates over $\R$, $\C$
or $\Quat$, respectively, every difference of slopes $D$ satisfies
$DD^*=\|D\|^2 I_d$, where $d$ is the real codimension. Thus every
intersection with $D\ne0$ is transverse with $\kappa=1$.

For comparison, consider a field of real two-planes in
$\R^2\times\R^2$ with slope
\[
 U(a,b)=
 \begin{pmatrix} u&-\psi(a,b)\\ \psi(a,b)&v(u)\end{pmatrix},
 \qquad u=a_1 ,
\]
where $v$ and $\psi$ are real-valued. If $\psi=0$ and two distinct
values of $u$ give the same value of $v$, the corresponding slopes
differ by a matrix of rank one. Injectivity of $v$ alone does not
prevent this. Take $\psi(a,b)=u$ and write $\Delta u,\Delta v$ for
the differences at the two centers. Then
$\det D=\Delta u(\Delta u+\Delta v)$. For $v(u)=-u$, every pair
with $\Delta u\ne0$ gives a rank-one difference. Thus even for a
straight graph the direction of the graph matters.

\subsection{Carleson energy and uniform rectifiability}

We consider slopes of the form
\[
 V(u)+T,\qquad u\in\R^k,\quad T\in\Sspace,
\]
where $\Sspace$ is a linear subspace of $\R^{d\times m}$.
In estimating the contribution of exceptional intersections, we
shall need a lower bound for
\[
 \smin(V(u)-V(v)+T)
\]
which holds uniformly in $T\in\Sspace$. For each unit vector
$\xi\in\R^d$, the vectors $T^*\xi$, as $T$ varies in $\Sspace$,
form a linear subspace of $\R^m$. This observation suggests
considering the orthogonal projections introduced below.

Let $1\le k\le m$ and let $V:\R^k\to\R^{d\times m}$ be Borel.
To measure distances on the graph of $V$, we regard a matrix
$D=(D_{ij})$ as a point of $\R^{dm}$. Its Euclidean length is
the Hilbert--Schmidt norm
\begin{equation}\label{eq:hs-norm}
 \HS{D}=\left(\sum_{i=1}^d\sum_{j=1}^m |D_{ij}|^2\right)^{1/2},
 \qquad \|D\|\le\HS{D}\le\sqrt d\,\|D\|.
\end{equation}
We use the operator norm for transversality and for
\eqref{eq:vertical}, and the Hilbert--Schmidt norm for distances
on the graph.

Let $\Dg$ be the ordinary grid of half-open dyadic cubes in $\R^k$.
We assume that for some $D_0\ge1$,
\begin{equation}\label{eq:onegrid}
 \diam V(Q)=\sup_{u,v\in Q}\HS{V(u)-V(v)}
              \le D_0\ell_Q,\qquad \forall Q\in\Dg.
\end{equation}
The choice of a single grid is important. For example, a step
function with a jump across $\{u_1=0\}$ and constant on each of the
two half-spaces $\{u_1<0\}$ and $\{u_1\ge0\}$ satisfies
\eqref{eq:onegrid}.

Put $G(u)=(u,V(u))$ and $E=\overline{G(\R^k)}$. Let $\mu$ be
the pushforward of Lebesgue measure under $G$, given by
\begin{equation}\label{eq:pushforward}
 \mu=G_\#du,\qquad \mu(F)=|G^{-1}(F)|_k
 \quad\text{for every Borel set }F\subset E.
\end{equation}

We assume that there exists $\lambda>0$ such that
\begin{equation}\label{eq:free}
 \smin(T)\ge\lambda\|T\|,
 \qquad\text{for all }T\in\Sspace.
\end{equation}
We allow $\Sspace=\{0\}$. For a linear subspace $F$ let $P_F$
denote orthogonal projection onto $F$.

\begin{introdef}[Projected slopes and their separation]\label{def:projections}
For each unit vector $\xi\in\R^d$, put
\begin{equation}\label{eq:projected-slopes}
 L_\xi=\{T^*\xi:T\in\Sspace\},\qquad
 \Phi_\xi(u)=P_{L_\xi^\perp} V(u)^*\xi.
\end{equation}
For $u,v\in\R^k$, we define the minimum separation
of the projected slopes by
\begin{equation}\label{eq:minimum-separation}
 q(u,v)=\min_{|\xi|=1}|\Phi_\xi(u)-\Phi_\xi(v)|.
\end{equation}
\end{introdef}

By \eqref{eq:free}, the map $T\mapsto T^*\xi$ is injective on
$\Sspace$ for every unit $\xi$. The images of a fixed basis of
$\Sspace$ therefore give a basis of $L_\xi$ that varies continuously
with $\xi$. The projection $P_{L_\xi^\perp}$ is continuous in $\xi$,
so the minimum defining $q$ is attained. For each fixed $\xi$,
\[
 \inf_{T\in\Sspace}|(V(u)-V(v)+T)^*\xi|
 =\dist\big((V(u)-V(v))^*\xi,L_\xi\big)
 =|\Phi_\xi(u)-\Phi_\xi(v)|.
\]
Taking the infimum over $\xi$ and interchanging the two infima gives
\begin{equation}\label{eq:quot}
 q(u,v)=\inf_{T\in\Sspace}\smin(V(u)-V(v)+T).
\end{equation}

For instance, if $\Sspace=\{0\}$, then $q(u,v)$ is just the least
singular value of $V(u)-V(v)$.

\begin{introdef}[The two positive kernels]\label{def:kernels}
For distinct $u,v\in\R^k$, let $r=|u-v|$,
\mbox{$D(u,v)=V(v)-V(u)$}, and
\begin{equation}\label{eq:trap}
 R(u,v)=\int_0^1 V((1-t)u+tv)\,dt-\tfrac12(V(u)+V(v)),
\end{equation}
\[
 \rho(u,v)^4=(r^2+\HS{D(u,v)}^2)^2+r^2\HS{R(u,v)}^2.
\]
For $c>0$ and $s_+=\max(s,0)$, define
\begin{equation}\label{eq:kernel}
 K_V(u,v)=\frac{r^2\HS{R(u,v)}^2}{\rho(u,v)^{k+4}},\qquad
 K_{V,c}(u,v)=K_V(u,v)+\frac{(c-q(u,v)/r)_+^2}{r^k}.
\end{equation}
Set both kernels equal to zero on the diagonal.
\end{introdef}

Each segment meets only finitely many unit dyadic cubes, so
\eqref{eq:onegrid} makes the integral in \eqref{eq:trap} well defined.
The matrix $R(u,v)$ is the mean of the difference between $V$ on the
segment and its affine interpolant at the endpoints. In particular,
$K_V(u,v)=0$ whenever $V$ is affine on $[u,v]$. The extra term in
$K_{V,c}$ is positive precisely when some unit $\xi$ satisfies
$|\Phi_\xi(u)-\Phi_\xi(v)|<c|u-v|$.

\begin{introdef}[Carleson energy]\label{def:energy}
For a nonnegative kernel $K$ on $\R^k\times\R^k$, define
\begin{equation}\label{eq:carleson-energy}
 \mathfrak E(K):=\sup_Q\frac{1}{|Q|}\int_Q\int_Q K(u,v)\,du\,dv,
\end{equation}
where the supremum is over all cubes $Q\subset\R^k$.
\end{introdef}

We say that $K$ is bounded on $L^p$ if the operators
\[
 f\longmapsto \int_{|u-v|>\delta} K(u,v)f(v)\,dv,
 \qquad \delta>0,
\]
are uniformly bounded on $L^p$. By positivity and monotone
convergence this is equivalent to the same estimate for the full
integral on nonnegative functions. For $1<p<\infty$, testing
against $\one_Q$ in both variables gives
$\mathfrak E(K)\le\|K\|_{L^p\to L^p}$.

For the kernel $K_V$, testing on cubes already suffices to
establish $L^2$ boundedness under \eqref{eq:onegrid}.
In fact, the finiteness of its Carleson energy characterizes
the uniform rectifiability of $E$. This characterization holds
for maps taking values in a Euclidean space of arbitrary
dimension. For matrix-valued maps, the finiteness of the
Carleson energy of $K_{V,c}$ for some $c>0$ characterizes
uniform rectifiability together with the projection condition
\eqref{eq:bigproj}. For the definition of uniform
rectifiability, see Definition~\ref{def:ur}.

\begin{theorem}[Positive kernels and projections]\label{thm:geometry}
Assume \eqref{eq:onegrid}. The following three assertions are equivalent.
\begin{enumerate}
\item $E$ is uniformly $k$-rectifiable.
\item $\mathfrak E(K_V)<\infty$.
\item $K_V$ defines a bounded operator on $L^2(du)$.
\end{enumerate}
This equivalence holds more generally for
$V:\R^k\to\R^n$ with arbitrary $n\ge1$.
For matrix-valued $V$ and a subspace $\Sspace$ satisfying
\eqref{eq:free}, the following four assertions are equivalent.
\begin{enumerate}
\item[\textup{(a)}] $E$ is uniformly $k$-rectifiable and there exists
$\eta>0$ such that for every cube $Q\subset\R^k$ and every unit
vector $\xi\in\R^d$,
\begin{equation}\label{eq:bigproj}
 \Vol(\Phi_\xi(Q))\ge\eta |Q|.
\end{equation}
Here $\Vol(F)$ denotes the $k$-dimensional
Hausdorff content of $F$, defined as the infimum of
$\sum_i(\diam F_i)^k$ over all countable covers of $F$
by arbitrary sets $F_i\subset\R^m$.
\item[\textup{(b)}] Every cube $Q\subset\R^k$ contains a measurable set
$F\subset Q$ with $|F|\ge\theta|Q|$ such that for all $u,v\in F$,
\begin{equation}\label{eq:bp}
 \HS{V(u)-V(v)}\le A |u-v|,\qquad q(u,v)\ge b_0|u-v|,
\end{equation}
where $\theta,b_0>0$ and $A<\infty$ are independent of $Q$.
\item[\textup{(c)}] $\mathfrak E(K_{V,c})<\infty$ for some $c>0$.
\item[\textup{(d)}] $K_{V,c}$ is bounded on $L^2(du)$ for some $c>0$.
\end{enumerate}
Both sets of equivalences are quantitative. In \textup{(3)} and
\textup{(d)} one may replace $L^2(du)$ by $L^p(du)$ for some,
or equivalently every, $1<p<\infty$. In passing from \textup{(c)}
to \textup{(d)}, one may have to decrease $c$.
\end{theorem}

Notice that in \textup{(a)} the projection condition is imposed
separately for each unit vector $\xi$, whereas in \textup{(b)} the
same set $F$ works for all $\xi$. In particular, by \eqref{eq:quot},
\[
 \smin(V(u)-V(v)+T)\ge b_0|u-v|
\]
for all $u,v\in F$ and all $T\in\Sspace$.

The projection condition \eqref{eq:bigproj}
implies $k+\dim\Sspace\le m$. Indeed,
$\Phi_\xi(Q)\subset L_\xi^\perp$, and by \eqref{eq:free},
$\dim L_\xi^\perp=m-\dim\Sspace$. If this dimension
were less than $k$, then $\Vol(\Phi_\xi(Q))$ would vanish.

Let us return to the example of real two-planes in $\R^4$
to see why we need the additional term in $K_{V,c}$. Taking
$\psi(a,b)=u$ and $v(u)=-u$, we may write
\[
 V(u)=u\begin{pmatrix}1&-1\\1&-1\end{pmatrix},
 \qquad \Sspace=\{0\}.
\]
Since $V$ is affine, $K_V\equiv0$. On the other hand,
$V(u)-V(v)$ has rank one whenever $u\ne v$. Hence
$q(u,v)=0$ and $K_{V,c}(u,v)=c^2/|u-v|$. Consequently,
\[
 \mathfrak E(K_V)=0,\qquad
 \mathfrak E(K_{V,c})=\infty\quad\text{for every }c>0.
\]

\subsection{The disk theorem}
\begin{introdef}[Noncollapsing maps]\label{def:noncollapsing}
A Lipschitz map $\pi:\R^m\to\R^k$ is \emph{noncollapsing} if
there exists $\nu>0$ such that
\begin{equation}\label{eq:noncol}
 |\pi(B(a,r))|_k\ge\nu r^k, \qquad \forall a\in\R^m,\quad \forall r>0.
\end{equation}
\end{introdef}

The projection onto the first $k$ coordinates is an
example. We impose no restriction on the number of
preimages of a point under $\pi$. This is the Euclidean
target case of the condition in \cite[Section 9]{DSmap}.

We now apply Theorem~\ref{thm:geometry} to maximal averages over
disks in variable planes. We allow the parameter $u$ to depend on
the horizontal coordinate $a$ through a noncollapsing map $\pi$.
The representation of $U$ below is required only on the set
$\Omega$ on which we estimate the maximal function.

\begin{theorem}[Disk averages]\label{thm:disk}
Let $U$ satisfy \eqref{eq:vertical} on $\R^{m+d}$. Suppose that on
a Borel set $\Omega\subset\R^{m+d}$ we have
\begin{equation}\label{eq:model}
 U(a,b)=V(\pi(a))+S(a,b),\qquad S(a,b)\in\Sspace ,
\end{equation}
where \eqref{eq:free} and \eqref{eq:onegrid} hold,
$\pi$ is noncollapsing in the sense of
Definition~\ref{def:noncollapsing}, and $V$ satisfies
one of \textup{(a)}--\textup{(d)} of
Theorem~\ref{thm:geometry}. We also allow $k=0$. In that case
$U(x)=V_0+S(x)$ on $\Omega$ for a constant matrix $V_0$, and only
\eqref{eq:free} is required of the representation.
For every $\eps>0$ with $\eps L\le1$,
\begin{equation}\label{eq:main}
             \|\one_\Omega M_\eps^U f\|_2\le C\|f\|_2 .
\end{equation}
Here $\one_\Omega$ is the indicator of $\Omega$, and $\|f\|_p$
denotes the $L^p$ norm with respect to Lebesgue measure.
The constant is independent of $\eps$ and depends only on the
dimensions, $\lambda$, the quantitative bounds for $\pi$ and the
geometric hypotheses on $V$. If $L=0$ the same bound holds for
$M_\infty^U$, the supremum over all finite radii.

In particular, let $f\in L^2_{\rm loc}(\R^{m+d})$ and put
$g_x(y)=|f(y)-f(x)|$. Then
\begin{equation}\label{eq:graph-differentiation}
  \lim_{\eps\downarrow0} (M_\eps^U g_x)(x)
      =\limsup_{r\downarrow0} (\mathcal A_r g_x)(x)=0
        \qquad\text{for almost every }x\in\Omega .
\end{equation}
\end{theorem}

Proposition~\ref{prop:transfer} gives a more general criterion
involving only pairs of disks that meet. Section~\ref{sec:full}
gives our second criterion, based on affine approximation
of the slope field along each disk.

\subsection{Intrinsic disks and hyperplanes}
For each center $x\in\R^{m+d}$, let $W_x$ be an
$m$-dimensional linear subspace of $\R^{m+d}$.
Write $P(x)$ for the orthogonal projection onto $W_x$
and $L_W=\Lip(P)$, measured in operator norm.

In \eqref{eq:graph}, the radius of a disk is measured
in the horizontal coordinates. We now measure the radius
in the plane itself. We call $(x+W_x)\cap B(x,r)$ the
\emph{intrinsic disk} of radius $r$ centered at $x$.
With $\HH^m$ denoting $m$-dimensional Hausdorff measure,
normalized to agree with Lebesgue measure on an
$m$-plane, we define
\begin{equation}\label{eq:intrinsic-averages}
 A_r^W f(x)=\frac{1}{\omega_m r^m}\int_{W_x\cap B(0,r)}
 f(x+v)\,d\HH^m(v),\qquad
 M_\eps^W f(x)=\sup_{0<r\le\eps} A_r^W(|f|)(x).
\end{equation}
The intrinsic disk has $\HH^m$-measure $\omega_m r^m$.

\begin{theorem}[Intrinsic disks in arbitrary codimension]\label{thm:real}
Let $m\ge d\ge1$ and let $x\mapsto W_x$ be a Lipschitz field of
real $m$-planes in $\R^{m+d}$. Suppose the centers are covered by
finitely many Borel sets. On each set suppose that in fixed orthogonal
coordinates the planes are graphs of slopes $U(x)$ with
$\|U(x)\|\le1$ satisfying \eqref{eq:model} with the geometric
hypotheses of Theorem~\ref{thm:disk}, including the option $k=0$.
Then for $2\le p\le\infty$,
\begin{equation}\label{eq:localintrinsic}
 \|M_\eps^W f\|_{L^p(\R^{m+d})}
 \le C_p\|f\|_{L^p(\R^{m+d})},
 \qquad \forall \eps>0 \text{ with } \eps L_W\le1 .
\end{equation}
The bound depends only on
$p$, the dimensions, the number of charts and the geometric constants
in Theorem~\ref{thm:disk}. For $f\in L^2_{\rm loc}(\R^{m+d})$
and $g_x(y)=|f(y)-f(x)|$ we have
\begin{equation}\label{eq:diffintrinsic}
 \lim_{\eps\downarrow0} (M_\eps^W g_x)(x)
   =\lim_{r\downarrow0} (A_r^W g_x)(x)=0
 \qquad\text{for almost every }x .
\end{equation}
\end{theorem}

For every $m\ge d\ge1$, the range $\eps L_W\le1$ is sharp even
for the weak type $(2,2)$ inequality (Remark~\ref{outer:sharpness}).

For real, complex and quaternionic hyperplanes we can take $k=0$
in every chart. In this case every difference of slopes within a
chart belongs to $\Sspace$, so every nonzero difference is
transverse by \eqref{eq:free}. Thus the proof of
Corollary~\ref{thm:hyperplanes} does not require the arguments of
Sections~\ref{sec:jumps}--\ref{sec:proj}.

\begin{corollary}[Real, complex and quaternionic hyperplanes]\label{thm:hyperplanes}
Let $\K\in\{\R,\C,\Quat\}$, $n\ge2$, $d=\dim_\R\K$ and
$m=d(n-1)$. Give $\K^n$ its Euclidean metric. For every Lipschitz
field of $\K$-hyperplanes in $\K^n$ and every $2\le p\le\infty$,
\begin{equation}\label{eq:hyperplane-maximal}
 \|M_\eps^W f\|_{L^p(\K^n)}
 \le C_{n,d,p}\|f\|_{L^p(\K^n)},
 \qquad \forall \eps>0 \text{ with } \eps L_W\le1 .
\end{equation}
In each of the three cases the radius bound is sharp even for
the weak type $(2,2)$ inequality.
The differentiation conclusion \eqref{eq:diffintrinsic} holds for
$f\in L^2_{\rm loc}(\K^n)$. Here a quaternionic hyperplane is a
right quaternionic subspace of quaternionic dimension $n-1$.
\end{corollary}

\begin{proof}[Proof of Theorem~\ref{thm:real}]
Fix one chart with center set $\Omega$. For unit horizontal
and vertical vectors $v,w$, respectively, observe that
$(v,U(x)v)\in W_x$ and $(-U(z)^*w,w)\in W_z^\perp$.
Since orthogonal projections are self-adjoint, we have
\begin{equation}\label{eq:graph-projection}
 \langle (P(x)-P(z))(v,U(x)v),(-U(z)^*w,w)\rangle
       =\langle (U(x)-U(z))v,w\rangle .
\end{equation}
The two graph vectors have length at most $\sqrt2$, so
$\|U(x)-U(z)\|\le2L_W|x-z|$. Extend the $md$ real entries from
$\Omega$ by the scalar Lipschitz extension formula. Bounding the
operator norm by the Hilbert--Schmidt norm gives \eqref{eq:vertical}
with $L\le2\sqrt{md}\,L_W$. The geometric assumptions are needed only at centers in
$\Omega$, where the restriction of the extension coincides
with $U$.

At each such center the parameter domain of the intrinsic disk is
$\{t:|t|^2+|U(x)t|^2<r^2\}$. It lies in the horizontal ball of
radius $r$, and the volume factor is
$\det(I+U(x)^*U(x))^{1/2}\le 2^{m/2}$. Consequently
$A_r^W(|f|)(x)\le2^{m/2} \mathcal A_r(|f|)(x)$.

Suppose $\eps L_W\le1$ and put $c_*=(2\sqrt{md})^{-1}$.
Since $c_*\eps L\le1$, Theorem~\ref{thm:disk} gives the required
$L^2$ bound on $\Omega$ for the supremum over $0<r\le c_*\eps$.
For $c_*\eps\le r\le\eps$, we have
\begin{equation}\label{eq:intrinsic-large}
 A_r^W(|f|)(x)\le c_*^{-m} A_\eps^W(|f|)(x).
\end{equation}
Proposition~\ref{outer:chart} bounds the last average in
$L^2(\Omega)$. Summing the squared bounds over the charts proves
\eqref{eq:localintrinsic} for $p=2$. The comparison with $\mathcal A_r$
applied to $|f-f(x)|$ gives \eqref{eq:diffintrinsic}.
Jensen's inequality applied to $|f|^{p/2}$
gives the remaining finite exponents. The $L^2$ bound applied to
indicators of null sets gives independence of representatives and
the $L^\infty$ conclusion.
\end{proof}

\begin{proof}[Proof of Corollary~\ref{thm:hyperplanes}]
A real $m$-plane $E$ is a $\K$-hyperplane if and only if
$(I-P_E)R_qP_E=0$ for every $q\in\K$, where $P_E$ denotes
the orthogonal projection onto $E$ and $R_q$ denotes right
multiplication by $q$. This is a closed condition in the
compact real Grassmannian $\operatorname{Gr}(m,\R^{m+d})$,
so the set of $\K$-hyperplanes is compact.

Since both $E$ and $E^\perp$ are invariant under right
multiplication, $P_E(zq)=(P_Ez)q$, so $P_E$ is right
$\K$-linear. Its restriction to any sufficiently nearby
$\K$-hyperplane is an isomorphism onto $E$. Thus nearby
$\K$-hyperplanes are graphs of $\K$-linear maps
$E\to E^\perp$. By compactness, we may choose a finite
cover by such charts with slopes of norm at most one.

In orthonormal $\K$-coordinates take $k=0$, $V_0=0$ and let
$\Sspace$ consist of all $\K$-linear rows $\K^{n-1}\to\K$.
For $T\in\Sspace$ write
\begin{equation}\label{eq:comparison-adjoint}
 Tz=\sum_{j=1}^{n-1} q_j z_j,\qquad
 T^*w=(\overline q_1 w,\ldots,\overline q_{n-1} w).
\end{equation}
The second formula gives the real Euclidean adjoint, as is seen
using $\langle z,z'\rangle_{\R}=\operatorname{Re}
\sum_j\overline z_j z'_j$. The order of the factors matters over
$\Quat$. Associativity and $q_j\overline q_j=|q_j|^2$ give
\begin{equation}\label{eq:comparison-product}
 TT^*w=\sum_j q_j(\overline q_j w)
       =\left(\sum_j |q_j|^2\right) w=\|T\|^2w .
\end{equation}
Hence $\smin(T)=\|T\|$ and \eqref{eq:free} holds with $\lambda=1$.
For $d=1$ this space of rows is the entire real matrix space
$\R^{1\times m}$. In all three cases, the hypotheses of
Theorem~\ref{thm:real} hold with $k=0$ in every chart.
The maximal inequality and differentiation follow from
Theorem~\ref{thm:real}. Remark~\ref{outer:sharpness} proves
sharpness in each of the three cases.
\end{proof}

\subsection{Outline of the proofs}
We first prove the local maximal inequality for small $\eps L$.
We restrict the radii to a finite dyadic sequence $h_i=2^{-i}\eps$,
$0\le i\le J$, and let $C_{h_i}$ denote the average over the
parameter cube of side $2h_i$ as in Section~\ref{sec:inc}.
By duality, it suffices to bound $\|w\|_2$ for
$w=\sum_i C_{h_i}^*g_i$, where $g_i\ge0$ are supported on
$\Omega$ and $\|\sum_i g_i\|_2\le1$.
Expanding $\|w\|_2^2$ and ordering the disks by radius as in
\eqref{eq:ord}, we divide the intersections into three classes.
Theorem~\ref{thm:inc} controls the transverse intersections,
and those with equal slopes are estimated directly. It remains
to control the exceptional intersections.

For the hyperplanes in Corollary~\ref{thm:hyperplanes}, there
are no exceptional intersections. Readers interested only in this
corollary may proceed directly to Section~\ref{sec:inc}, the
reduction \eqref{eq:reduce} and the case $k=0$ in
Section~\ref{sec:transfer}. The sharp radius is treated in
Subsection~\ref{sec:outer-transverse}.

Sections~\ref{sec:jumps} and~\ref{sec:chord} establish the connection
between uniform rectifiability and the Carleson energy of $K_V$.
In Section~\ref{sec:proj}, we show that each of the conditions
\textup{(a)}--\textup{(d)} of Theorem~\ref{thm:geometry} is equivalent
to the Carleson packing condition for the marked cubes
(Proposition~\ref{prop:codes}). In Proposition~\ref{prop:transfer},
we use this packing condition and the estimates for inverse images
in Lemma~\ref{lem:pull} to control the exceptional intersections.

To obtain the full range $\eps L\le1$, we reduce the estimate
for the remaining radii to an estimate for the largest disk.
The latter follows from the bounds for the reciprocal of the
vertical Jacobian in Subsection~\ref{sec:fullrange}.
The example in Subsection~\ref{sec:tent} shows that
Theorem~\ref{thm:disk} applies even when the range of $U$ cannot
be partitioned into finitely many sets on each of which all
nonzero differences have full rank. In
Subsections~\ref{sec:coupled} and~\ref{sec:coupled-example}, we
use the intersection condition to treat an example beyond the
hypotheses of Theorem~\ref{thm:disk}.

Section~\ref{sec:full} develops our second criterion for
controlling exceptional intersections. For each dyadic
radius $r$, we consider the centers $x=(a,b)$ at which
the slope field along the corresponding disk cannot be
approximated sufficiently well by an affine map.
As the example in Subsection~\ref{sec:fold} shows, the
horizontal projection of these centers may contain
the same open set for every sufficiently small $r$.
We therefore retain the vertical coordinate and count the exceptional
scales along each disk. A weighted Cauchy--Schwarz inequality and a
telescoping sum give the square estimate in Lemma~\ref{lem:cubic}.
This argument is
independent of the kernel characterization in
Theorem~\ref{thm:geometry}.

Passing to graph coordinates can increase the Lipschitz constant.
To obtain the sharp radius in Theorem~\ref{thm:real}, we estimate
the largest intrinsic disk directly. For $k=0$ we use
transversality in Subsection~\ref{sec:outer-transverse}. For $k\ge1$,
Subsection~\ref{sec:outer-parameter} combines this estimate for
transverse pairs with a sum over dyadic cubes in the parameter
space. Neither argument uses Long's spherical inequality.
In real codimensions one and two we also prove an estimate for
the largest disk for arbitrary Lipschitz fields, using a weighted
version of the spherical inequality in \cite[Section 7.2]{Long}.

\paragraph{\bf Notation and conventions.}
We write $A\lesssim B$ if $A\le C B$ with a constant depending
only on the fixed data in the statement, and $A\approx B$ if both
$A\lesssim B$ and $B\lesssim A$. For $1<p<\infty$ we write
$p'=p/(p-1)$. For a set $S$, we write $\overline{S}$ for its closure.

In a metric space $(M,\rho)$ we write $B(X,r)=\{Y\in M:\rho(X,Y)<r\}$
for the open ball of radius $r$ centered at $X$. We write $B_M(X,r)$
when we wish to specify the ambient space. For $\K\in\{\R,\C,\Quat\}$,
we equip $\K^n$ with the Euclidean metric of $\R^{dn}$, where
$d=\dim_\R\K$. If $x=(x_1,\ldots,x_n)\in\K^n$, we write
$|x|=(\sum_{i=1}^n |x_i|^2)^{1/2}$ and
$\supnorm{x}=\max_{1\le i\le n}|x_i|$.

We denote the Euclidean inner product of two vectors $u,v$ by
$\langle u,v\rangle$. For matrices $A,B\in\R^{d\times m}$, we write
\begin{equation}\label{eq:hs-inner-product}
 \abovedisplayskip=\abovedisplayshortskip
 \belowdisplayskip=\belowdisplayshortskip
 \langle A,B\rangle_{\mathrm{HS}}=\operatorname{tr}(A^*B)
 =\sum_{i=1}^d\sum_{j=1}^m A_{ij}B_{ij}.
\end{equation}
This is the Euclidean inner product on $\R^{dm}$ under the usual
identification of a matrix with its entries. The corresponding norm
is denoted by $\HS{A}$.

For a differentiable\phantomsection\label{notation:derivative} matrix-valued function $P:\R^n\to\R^{n\times n}$,
we denote its directional derivative in the direction $u\in\R^n$ by
\begin{equation}\label{eq:directional-derivative}
 (\partial_u P)(x)=\left.\frac{d}{ds}P(x+su)\right|_{s=0}.
\end{equation}
For $p\in\R^n$, the product $(\partial_u P)(x)p$ is understood as
matrix-vector multiplication. In particular,
\begin{equation}\label{eq:fixed-vector-derivative}
 (\partial_u P)(x)p
 =\left.\frac{d}{ds}\big(P(x+su)p\big)\right|_{s=0},
\end{equation}
where $p$ is held fixed.

Cubes are axis-parallel. We denote the center of a cube $Q$ by
$c_Q$ and its side length by $\ell_Q$. For $c>0$, $cQ$ denotes
the cube with center $c_Q$ and side length $c\ell_Q$. In sums
over dyadic subcubes of a cube $I$, we include $I$ itself.

For sets $A,B\subset\R^k$ and real numbers $a,b$, we write
\begin{equation}\label{eq:set-linear}
 aA+bB=\{au+bv:u\in A,\ v\in B\}.
\end{equation}
In particular, for $0\le t<1$, we write
\begin{equation}\label{eq:set-quotient}
 \frac{P-tB}{1-t}
 =\left\{\frac{z-tv}{1-t}:z\in P,\ v\in B\right\}.
\end{equation}
In such expressions, scalar multiplication is taken with respect
to the origin.

All functions are taken to be Borel measurable
representatives of their respective equivalence classes.
Since the averages are taken over lower-dimensional disks,
the choice of representatives requires some care. The maximal
inequalities below ensure that the resulting maximal functions
are independent of this choice almost everywhere. Moreover,
by approximating each radius from below by positive rational
numbers and applying the monotone convergence theorem, we may
restrict the supremum in the maximal operators to rational
radii. In particular, these maximal functions are measurable.

\section{Flatness and jumps on one grid}\label{sec:jumps}

Two points on opposite sides of a dyadic face may be arbitrarily
close. The bound \eqref{eq:onegrid} controls the oscillation of $V$
on each of the two cubes. Across the face it need not bound
$|V(u)-V(v)|$ in terms of $|u-v|$. If $u\in Q$ and $|u-v|\le\ell_Q$, then $v\in 5Q$. We therefore
measure the oscillation of $V$ on $5Q$ and call $Q$ a jump cube
when this oscillation is large compared with $\ell_Q$.

We prove that $E$ is uniformly rectifiable if and only if the jump
cubes satisfy a Carleson packing condition. We also prove that
$\mathfrak E(K_V)<\infty$ implies this condition. This gives
\textup{(2)}$\Rightarrow$\textup{(1)} in Theorem~\ref{thm:geometry}.
In Section~\ref{sec:chord} we use the same packing condition to prove
\textup{(1)}$\Rightarrow$\textup{(3)}. We use matrix notation in both
sections, although the proofs for $K_V$ apply to maps into any
Euclidean space.

\smallskip\noindent
\emph{Regularity of the graph.}
Recall that $V(u)$ is a $d\times m$ matrix. Identifying a matrix
with its $dm$ entries, we have
\begin{equation}\label{eq:graph-map}
             G(u)=(u,V(u))\in\R^k\times\R^{d\times m}
                         \simeq\R^{k+dm}.
\end{equation}
Let $E=\overline{G(\R^k)}$ and recall from \eqref{eq:pushforward}
that $\mu$ is the pushforward of Lebesgue measure under $G$.
For every $X\in E$ and $r>0$, we have
\[
                   \mu(B(X,r))\approx r^k.
\]
The upper bound follows by projecting onto $\R^k$. For the lower
bound, choose $u$ with $G(u)\in B(X,r/4)$ and let $Q$ be the
largest dyadic cube containing $u$ with
\[
                  \ell_Q\le\frac{r}{4(\sqrt k+D_0)}.
\]
By \eqref{eq:onegrid}, $\diam G(Q)\le(\sqrt k+D_0)\ell_Q\le r/4$.
Thus $G(Q)\subset B(X,r)$ and
$\mu(B(X,r))\ge\mu(G(Q))=|Q|\gtrsim r^k$.

It follows that $\mu$ is $k$-Ahlfors regular with support $E$ and
\[
                         \mu\approx\HH^k|_E.
\]
Indeed, for a Borel set $F\subset E$, the upper bound on the
measure of balls gives $\mu(F)\lesssim\HH^k(F)$ by covering $F$.
For the reverse inequality, fix an open set $U\supset F$ and
$\delta>0$. By the $5r$-covering lemma there are pairwise disjoint
balls $B_i=B(X_i,r_i)\subset U$, with $X_i\in F$ and
$r_i<\delta/10$, such that the balls $5B_i$ cover $F$. Writing
$\HH^k_\delta$ for Hausdorff measure at scale $\delta$, we obtain
from the lower bound on the measure of balls
\begin{equation}\label{eq:content-cover}
 \HH^k_\delta(F)\lesssim\sum_i r_i^k
 \lesssim\sum_i\mu(B_i)\le\mu(U).
\end{equation}
Letting $\delta\downarrow0$ and then taking the infimum over $U$
gives the desired inequality.

We use two characterizations of uniform rectifiability due to
David and Semmes \cite[Section 1, conditions (C6) and (C3)]{DS}.
By the preceding comparison, we may replace $\HH^k|_E$ by $\mu$
in both. The first uses big pieces of Lipschitz images.

\begin{definition}[Uniform rectifiability]\label{def:ur}
We say that $E$ is \emph{uniformly $k$-rectifiable} if there exist
constants $A<\infty$ and $\theta>0$ such that for every $X\in E$
and $r>0$ there is an $A$-Lipschitz map
$g:B_{\R^k}(0,r)\to\R^{k+dm}$ satisfying
\begin{equation}\label{eq:ur-image}
 \mu\big(B_{\R^{k+dm}}(X,r)\cap g(B_{\R^k}(0,r))\big)
          \ge\theta r^k.
\end{equation}
\end{definition}

The second characterization measures how well $E$ can be
approximated by affine $k$-planes. For $X\in E$ and $r>0$, set
\[
 \beta_1(X,r)=\inf_\Pi\frac{1}{r^{k+1}}
           \int_{B(X,r)}\dist(Y,\Pi)\,d\mu(Y),
\]
where $\Pi$ ranges over all affine $k$-planes in $\R^{k+dm}$.
By the theorem of David and Semmes, $E$ is uniformly rectifiable
if and only if
\begin{equation}\label{eq:dsbeta}
 \int_{B(X_0,h)}\int_0^h\beta_1(X,r)^2
           \,\frac{dr}{r}\,d\mu(X)\lesssim h^k
 \qquad (X_0\in E,\ h>0).
\end{equation}
We use this estimate here and again in Section~\ref{sec:chord}.

\begin{definition}[Jump cubes and the Carleson packing condition]\label{def:jump}
For $Q\in\Dg$, let $Q^*=5Q$, taken half-open, so that $Q^*$ is
the union of $5^k$ dyadic cubes of side length $\ell_Q$.
We call $Q$ a \emph{jump cube} if
\begin{equation}\label{eq:jump-threshold}
 \diam V(Q^*)>M\ell_Q,\qquad M=1000k(D_0+1).
\end{equation}
We denote by $\mathcal J$ the family of all jump cubes.

A family of nonnegative weights $\{w_Q\}_{Q\in\Dg}$ satisfies the
\emph{Carleson packing condition} if
\begin{equation}\label{eq:packing}
 \sum_{\substack{Q\in\Dg\\ Q\subset I}}w_Q|Q|\lesssim |I|
 \qquad (I\in\Dg).
\end{equation}
We say that a family $\mathcal F\subset\Dg$ satisfies the
Carleson packing condition, or simply that $\mathcal F$
\emph{packs}, if
\begin{equation}\label{eq:packing-family}
 \sum_{\substack{Q\in\mathcal F\\Q\subset I}}|Q|
                    \lesssim |I|\qquad (I\in\Dg).
\end{equation}
\end{definition}

\begin{proposition}[Packing of jump cubes]\label{prop:jump}
Assume \eqref{eq:onegrid}. Then $E$ is uniformly rectifiable if
and only if
\begin{equation}\label{eq:jump-family}
 \sum_{\substack{Q\in\mathcal J\\ Q\subset I}}|Q|
       \lesssim |I| \qquad (I\in\Dg).
\end{equation}
Moreover, this packing estimate holds whenever $\mathfrak E(K_V)<\infty$.
\end{proposition}

\begin{proof}
\emph{Associating a face with a jump cube.}
Let $e_1,\ldots,e_k$ denote the standard basis vectors of $\R^k$.
By a \emph{face} of a dyadic cube $P=\prod_{j=1}^k[a_j,a_j+s)$
we mean one of the $2k$ sets
\[
 \overline P\cap\{y:y_i=a_i\}
 \qquad\text{or}\qquad
 \overline P\cap\{y:y_i=a_i+s\},
 \qquad 1\le i\le k.
\]
We call two distinct dyadic cubes of the same side length
\emph{adjacent} if their closures intersect in a common face.
Suppose that the common face $\gamma$ lies in the hyperplane
$\{y:y_i=a\}$ perpendicular to $e_i$. We denote the two cubes
by $P^-$ and $P^+$, with $i$th coordinate intervals $[a-s,a)$
and $[a,a+s)$, respectively. Their other coordinate
intervals agree, and
\[
                 \gamma=\overline{P^-}\cap\overline{P^+}.
\]
We call $s$ the scale of $\gamma$. When $k=1$, a face is a single
point. In this case we distinguish faces of different scales even
when they consist of the same point.

Let $Q\in\mathcal J$ have side length $s$. Choose $u,v\in Q^*$
such that $\HS{V(u)-V(v)}>Ms$. By \eqref{eq:onegrid}, $u$ and $v$
belong to distinct dyadic cubes of side length $s$. Join these
cubes by a chain $Q_0,\ldots,Q_n$ of adjacent dyadic cubes of side
length $s$ in $Q^*$, with $u\in Q_0$ and $v\in Q_n$. Moving in
one coordinate direction at a time, we cross at most four faces
in each direction because $Q^*=5Q$. Thus we may take $n\le4k$.

Choose $z_j\in Q_j$ with $z_0=u$ and $z_n=v$. Since
\[
 Ms<\HS{V(u)-V(v)}
       \le\sum_{j=1}^n\HS{V(z_j)-V(z_{j-1})},
\]
there is a $j$ for which $\HS{V(z_j)-V(z_{j-1})}>Ms/(4k)$.
Denote the two cubes $Q_{j-1}$ and $Q_j$ by $P_s^-$ and $P_s^+$
according to the convention above. By \eqref{eq:onegrid}, the
oscillation of $V$ on each of them is at most $D_0s$. Hence
\begin{equation}\label{eq:opposite-jump}
 \HS{V(y^+)-V(y^-)}>\left(\frac{M}{4k}-2D_0\right)s
 \qquad\text{for all }y^\pm\in P_s^\pm.
\end{equation}

Let $\gamma=\overline{P_s^-}\cap\overline{P_s^+}$ and suppose
that $\gamma$ is perpendicular to $e_i$. Choose
$x=(x_1,\ldots,x_k)$ in the relative interior of $\gamma$ so that
$x_j$ is not a dyadic rational for any $j\ne i$. This is possible
since the dyadic rationals form a countable set. When $k=1$, we
take $x$ to be the only point of $\gamma$.

For $h=2^{-n}s$, $n\ge0$, let $P_h^\pm$ be the dyadic subcubes
of $P_s^\pm$ of side length $h$ whose closures contain $x$.
Since $x_i\in s\Z\subset h\Z$, their $i$th coordinate intervals
are $[x_i-h,x_i)$ and $[x_i,x_i+h)$, respectively. For $j\ne i$,
$x_j$ lies in the interior of a unique dyadic interval of length
$h$. Thus $P_h^-$ and $P_h^+$ are uniquely determined, and $x$
lies in the relative interior of their common face. In particular,
\[
                x\pm ae_i\in P_h^\pm\qquad (0<a<h).
\]

We claim that the one-sided limits
\begin{equation}\label{eq:side-limits}
                   V^\pm(x)=\lim_{a\downarrow0}V(x\pm ae_i)
\end{equation}
exist. Indeed, for each choice of sign and $0<a,b<h$, the points
$x\pm ae_i$ and $x\pm be_i$ belong to the same cube $P_h^\pm$.
By \eqref{eq:onegrid},
\[
              \HS{V(x\pm ae_i)-V(x\pm be_i)}\le D_0h.
\]
Since $h$ can be arbitrarily small, the existence of both limits
follows from the Cauchy criterion. Also, for $y\in P_h^\pm$ and
$0<a<h$, we have
\[
                   \HS{V(y)-V(x\pm ae_i)}\le D_0h.
\]
Letting $a\downarrow0$, we obtain
\begin{equation}\label{eq:jump-traces}
             \HS{V(y)-V^\pm(x)}\le D_0h,\qquad y\in P_h^\pm.
\end{equation}
The same estimate holds at every dyadic scale $h>s$ for which
$x_i\in h\Z$, with $P_h^\pm$ denoting the two cubes of side length
$h$ whose closures contain $x$.

Set $J=\HS{V^+(x)-V^-(x)}$. For $0<a<s$, we have $x\pm ae_i\in
P_s^\pm$, and hence
\begin{equation}\label{eq:shifted-jump}
 \HS{V(x+ae_i)-V(x-ae_i)}>\left(\frac{M}{4k}-2D_0\right)s.
\end{equation}
Letting $a\downarrow0$ and recalling the choice of $M$, we get
\[
                 J\ge\left(\frac{M}{4k}-2D_0\right)s>4D_0s.
\]
Let $t$ be the largest dyadic number such that $2D_0t\le J$. Then
\[
                         2D_0t\le J<4D_0t,
\]
so $t>s$.

We claim that $x_i\in t\Z$. Otherwise, since $x_j\notin t\Z$ for
$j\ne i$, $x$ would lie in the interior of a dyadic cube $P$ of
side length $t$. For sufficiently small $a>0$, both $x+ae_i$ and
$x-ae_i$ would belong to $P$. By \eqref{eq:onegrid},
\[
       \HS{V(x+ae_i)-V(x-ae_i)}\le\diam V(P)\le D_0t.
\]
Letting $a\downarrow0$ gives $J\le D_0t$, a contradiction.

The dyadic ancestors $P_t^-$ and $P_t^+$ of $P_s^-$ and $P_s^+$
have the same coordinate intervals in the directions $e_j$, $j\ne i$.
Since $x_i\in t\Z$, their $i$th coordinate intervals are
$[x_i-t,x_i)$ and $[x_i,x_i+t)$, respectively. Thus the two
ancestors are distinct and share a face $\Gamma$ of scale $t$, with
\[
 \gamma=\overline{P_s^-}\cap\overline{P_s^+}
 \subseteq\overline{P_t^-}\cap\overline{P_t^+}=\Gamma.
\]
We assign $Q$ to this face and write $\Gamma(Q)=\Gamma$,
$t_\Gamma=t$ and $S_\Gamma^\pm=P_t^\pm$.

Several jump cubes may be assigned to the same face. For each
distinct $\Gamma$, fix one such cube and denote the point $x$
chosen for it by $x_\Gamma$. Set
\[
 V_\Gamma^\pm=V^\pm(x_\Gamma),\qquad
 J_\Gamma=\HS{V_\Gamma^+-V_\Gamma^-}.
\]
By the choice of $t_\Gamma$,
\begin{equation}\label{eq:jump-scale}
                     2D_0t_\Gamma\le J_\Gamma<4D_0t_\Gamma.
\end{equation}
Since the $i$th coordinate of $x_\Gamma$ belongs to $t_\Gamma\Z$,
\eqref{eq:jump-traces} holds at $x_\Gamma$ for every dyadic
$h\le t_\Gamma$. In particular,
\[
       \HS{V(y)-V_\Gamma^\pm}\le D_0t_\Gamma
                           \qquad (y\in S_\Gamma^\pm).
\]

\smallskip\noindent
\emph{Counting the jump cubes.}
Fix a face $\Gamma$ of scale $t$. We first show that
\[
       \sum_{\substack{Q\in\mathcal J\\\Gamma(Q)=\Gamma}}|Q|
                    \lesssim_k t^k.
\]
For a jump cube $Q$ of side length $s$ assigned to $\Gamma$, we
have $s<t$, and the original face $\gamma$ is one of the
$(t/s)^{k-1}$ dyadic subfaces of $\Gamma$ of scale $s$.

Fix such a subface $\gamma$ perpendicular to $e_i$. Both cubes
$P_s^-$ and $P_s^+$ sharing $\gamma$ must lie in $Q^*$. In each
direction $e_j$ with $j\ne i$, their common coordinate interval
can occupy any one of the five intervals of length $s$ in the
corresponding subdivision of $Q^*$. In the direction $e_i$, there
are four possible positions for their two consecutive intervals.
These choices determine $Q^*$ and hence $Q$. It follows that
\[
 \sum_{\substack{Q\in\mathcal J,\ \ell_Q=s\\\Gamma(Q)=\Gamma}}|Q|
 \le 4\cdot5^{k-1}\left(\frac ts\right)^{k-1}s^k
 =4\cdot5^{k-1}t^{k-1}s.
\]
Summing over $s=2^{-n}t$, $n\ge1$, gives
\begin{equation}\label{eq:face-sum}
 \sum_{\substack{Q\in\mathcal J\\\Gamma(Q)=\Gamma}}|Q|
 \le 4\cdot5^{k-1}t^{k-1}\sum_{n\ge1}2^{-n}t\lesssim_k t^k.
\end{equation}

Fix $I\in\Dg$ and consider the jump cubes $Q\subset I$. We treat
the faces with $t_\Gamma>\ell_I$ separately, since $t_\Gamma^k$
may be much larger than $|I|$. As $t_\Gamma\Z\subset\ell_I\Z$,
each such face lies in a hyperplane of the form
\[
 H_{i,m}=\{y\in\R^k:y_i=m\ell_I\},
 \qquad 1\le i\le k,\quad m\in\Z.
\]
The relative interior of the original face $\gamma$ lies in
$Q^*\subset5I$, so this hyperplane meets $5I$. For each $i$, the
hyperplanes $H_{i,m}$ are spaced $\ell_I$ apart. Hence at most
six of them meet $5I$, giving at most $6k$ hyperplanes in all.

Fix one such hyperplane and a dyadic scale $s\le\ell_I$.
Since $Q\subset I$, there are at most $(\ell_I/s)^{k-1}$ choices
for its coordinate intervals in the directions $e_j$, $j\ne i$.
If its $i$th coordinate interval is $[b,b+s)$, the corresponding
interval of $Q^*$ is $[b-2s,b+3s)$. Since $P_s^-$ and $P_s^+$
both lie in $Q^*$ and share a face in $H_{i,m}$, we have
\[
                   m\ell_I\in\{b-s,b,b+s,b+2s\}.
\]
Thus at most $4(\ell_I/s)^{k-1}$ cubes $Q$ of side length $s$
can be assigned to faces in this hyperplane, regardless of the
scale $t_\Gamma$. Summing over the hyperplanes and the dyadic
scales $s$, we obtain
\[
 \sum_{\substack{Q\in\mathcal J,\ Q\subset I\\t_{\Gamma(Q)}>\ell_I}}|Q|
 \le 24k\sum_{s\le\ell_I}\left(\frac{\ell_I}{s}\right)^{k-1}s^k
 =24k\ell_I^{k-1}\sum_{s\le\ell_I}s\lesssim_k |I|.
\]

Let $\mathcal G_I$ consist of the distinct faces $\Gamma$ with
$t_\Gamma\le\ell_I$ to which at least one jump cube $Q\subset I$
is assigned. For each such face we have
\[
             S_\Gamma^-\cup S_\Gamma^+\subset7I.
\]
Indeed, the relative interior of the original face lies in
$Q^*\subset5I$. Choose a point $z$ in this relative interior.
For $y\in S_\Gamma^-\cup S_\Gamma^+$ we have
\[
 \supnorm{y-c_I}\le \supnorm{y-z}+\supnorm{z-c_I}
     < t_\Gamma+\tfrac52\ell_I\le\tfrac72\ell_I.
\]
This proves the inclusion.

Combining the count for the faces with $t_\Gamma>\ell_I$ and
the estimate for each face in $\mathcal G_I$, we obtain
\[
 \sum_{\substack{Q\in\mathcal J\\Q\subset I}} |Q|
       \lesssim |I|+\sum_{\Gamma\in\mathcal G_I}t_\Gamma^k.
\]
Thus both packing assertions reduce to proving
\begin{equation}\label{eq:face-packing}
                   \sum_{\Gamma\in\mathcal G_I}t_\Gamma^k
                   \lesssim |I|.
\end{equation}

We shall prove this estimate first under the assumption that $E$
is uniformly rectifiable and then under the assumption that
$\mathfrak E(K_V)<\infty$.

\smallskip\noindent
\emph{Uniform rectifiability implies the packing condition.}
Suppose that $E$ is uniformly rectifiable. We shall prove
\eqref{eq:face-packing} by showing that each face $\Gamma$
contributes at least a constant times $t_\Gamma^k$ to the
integral in \eqref{eq:dsbeta}. The graph over $S_\Gamma^+$
provides $k$ directions whose horizontal projections are linearly
independent. The two traces at $x_\Gamma$ give an additional,
purely vertical direction. By \eqref{eq:jump-scale}, this last
direction is represented by a vector of length comparable to
$t_\Gamma$. Thus no affine $k$-plane can approximate all these
points well at this scale.

Fix $\Gamma\in\mathcal G_I$ and abbreviate $t=t_\Gamma$,
$J=J_\Gamma$ and $S=S_\Gamma^+$. Choose $u_0,\ldots,u_k\in S$
with $u_j-u_0=(t/2)e_j$ for $1\le j\le k$, and set
\[
 Y_j=G(u_j),\qquad Z^\pm=(x_\Gamma,V_\Gamma^\pm),\qquad
 \nu=\frac{V_\Gamma^+-V_\Gamma^-}{J}.
\]
The points $Z^\pm$ belong to $E$ since $E$ is the closure of
the graph. Projecting in the vertical variable onto the line
spanned by $\nu$ preserves the jump and allows us to work in
$\R^{k+1}$. More precisely, let
\begin{equation}\label{eq:matrix-projection}
 P_\nu(u,W)=(u,\langle W,\nu\rangle_{\mathrm{HS}}).
\end{equation}
Then
\[
 P_\nu(Y_j-Y_0)=\left(\frac t2e_j,b_j\right),
 \qquad P_\nu(Z^+-Z^-)=(0,J),
\]
where $b_j=\langle V(u_j)-V(u_0),\nu\rangle_{\mathrm{HS}}$. Thus
\[
 \det\big(P_\nu(Y_1-Y_0),\ldots,P_\nu(Y_k-Y_0),P_\nu(Z^+-Z^-)\big)
 =\det\begin{pmatrix}
      (t/2)I_k&0\\
      b_1\ \cdots\ b_k&J
     \end{pmatrix}
   =\left(\frac t2\right)^k J\gtrsim t^{k+1}.
\]

We claim that for every affine $k$-plane $\Pi$, at least one of
the points $Y_0,\ldots,Y_k,Z^+,Z^-$ has distance at least
$\delta t$ from $\Pi$, for some fixed $\delta>0$.

Indeed, suppose that all these points lie within distance $\delta t$
of $\Pi$. Replace each point by its orthogonal projection onto $\Pi$.
The resulting difference vectors belong to the $k$-dimensional
linear space parallel to $\Pi$. Their images under $P_\nu$ are
therefore linearly dependent, so the corresponding determinant
vanishes. On the other hand, each column changes by at most
$2\delta t$, while all the columns have length $O(t)$ by
\eqref{eq:onegrid} and the bound $J<4D_0t$. Replacing the columns
one at a time and applying Hadamard's inequality, we see that the
determinant changes by at most $C'\delta t^{k+1}$. This contradicts
the preceding lower bound if $\delta$ is sufficiently small.

For $X\in G(S)$, \eqref{eq:onegrid}, \eqref{eq:jump-traces}
and \eqref{eq:jump-scale} place all the points $Y_j,Z^\pm$ in
$B(X,Ct/4)$ for a sufficiently large fixed $C$. Fix $Ct\le r<2Ct$
and let $Y$ be one of these points with $\dist(Y,\Pi)\ge\delta t$.
Then $B(Y,\delta t/2)\subset B(X,r)$. Every point in the smaller
ball has distance at least $\delta t/2$ from $\Pi$, so Ahlfors
regularity gives
\[
 \int_{B(X,r)}\dist(W,\Pi)\,d\mu(W)
 \ge\frac{\delta t}{2}\mu(B(Y,\delta t/2))
 \gtrsim t^{k+1}.
\]
Dividing by $r^{k+1}$ and taking the infimum over $\Pi$, we obtain
\begin{equation}\label{eq:face-beta}
          \beta_1(X,r)\gtrsim1,\qquad X\in G(S),\quad Ct\le r<2Ct.
\end{equation}

Since $\mu(G(S_\Gamma^+))=t_\Gamma^k$, squaring
\eqref{eq:face-beta} and integrating gives
\[
 t_\Gamma^k\lesssim\int_{G(S_\Gamma^+)}
               \int_{Ct_\Gamma}^{2Ct_\Gamma}
               \beta_1(X,r)^2\,\frac{dr}{r}\,d\mu(X).
\]
We now sum over $\Gamma\in\mathcal G_I$. At each scale, a dyadic
cube $S$ can occur as $S_\Gamma^+$ for at most $k$ distinct faces
$\Gamma$. Indeed, for each coordinate direction, only the lower
face of $S$ can occur with $S=S_\Gamma^+$. Moreover, distinct dyadic
cubes of the same side length have disjoint images under $G$.
Since the intervals $[Ct_\Gamma,2Ct_\Gamma)$ are disjoint at
different dyadic scales, the sets
\[
                 G(S_\Gamma^+)\times[Ct_\Gamma,2Ct_\Gamma)
\]
have overlap at most $k$.

Recalling that $S_\Gamma^+\subset7I$ and $t_\Gamma\le\ell_I$,
we obtain
\begin{equation}\label{eq:face-integral}
 \sum_{\Gamma\in\mathcal G_I}t_\Gamma^k
 \lesssim\int_{G(7I)}\int_0^{2C\ell_I}
          \beta_1(X,r)^2\,\frac{dr}{r}\,d\mu(X).
\end{equation}
The cube $7I$ need not be dyadic. To apply \eqref{eq:onegrid},
partition $7I$ into $7^k$ dyadic cubes $I_j$ of side length $\ell_I$.
On each of these cubes, \eqref{eq:onegrid} gives
\[
                   \diam G(I_j)\le(\sqrt k+D_0)\ell_I.
\]
Thus, choosing $X_j\in G(I_j)$, we have
$G(I_j)\subset B(X_j,2C\ell_I)$. It follows from \eqref{eq:face-integral} and \eqref{eq:dsbeta} that
\begin{equation}\label{eq:face-total}
 \sum_{\Gamma\in\mathcal G_I}t_\Gamma^k
 \lesssim\sum_{j=1}^{7^k}\int_{B(X_j,2C\ell_I)}\int_0^{2C\ell_I}
          \beta_1(X,r)^2\,\frac{dr}{r}\,d\mu(X)
 \lesssim\ell_I^k=|I|.
\end{equation}
This proves \eqref{eq:face-packing} and hence the packing of
$\mathcal J$ under the assumption of uniform rectifiability.

\smallskip\noindent
\emph{Finite Carleson energy implies the packing condition.}
Suppose that $\mathfrak E(K_V)<\infty$. To prove \eqref{eq:face-packing}
we construct pairwise disjoint products
$A_\Gamma\times B_\Gamma\subset S_\Gamma^-\times S_\Gamma^+$,
one for each $\Gamma\in\mathcal G_I$, on which the integral of
$K_V$ is $\gtrsim t_\Gamma^k$.

First consider the case in which $V$ takes constant values
$V^-$ and $V^+$ on the two sides of a hyperplane.
Let $u$ and $v$ lie on the negative and positive sides at distances
$a$ and $b$, respectively, from the hyperplane. Since the
fraction of the segment $[u,v]$ lying on the negative side is
$a/(a+b)$, we have by \eqref{eq:trap}
\[
 R(u,v)=\frac{a}{a+b}V^-+\frac{b}{a+b}V^+
              -\frac{V^-+V^+}{2}
 =\frac{b-a}{2(a+b)}(V^+-V^-).
\]
If the hyperplane bisects the segment, then $R(u,v)=0$ however
large the jump. If $b\ge3a$, then
\begin{equation}\label{eq:chord-step}
                          \HS{R(u,v)}\ge\frac14\HS{V^+-V^-}.
\end{equation}
For a general $V$, the trace estimate \eqref{eq:jump-traces}
allows us to make the same comparison on two sufficiently small
adjacent cubes, one in each of $S_\Gamma^-$ and $S_\Gamma^+$.

Fix $\Gamma\in\mathcal G_I$ perpendicular to $e_i$, and write
$x=x_\Gamma$, $t=t_\Gamma$ and $J=J_\Gamma$. Take $h=2^{-8}t$.
By \eqref{eq:jump-scale}, $2D_0h\le 2^{-8}J$. Since $x_i\in h\Z$,
the two cubes $P_h^\pm$ at $x$ lie in $S_\Gamma^\pm$,
respectively, and \eqref{eq:jump-traces} gives
\begin{equation}\label{eq:face-approx}
             \HS{V(y)-V_\Gamma^\pm}\le D_0h,\qquad y\in P_h^\pm.
\end{equation}

For $y\in P_h^-\cup P_h^+$, the orthogonal projection of $y$
onto the hyperplane $\{z:z_i=x_i\}$ belongs to $\Gamma$. Thus
\begin{equation}\label{eq:face-distance}
                   d(y)=\dist(y,\Gamma)=|y_i-x_i|.
\end{equation}
To obtain a large chord error, we choose $v$ at least three times
as far from $\Gamma$ as $u$. To separate the products at different
dyadic scales, we also restrict $\supnorm{u-v}$ to a narrow interval. Set
\[
 A_\Gamma=\{u\in P_h^-:h/8\le d(u)\le h/4\},\qquad
 B_\Gamma=\{v\in P_h^+:3h/4\le d(v)\le7h/8\}.
\]
For $(u,v)\in A_\Gamma\times B_\Gamma$, the fraction of the
segment $[u,v]$ lying on the negative side is
\[
                    \tau=\frac{d(u)}{d(u)+d(v)}\le\frac14.
\]
Write
\[
 V(y)=V_\Gamma^\pm+e(y),\qquad y\in P_h^\pm,
\]
where $\HS{e(y)}\le D_0h$. Since the entire segment $[u,v]$ lies
in $P_h^-\cup P_h^+$, the preceding computation for the piecewise
constant case gives
\begin{equation}\label{eq:chord-face}
 R(u,v)=\left(\frac12-\tau\right)
              (V_\Gamma^+-V_\Gamma^-)+\mathcal E,
\end{equation}
where
\[
 \mathcal E=\int_0^1 e((1-\theta)u+\theta v)\,d\theta
            -\frac{e(u)+e(v)}2.
\]
The integral and the endpoint average both have norm at most
$D_0h$, so $\HS{\mathcal E}\le2D_0h$. Since $\tau\le1/4$,
\begin{equation}\label{eq:jump-chord}
             \HS{R(u,v)}\ge\frac J4-2D_0h\ge\frac J8\gtrsim t.
\end{equation}

Since $u_i<x_i<v_i$, the definitions of $A_\Gamma$ and
$B_\Gamma$ give
\[
        \frac{7h}{8}\le |u_i-v_i|=d(u)+d(v)\le\frac{9h}{8}.
\]
Moreover, $P_h^-$ and $P_h^+$ have the same tangential coordinate
intervals of length $h$, so $|u_j-v_j|<h$ for $j\ne i$. Thus
\begin{equation}\label{eq:jump-distance}
                    \frac{7h}{8}\le \supnorm{u-v}\le\frac{9h}{8}.
\end{equation}
In particular, $r=|u-v|\approx h\approx t$.

The triangle inequality and the bounds for the errors in the
one-sided traces give
\[
 \HS{V(v)-V(u)}\le J+2D_0h\lesssim t,\qquad
 \HS{R(u,v)}\le\frac J2+2D_0h\lesssim t,
\]
where we used $J<4D_0t$. Consequently,
\[
 \rho(u,v)^4
 =\left(r^2+\HS{V(v)-V(u)}^2\right)^2+r^2\HS{R(u,v)}^2
 \lesssim t^4.
\]
Combining this estimate with \eqref{eq:jump-chord} and $r\approx t$,
we obtain from \eqref{eq:kernel}
\[
       K_V(u,v)=\frac{r^2\HS{R(u,v)}^2}{\rho(u,v)^{k+4}}
               \gtrsim\frac{t^4}{t^{k+4}}=t^{-k}.
\]
Since $|A_\Gamma|=|B_\Gamma|=h^k/8$ and $h=2^{-8}t$, it follows that
\begin{equation}\label{eq:jump-integral}
       \int_{A_\Gamma}\int_{B_\Gamma}K_V(u,v)\,dv\,du
       \gtrsim t^{-k}h^{2k}\gtrsim t^k.
\end{equation}

We claim that the products $A_\Gamma\times B_\Gamma$,
$\Gamma\in\mathcal G_I$, are pairwise disjoint. To see this, let
$\Gamma,\Gamma'\in\mathcal G_I$ and set
\[
             h=2^{-8}t_\Gamma,\qquad h'=2^{-8}t_{\Gamma'}.
\]
Suppose first that $t_\Gamma<t_{\Gamma'}$. Since the side lengths
are dyadic, $h'\ge2h$. Consequently,
\[
                         \frac{9h}{8}<\frac{7h'}8.
\]
By \eqref{eq:jump-distance}, the two products $A_\Gamma\times B_\Gamma$
and $A_{\Gamma'}\times B_{\Gamma'}$ are disjoint.

Suppose next that $t_\Gamma=t_{\Gamma'}=t$ and that the two products
have a common point $(u,v)$. Then
\[
 u\in S_\Gamma^-\cap S_{\Gamma'}^-,
 \qquad v\in S_\Gamma^+\cap S_{\Gamma'}^+.
\]
By the uniqueness of the dyadic cube of side length $t$ containing
a given point, we have
\[
 S_\Gamma^-=S_{\Gamma'}^-,\qquad S_\Gamma^+=S_{\Gamma'}^+.
\]
Their common faces therefore coincide, so $\Gamma=\Gamma'$.
This proves the claim.

Since $A_\Gamma\times B_\Gamma\subset7I\times7I$ for every
$\Gamma\in\mathcal G_I$, summing \eqref{eq:jump-integral} and
using the pairwise disjointness of these products, we obtain
\[
 \sum_{\Gamma\in\mathcal G_I}t_\Gamma^k
 \lesssim\sum_{\Gamma\in\mathcal G_I}
         \int_{A_\Gamma}\int_{B_\Gamma}K_V(u,v)\,dv\,du
 \le\int_{7I}\int_{7I}K_V(u,v)\,dv\,du
 \le\mathfrak E(K_V)|7I|\lesssim |I|.
\]
Definition~\ref{def:energy} applies to $7I$ even though $7I$ need
not be dyadic. This proves \eqref{eq:face-packing} and hence the
packing estimate for $\mathcal J$.

\smallskip\noindent
\emph{The converse implication.}
Assume that the jump cubes satisfy the packing condition. We seek
a large subset of each cube on which $V$ is Lipschitz. We give the
selection argument for any family $\mathcal M\subset\Dg$ with
packing constant $A$, since we shall also apply it to the marked
cubes in Section~\ref{sec:proj}.

Let $Q_s(u)$ be the dyadic cube of side length $s$ containing
$u$, where $s\in2^\Z$. Given any cube $I\subset\R^k$, we claim
that there is a Borel set $F\subset I$ with $|F|\gtrsim_{k,A}|I|$
such that
\begin{equation}\label{eq:selection-pair}
 u,v\in F,\qquad s/2<|u-v|\le s
 \quad\Longrightarrow\quad Q_s(u)\notin\mathcal M.
\end{equation}
If $u\in Q$ and $|u-v|\le\ell_Q$, then $v\in Q^*$. Thus it suffices
to make the diameter of $F\cap Q^*$ less than $\ell_Q/2$ for each
relevant $Q\in\mathcal M$. The packing condition bounds the average
number of such restrictions at a point of $I$.

For $u,v\in I$ with $s/2<|u-v|\le s$, the cube of side length $s$
containing $u$ meets $I$ and satisfies $s<2|u-v|\le2\sqrt k\,\ell_I$.
Thus we need only consider
\[
 \mathcal M_I=\{Q\in\mathcal M: Q\cap I\ne\varnothing,\
                             \ell_Q\le2\sqrt k\,\ell_I\}.
\]
Set $n(u)=\sum_{Q\in\mathcal M_I}\one_{Q^*}(u)$. Choose a dyadic
number $L$ with $2\sqrt k\,\ell_I\le L<4\sqrt k\,\ell_I$.
Even if $I$ is not dyadic, it meets at most $2^k$ dyadic cubes
$P$ of side length $L$. Every $Q\in\mathcal M_I$ is contained
in one of these cubes. Hence
\begin{equation}\label{eq:selection-count}
 \int_I n(u)\,du
 \le 5^k\sum_{Q\in\mathcal M_I}|Q|
 \le 5^k A\sum_P|P|
 \le C(k,A)|I|.
\end{equation}

Fix an integer $N>10\sqrt k$ depending only on $k$. For each
$Q\in\mathcal M_I$, partition $Q^*$ into $N^k$ congruent half-open
cubes. Each of these cubes has diameter
\[
                 \frac{5\sqrt k}{N}\ell_Q<\frac{\ell_Q}{2}.
\]
We select one subcube from each partition uniformly at random,
independently for different $Q$.

Let $(\Omega_I,\mathbb P)$ be the product probability space of
these choices. For an outcome $\omega\in\Omega_I$, denote the
subcube selected from $Q^*$ by $P_Q(\omega)$ and set
\[
 F(\omega)=I\setminus\bigcup_{Q\in\mathcal M_I}
                         \bigl(Q^*\setminus P_Q(\omega)\bigr).
\]
For each $\omega$, the set $F(\omega)$ is a Borel subset of $I$.
We estimate its expected measure. Set
\[
            X(\omega)=|F(\omega)|
                     =\int_I\one_{F(\omega)}(u)\,du.
\]
The integrand is jointly measurable in $(\omega,u)$, since
$\mathcal M_I$ is countable and $P_Q(\omega)$ takes only finitely
many values and depends only on the coordinate of $\omega$ indexed
by $Q$.

By \eqref{eq:selection-count}, $n(u)<\infty$ for almost every
$u\in I$. Fix such a point $u$. For each $Q\in\mathcal M_I$
with $u\in Q^*$, exactly one of the $N^k$ subcubes contains $u$.
The point $u$ belongs to $F(\omega)$ precisely when that subcube
is selected for each of the $n(u)$ such cubes $Q$. By independence,
\[
             \mathbb P\{\omega:u\in F(\omega)\}=N^{-kn(u)}.
\]
It follows from Tonelli's theorem that
\[
 \mathbb E[X]
 =\int_{\Omega_I}\int_I\one_{F(\omega)}(u)\,du\,d\mathbb P(\omega)
 =\int_I\mathbb P\{\omega:u\in F(\omega)\}\,du
   =\int_I N^{-kn(u)}\,du.
\]
The function $x\mapsto N^{-kx}$ is convex and decreasing. Applying
Jensen's inequality with respect to $du/|I|$ on $I$ and then
using \eqref{eq:selection-count}, we obtain
\[
 \mathbb E[X]\ge |I|N^{-\frac{k}{|I|}\int_I n(u)\,du}
              \ge |I|N^{-kC(k,A)}.
\]
We can therefore fix an outcome $\omega_0$ for which the set
$F=F(\omega_0)$ satisfies
\begin{equation}\label{eq:selection-size}
          |F|=X(\omega_0)\ge N^{-kC(k,A)}|I|
                         \gtrsim_{k,A}|I|.
\end{equation}
From now on write $P_Q=P_Q(\omega_0)$.

Let $u,v\in F$ be distinct and choose the dyadic scale $s$ with
$s/2<|u-v|\le s$. Set $Q=Q_s(u)$. Since
\[
 \supnorm{v-c_Q}\le \supnorm{v-u}+\supnorm{u-c_Q}
                  \le s+\frac{s}{2}<\frac{5s}{2},
\]
we have $v\in Q^*$.

Suppose that $Q\in\mathcal M$. Since $u\in Q\cap I$ and
$s<2|u-v|\le2\sqrt k\,\ell_I$, we have $Q\in\mathcal M_I$.
By the construction of $F$, the set
$Q^*\setminus P_Q$ has been removed from $I$. Thus
\[
                              F\cap Q^*\subset P_Q.
\]
Since $u,v\in F\cap Q^*$, it follows that
\[
             |u-v|\le\diam P_Q=\frac{5\sqrt k}{N}s<\frac{s}{2},
\]
a contradiction. This proves \eqref{eq:selection-pair}.

Now take $\mathcal M=\mathcal J$. For any distinct $u,v\in F$,
the cube $Q=Q_s(u)$ chosen above is not a jump cube. Since
$u,v\in Q^*$, Definition~\ref{def:jump} gives
\[
 \HS{V(u)-V(v)}\le\diam V(Q^*)\le Ms\le2M|u-v|.
\]
Thus
\begin{equation}\label{eq:selection-lip}
                          \Lip(V|_F)\le2M.
\end{equation}

To verify Definition~\ref{def:ur}, fix $X_0\in E$ and $r>0$. Choose
a dyadic cube $I$ as in the proof of Ahlfors regularity, so that
$\ell_I\approx r$ and $G(I)\subset B(X_0,r)$. By
\eqref{eq:selection-size} and \eqref{eq:selection-lip}, there is a
Borel set $F\subset I$ with $|F|\gtrsim|I|$ on which $V$ is
$2M$-Lipschitz.

By the McShane extension theorem, each coordinate of $V|_F$ extends
to a $2M$-Lipschitz function on $\R^k$. Let $\widetilde V$ be the
matrix of these extensions. Summing the squares of the $dm$
coordinate estimates gives
\[
          \widetilde V|_F=V|_F,\qquad \Lip(\widetilde V)\le2M\sqrt{dm},
\]
where we use the Hilbert--Schmidt norm on matrices.

Define
\[
 g(y)=\big(c_I+y,\widetilde V(c_I+y)\big),\qquad y\in B_{\R^k}(0,r).
\]
Then $g$ is Lipschitz with constant at most $\sqrt{1+4M^2dm}$.
Since $\ell_I\le r/(4(\sqrt k+D_0))$, we have $I\subset B(c_I,r)$,
and for every $u\in F$,
\[
                      g(u-c_I)=(u,\widetilde V(u))=G(u).
\]
Hence
\[
                  G(F)\subset B(X_0,r)\cap g(B_{\R^k}(0,r)).
\]
By \eqref{eq:pushforward} and the injectivity of $G$,
\[
 \mu\big(B(X_0,r)\cap g(B_{\R^k}(0,r))\big)
 \ge\mu(G(F))=|F|\gtrsim |I|\gtrsim r^k.
\]
The constants are independent of $X_0$ and $r$. Thus $E$ is
uniformly rectifiable.
\end{proof}

We shall use the following form of the Carleson embedding theorem
in Sections~\ref{sec:chord} and \ref{sec:proj} to sum products of
averages over dilates of cubes in a packing family.

\begin{lemma}[Carleson embedding]\label{lem:embedding}
Suppose that the nonnegative weights $\{w_Q\}_{Q\in\Dg}$ satisfy
\begin{equation}\label{eq:carleson-weights}
 \sum_{\substack{Q\in\Dg\\ Q\subset I}}w_Q|Q|\le A|I|
 \qquad (I\in\Dg).
\end{equation}
Then for every $1<p<\infty$, $C\ge1$ and $g\in L^p(\R^k)$,
\begin{equation}\label{eq:embed}
 \sum_{Q\in\Dg}w_Q|Q|
 \left(\frac{1}{|CQ|}\int_{CQ}|g(u)|\,du\right)^p
 \lesssim_{k,p} A\|g\|_p^p.
\end{equation}
The implicit constant is independent of $C$.
\end{lemma}

\begin{proof}
Let $M_{\rm HL}$ denote the uncentered Hardy--Littlewood maximal
operator over cubes. Since $Q\subset CQ$ for $C\ge1$,
\[
 \frac{1}{|CQ|}\int_{CQ}|g(u)|\,du
 \le\inf_{x\in Q} M_{\rm HL}g(x).
\]
It suffices to consider a finite sum. For $\lambda>0$, let
$\mathcal F_\lambda$ consist of those cubes in the sum for which
the average on the left exceeds $\lambda$. The maximal cubes in
$\mathcal F_\lambda$ are pairwise disjoint and are contained in
$\{M_{\rm HL}g>\lambda\}$. Applying the packing hypothesis to each
of them gives
\[
 \sum_{Q\in\mathcal F_\lambda}w_Q|Q|
 \le A|\{x:M_{\rm HL}g(x)>\lambda\}|.
\]
Integrating against $p\lambda^{p-1}\,d\lambda$ and using the $L^p$
boundedness of $M_{\rm HL}$, we obtain
\[
 \sum_Q w_Q|Q|\left(\frac{1}{|CQ|}\int_{CQ}|g(u)|\,du\right)^p
 \le A\|M_{\rm HL}g\|_p^p\lesssim_{k,p}A\|g\|_p^p.
\]
Monotone convergence gives \eqref{eq:embed}.
\end{proof}

\section{A positive operator from chord integrals}\label{sec:chord}

We prove \textup{(1)}$\Rightarrow$\textup{(3)} in
Theorem~\ref{thm:geometry}. In fact, if $E$ is uniformly rectifiable,
then $K_V$ is bounded on $L^p(du)$ for every $1<p<\infty$.

For every affine map $A:\R^k\to\R^{d\times m}$, we have
\[
           \int_0^1 A((1-t)u+tv)\,dt=\frac{A(u)+A(v)}2.
\]
Thus subtracting any affine map $A$ from $V$ leaves the chord
error $R(u,v)$ in \eqref{eq:trap} unchanged. We choose $A$ to
approximate $V$ on a cube containing the segment.

For a cube $P\subset\R^k$, which need not be dyadic, let
\begin{equation}\label{eq:affine-error}
 a_P=\frac{1}{\ell_P|P|}\min_A\int_P\HS{V(u)-A(u)}\,du,
\end{equation}
where the minimum is taken over all affine maps
$A:\R^k\to\R^{d\times m}$. Thus $a_P$ is the least mean error
of affine approximation on $P$, divided by $\ell_P$.

Any minimizing sequence is bounded in $L^1(P)$. Since the space of
affine maps is finite-dimensional, a subsequence converges to a minimizer.

For each $P$, fix a minimizer $A_P$ and write
$A_P(u)=A_P(0)+B_Pu$, where $B_P:\R^k\to\R^{d\times m}$ is
linear. Thus
\[
        a_P=\frac{1}{\ell_P|P|}\int_P\HS{V(u)-A_P(u)}\,du.
\]
We write
\[
                  \|B_P\|=\sup_{|h|=1}\HS{B_Ph}.
\]

\begin{lemma}[Affine approximation on cubes]\label{lem:affine}
\begin{subequations}\label{eq:affine-bounds}
Assume \eqref{eq:onegrid}. For every $Q\in\Dg$,
\begin{equation}\label{eq:affine-Q}
                         a_Q+\|B_Q\|\lesssim1.
\end{equation}
If $Q\in\Dg\setminus\mathcal J$, then
\begin{equation}\label{eq:affine-star}
                     a_{Q^*}+\|B_{Q^*}\|\lesssim1.
\end{equation}
If, in addition, $E$ is uniformly rectifiable, then for every
$I\in\Dg$,
\begin{equation}\label{eq:affine-packing}
 \sum_{\substack{Q\in\Dg\\Q\subset I}}a_Q^2|Q|
 +\sum_{\substack{Q\in\Dg\setminus\mathcal J\\Q\subset I}}
       a_{Q^*}^2|Q|\lesssim |I|.
\end{equation}
\end{subequations}
\end{lemma}

\begin{proof}
By \eqref{eq:onegrid}, $\diam V(Q)\le D_0\ell_Q$ for every
$Q\in\Dg$. If $Q\notin\mathcal J$, Definition~\ref{def:jump}
also gives
\[
             \diam V(Q^*)\le M\ell_Q=\frac M5\ell_{Q^*}.
\]
In what follows, we take $P=Q$ for any $Q\in\Dg$, or $P=Q^*$
when $Q\in\Dg\setminus\mathcal J$. In either case,
\begin{equation}\label{eq:good-diameter}
       \diam V(P)\le D_1\ell_P,\qquad D_1=\max\{D_0,M/5\}.
\end{equation}

\smallskip\noindent
\emph{A bound for the slope.}
For any affine map $A(u)=c+Bu$ and any constant matrix $w$, we have
\begin{equation}\label{eq:affine-slope}
 \ell_P\|B\|\le\frac{C(k)}{|P|}\int_P\HS{A(u)-w}\,du,
 \qquad C(k)=4\sqrt k.
\end{equation}
Indeed, if $u$ belongs to the lower half of $P$ in the $i$th
coordinate direction, set $u'=u+(\ell_P/2)e_i$. Then
\[
 \frac{\ell_P}{2}\HS{Be_i}
 =\HS{A(u')-A(u)}
 \le\HS{A(u')-w}+\HS{A(u)-w}.
\]
The translation $u\mapsto u'$ takes the lower half of $P$ onto
the upper half. Integrating over the lower half, we obtain
\[
         \frac{\ell_P|P|}{4}\HS{Be_i}\le\int_P\HS{A(u)-w}\,du.
\]
The assertion follows from $\|B\|\le\sqrt k\max_i\HS{Be_i}$.
The same estimate holds for scalar-valued affine functions.

Fix $u_0\in P$ and set $w=V(u_0)$. Taking the constant map $w$
in \eqref{eq:affine-error} gives
\[
           a_P\le\frac{1}{\ell_P|P|}\int_P\HS{V(u)-w}\,du\le D_1.
\]
Applying the slope estimate \eqref{eq:affine-slope} to $A_P$ and using the triangle
inequality, we get
\[
 \|B_P\|\le C(k) a_P+\frac{C(k)}{\ell_P|P|}\int_P\HS{V(u)-w}\,du
            \le 2C(k)D_1.
\]
This proves \eqref{eq:affine-Q} and \eqref{eq:affine-star}.

\smallskip\noindent
\emph{Comparison with an affine plane.}
Let $\Pi$ be an affine $k$-plane in $\R^k\times\R^{d\times m}$
and set
\[
              b=\frac{1}{\ell_P|P|}\int_P\dist(G(u),\Pi)\,du.
\]
We claim that $a_P\lesssim b$ uniformly in $\Pi$. If
$b\ge1/(2C(k))$, this follows from $a_P\le D_1$. Suppose then that
$b<1/(2C(k))$.

We first show that the projection of $\Pi$ onto the first factor
is all of $\R^k$. Otherwise the projection would be contained in
a hyperplane $\{v:\xi\cdot v=t\}$ with $|\xi|=1$. For every
$(v,W)\in\Pi$ we would have
\[
 |\xi\cdot u-t|=|\xi\cdot(u-v)|\le |u-v|\le |G(u)-(v,W)|.
\]
Taking the infimum over $(v,W)\in\Pi$ and applying the scalar
slope estimate \eqref{eq:affine-slope} to $u\mapsto\xi\cdot u$ with $w=t$, we would get
\[
       \ell_P\le\frac{C(k)}{|P|}\int_P|\xi\cdot u-t|\,du
       \le C(k)\ell_P b<\frac{\ell_P}{2},
\]
a contradiction.

Since $\Pi$ has dimension $k$, the projection of $\Pi$ onto
$\R^k$ is an affine isomorphism. Thus $\Pi$ is the graph of an
affine map $A(u)=c+Bu$. For $u\in P$, let $(v,A(v))$ be the
nearest point on $\Pi$ to $G(u)$. Since
\[
     \dist(G(u),\Pi)^2=|u-v|^2+\HS{V(u)-A(v)}^2,
\]
we have
\[
 \HS{V(u)-A(u)}
 \le\HS{V(u)-A(v)}+\|B\|\,|u-v|
 \le(1+\|B\|)\dist(G(u),\Pi).
\]
Set
\[
             e=\frac{1}{\ell_P|P|}\int_P\HS{V(u)-A(u)}\,du.
\]
Then $a_P\le e\le(1+\|B\|)b$. On the other hand, the slope
estimate \eqref{eq:affine-slope} applied to $A$ with $w=V(u_0)$ gives
\[
 \|B\|\le\frac{C(k)}{\ell_P|P|}
      \int_P\big(\HS{A(u)-V(u)}+\HS{V(u)-w}\big)\,du
      \le C(k)(e+D_1).
\]
Hence $e\le(1+C(k)D_1)b+C(k)be$. Since $C(k)b<1/2$, we conclude that
\begin{equation}\label{eq:affine-absorb}
                       a_P\le e\le2(1+C(k)D_1)b.
\end{equation}

\smallskip\noindent
\emph{The packing estimate.}
Suppose now that $E$ is uniformly rectifiable. Fix
$C>5(\sqrt k+D_1)$. For $X\in G(Q)$ and
$C\ell_Q\le r<2C\ell_Q$, we have $G(P)\subset B(X,r)$. Indeed,
$Q\subset P$ and
\[
       \diam G(P)\le(\sqrt k+D_1)\ell_P
                     \le 5(\sqrt k+D_1)\ell_Q<r.
\]
By the comparison just proved and the definition of $\mu$ in
\eqref{eq:pushforward}, for every affine $k$-plane $\Pi$,
\[
 a_P\lesssim\frac{1}{\ell_P^{k+1}}\int_P\dist(G(u),\Pi)\,du
 =\frac{1}{\ell_P^{k+1}}\int_{G(P)}\dist(Y,\Pi)\,d\mu(Y)
 \le\frac{1}{\ell_P^{k+1}}\int_{B(X,r)}\dist(Y,\Pi)\,d\mu(Y).
\]
Taking the infimum over $\Pi$ gives
\begin{equation}\label{eq:affine-beta}
 a_P\lesssim\left(\frac r{\ell_P}\right)^{k+1}\beta_1(X,r)
 \lesssim\beta_1(X,r).
\end{equation}
Squaring and integrating in $X$ and $r$, we obtain, since
$\mu(G(Q))=|Q|$,
\begin{equation}\label{eq:beta-integral}
 |Q|a_P^2\lesssim\int_{G(Q)}\int_{C\ell_Q}^{2C\ell_Q}
                  \beta_1(X,r)^2\,\frac{dr}{r}\,d\mu(X).
\end{equation}

Fix $I\in\Dg$. We sum \eqref{eq:beta-integral} first with $P=Q$ over all
dyadic $Q\subset I$, and then with $P=Q^*$ over those
$Q\subset I$ for which $Q\notin\mathcal J$. In each sum, the sets
\[
                  G(Q)\times[C\ell_Q,2C\ell_Q)
\]
are pairwise disjoint. At a fixed scale this follows from the
injectivity of $G$. At different scales the intervals in $r$ are
disjoint.

Choose $X_0\in G(I)$. By \eqref{eq:onegrid},
$\diam G(I)\le(\sqrt k+D_0)\ell_I$, so $G(I)\subset B(X_0,2C\ell_I)$.
Each sum in \eqref{eq:affine-packing} is therefore bounded by a
constant times
\[
 \int_{G(I)}\int_0^{2C\ell_I}\beta_1(X,r)^2\,\frac{dr}{r}\,d\mu(X)
 \le\int_{B(X_0,2C\ell_I)}\int_0^{2C\ell_I}
       \beta_1(X,r)^2\,\frac{dr}{r}\,d\mu(X)
       \lesssim (2C\ell_I)^k\lesssim |I|,
\]
where we used \eqref{eq:dsbeta}.
\end{proof}

\begin{proposition}[The chord error]\label{prop:trap}
Assume \eqref{eq:onegrid} and suppose that $E$ is uniformly
rectifiable. Then the kernel
\begin{equation}\label{eq:chord-kernel}
 \mathfrak K(u,v)=\frac{1}{|u-v|^k}
 \min\left\{1,\frac{\HS{R(u,v)}^2}{|u-v|^2}\right\},
 \qquad u\ne v,
\end{equation}
defines a bounded operator on $L^p(du)$ for every $1<p<\infty$.
\end{proposition}

Since $\rho\ge r$ and $\rho^4\ge r^2\HS{R(u,v)}^2$,
\eqref{eq:kernel} gives
\[
 K_V(u,v)\le\frac{1}{r^k}\min\left\{1,\frac{\HS{R(u,v)}^2}{r^2}\right\}
           =\mathfrak K(u,v),\qquad r=|u-v|>0.
\]

\begin{proof}[Proof of Proposition~\ref{prop:trap}]
By duality, it suffices to show that
\begin{equation}\label{eq:chord-target}
 \iint\mathfrak K(u,v)f(u)g(v)\,du\,dv
 \lesssim_p\|f\|_p\|g\|_{p'}
\end{equation}
for nonnegative $f\in L^p$ and $g\in L^{p'}$.
For $u\ne v$, there is a unique dyadic number $s$ such that
$s/2<|u-v|\le s$. Let $Q$ be the dyadic cube of side length $s$
containing $u$. Then $v\in Q^*$. Thus the integral on the left
is equal to
\[
 \sum_{Q\in\Dg}\int_Q
 \int_{\substack{v\in Q^*\\ \ell_Q/2<|u-v|\le\ell_Q}}
       \mathfrak K(u,v)f(u)g(v)\,dv\,du.
\]

On this annulus, $\mathfrak K(u,v)\le |u-v|^{-k}\le 2^k/|Q|$.
Hence the contribution of the jump cubes is at most
\[
 2^k\sum_{Q\in\mathcal J}\frac1{|Q|}
       \left(\int_Q f\right)\left(\int_{Q^*}g\right)
 \lesssim\sum_{Q\in\mathcal J}|Q|
       \left(\frac1{|Q^*|}\int_{Q^*}f\right)
       \left(\frac1{|Q^*|}\int_{Q^*}g\right).
\]
By H\"older's inequality, the last sum is bounded by
\[
 \left(\sum_{Q\in\mathcal J}|Q|
       \left(\frac1{|Q^*|}\int_{Q^*}f\right)^p\right)^{1/p}
 \left(\sum_{Q\in\mathcal J}|Q|
       \left(\frac1{|Q^*|}\int_{Q^*}g\right)^{p'}\right)^{1/p'}.
\]
Since $E$ is uniformly rectifiable, the jump cubes pack by
Proposition~\ref{prop:jump}. Applying Lemma~\ref{lem:embedding}
with $C=5$ to the two factors gives the bound
$C_p\|f\|_p\|g\|_{p'}$.

\smallskip\noindent
\emph{A pointwise estimate.}
Suppose now that $Q\in\Dg\setminus\mathcal J$. For $z\in Q^*$ and
$n\ge0$, let $P_n(z)$ be the dyadic cube of side length
$2^{-n}\ell_Q$ containing $z$. Since $Q^*$ is a union of dyadic
cubes of side length $\ell_Q$,
\[
                Q^*\supset P_0(z)\supset P_1(z)\supset\cdots.
\]
We claim that for every $z\in Q^*$,
\begin{equation}\label{eq:cascade}
 \frac{\HS{V(z)-A_{Q^*}(z)}^2}{\ell_Q^2}
 \lesssim a_{Q^*}^2+\sum_{n\ge0}2^{-n}a_{P_n(z)}^2.
\end{equation}
Recall that for any affine map $A$ and any cube $P$,
\[
          \sup_{z\in P}\HS{A(z)}
          \lesssim\frac1{|P|}\int_P\HS{A(u)}\,du.
\]
This follows by rescaling to the unit cube and using the equivalence
of norms on the finite-dimensional space of affine maps.

If $P'\subset P$ and $\ell_P\le5\ell_{P'}$, we apply this estimate
to $A_{P'}-A_P$ on $P'$. For $z\in P'$ we get
\[
 \HS{A_{P'}(z)-A_P(z)}
 \lesssim\frac1{|P'|}\int_{P'}\HS{A_{P'}(u)-A_P(u)}\,du
 \le\ell_{P'}a_{P'}+\frac{|P|}{|P'|}\ell_P a_P
 \lesssim\ell_P(a_{P'}+a_P),
\]
where we inserted $V(u)$ in the first integral and used
$|P|/|P'|\le5^k$.

Fix $z\in Q^*$ and write $P_n=P_n(z)$. Applying the same estimate
to the affine map $u\mapsto V(z)-A_{P_n}(u)$ on $P_n$ gives
\[
 \begin{aligned}
 \HS{V(z)-A_{P_n}(z)}
 &\lesssim\frac1{|P_n|}\int_{P_n}\HS{V(z)-A_{P_n}(u)}\,du\\
 &\le\frac1{|P_n|}\int_{P_n}\HS{V(z)-V(u)}\,du+\ell_{P_n}a_{P_n}\\
 &\le\ell_{P_n}(D_0+a_{P_n})\lesssim 2^{-n}\ell_Q
 \end{aligned}
\]
by \eqref{eq:onegrid} and \eqref{eq:affine-Q}. Thus
$A_{P_n}(z)\to V(z)$ for every $z\in Q^*$, and we can write
\[
 V(z)-A_{Q^*}(z)
 =A_{P_0}(z)-A_{Q^*}(z)
 +\sum_{n\ge0}\big(A_{P_{n+1}}(z)-A_{P_n}(z)\big).
\]
Since $\ell_{Q^*}=5\ell_{P_0}$ and $\ell_{P_n}=2\ell_{P_{n+1}}$,
the comparison of the affine maps on nested cubes gives
\[
 \HS{V(z)-A_{Q^*}(z)}
 \lesssim \ell_{Q^*}(a_{Q^*}+a_{P_0})
    +\sum_{n\ge0}\ell_{P_n}(a_{P_n}+a_{P_{n+1}})
 \lesssim\ell_Q\left(a_{Q^*}+\sum_{n\ge0}2^{-n}a_{P_n}\right).
\]
The Cauchy--Schwarz inequality and $\sum_{n\ge0}2^{-n}=2$ now
give \eqref{eq:cascade}.

\smallskip\noindent
\emph{Averages over pairs of cubes.}
Set
\[
             E_Q(z)=V(z)-A_{Q^*}(z),\qquad z_t=(1-t)u+tv.
\]
Since subtracting $A_{Q^*}$ from $V$ leaves $R(u,v)$ unchanged,
\[
             R(u,v)=\int_0^1 E_Q(z_t)\,dt-\frac{E_Q(u)+E_Q(v)}2.
\]
By Jensen's inequality,
\begin{equation}\label{eq:chord-jensen}
 \HS{R(u,v)}^2\le 2\int_0^1\HS{E_Q(z_t)}^2\,dt
                     +\HS{E_Q(u)}^2+\HS{E_Q(v)}^2.
\end{equation}
For $\ell_Q/2<|u-v|\le\ell_Q$, \eqref{eq:chord-kernel} gives
\[
 \mathfrak K(u,v)\le\frac{\HS{R(u,v)}^2}{|u-v|^{k+2}}
              \lesssim\frac{\HS{R(u,v)}^2}{|Q|\ell_Q^2}.
\]
After applying this bound, we may enlarge the domain of integration
to $Q^*\times Q^*$ by positivity. Thus it suffices to prove that
\begin{equation}\label{eq:chord-uniform}
 \sum_{Q\in\Dg\setminus\mathcal J}\frac1{|Q|}
 \int_{Q^*}\int_{Q^*}
 \frac{\HS{E_Q((1-t)u+tv)}^2}{\ell_Q^2}
 f(u)g(v)\,du\,dv
 \lesssim_p\|f\|_p\|g\|_{p'}
\end{equation}
uniformly in $0\le t\le1$. The two endpoint terms correspond to
$t=0$ and $t=1$. In the rest of the proof all sums over $Q$ are
restricted to $Q\in\Dg\setminus\mathcal J$.

Since $Q^*$ is convex, $z_t\in Q^*$ for $u,v\in Q^*$. We may
therefore apply \eqref{eq:cascade} at $z_t$. The first term on the
right gives
\[
 \sum_Q\frac{a_{Q^*}^2}{|Q|}
       \left(\int_{Q^*}f\right)\left(\int_{Q^*}g\right)
 =5^{2k}\sum_Q a_{Q^*}^2|Q|
       \left(\frac1{|Q^*|}\int_{Q^*}f\right)
       \left(\frac1{|Q^*|}\int_{Q^*}g\right).
\]
By \eqref{eq:affine-packing}, the weights $a_{Q^*}^2$ satisfy
the packing condition on these cubes. As for the jump cubes,
H\"older's inequality and Lemma~\ref{lem:embedding} with $C=5$
give the required bound.

Fix $n\ge0$ and $t\in[0,1]$. For each $Q$, set $h=2^{-n}\ell_Q$
and partition $Q^*$ into dyadic cubes of side length $h$. For two
such cubes $A,B$, set
\begin{equation}\label{eq:pair-weights}
 w_{AB}=\sum_{\substack{P\in\Dg,\ \ell_P=h\\
               P\cap((1-t)A+tB)\ne\varnothing}}a_P^2,
 \qquad
 \lambda_{Q,A,B}=\frac{|A||B|}{|Q|}w_{AB}.
\end{equation}
If $u\in A$ and $v\in B$, then $z_t$ belongs to both $P_n(z_t)$
and $(1-t)A+tB$. Thus $a_{P_n(z_t)}^2\le w_{AB}$. Moreover, if
$A=a+[0,h)^k$ and $B=b+[0,h)^k$, then
\[
                  (1-t)A+tB=(1-t)a+tb+[0,h)^k.
\]
This cube meets at most $2^k$ dyadic cubes of side length $h$.
All of them lie in $Q^*$, since $(1-t)A+tB\subset Q^*$ and $Q^*$
is a union of dyadic cubes of side length $h$. Hence
$w_{AB}\lesssim1$ by \eqref{eq:affine-Q}.

For each pair $A,B$ we have
\[
 \frac1{|Q|}\int_A\int_B a_{P_n(z_t)}^2 f(u)g(v)\,dv\,du
 \le\frac{w_{AB}}{|Q|}\left(\int_A f\right)\left(\int_B g\right)
 =\lambda_{Q,A,B}
       \left(\frac1{|A|}\int_A f\right)
       \left(\frac1{|B|}\int_B g\right).
\]
Summing over $A,B$ and $Q$, we see that the $n$th term of the
series in \eqref{eq:cascade} contributes at most $C2^{-n}$ times
\begin{equation}\label{eq:bilin}
 \sum_Q\sum_{A,B\subset Q^*}\lambda_{Q,A,B}
 \left(\frac1{|A|}\int_A f\right)
 \left(\frac1{|B|}\int_B g\right).
\end{equation}
In the inner sums we always require
$\ell_A=\ell_B=2^{-n}\ell_Q$.

\smallskip\noindent
\emph{The packing estimates.}
To apply Lemma~\ref{lem:embedding} to the two averages in
\eqref{eq:bilin}, we shall prove that for every $I\in\Dg$,
\begin{equation}\label{eq:pair-packing}
 \sum_Q\sum_{\substack{A,B\subset Q^*\\ A\subset I}}
 \lambda_{Q,A,B}\lesssim(1+n)|I|,\qquad
 \sum_Q\sum_{\substack{A,B\subset Q^*\\ B\subset I}}
 \lambda_{Q,A,B}\lesssim(1+n)|I|.
\end{equation}
Writing the dependence on $t$ explicitly, we have
$\lambda_{Q,A,B}(t)=\lambda_{Q,B,A}(1-t)$. Thus it suffices to
prove the first estimate uniformly in $t$.

We first show that for each $Q$,
\begin{equation}\label{eq:pair-cube}
 \sum_{A,B\subset Q^*}\lambda_{Q,A,B}
 \lesssim\sum_{\substack{P\in\Dg,\ P\subset Q^*\\\ell_P=h}}a_P^2|P|,
 \qquad h=2^{-n}\ell_Q.
\end{equation}
Indeed, expanding $w_{AB}$ and interchanging the sums, we get
\[
 \sum_{A,B\subset Q^*}\lambda_{Q,A,B}
 =\frac1{|Q|}\sum_{\substack{P\in\Dg,\ P\subset Q^*\\\ell_P=h}}a_P^2
   \sum_{\substack{A,B\subset Q^*\\
         P\cap((1-t)A+tB)\ne\varnothing}}|A||B|.
\]
Fix $P$ and suppose first that $0\le t\le1/2$. For a fixed $B$,
if $z=(1-t)u+tv\in P$ for some $u\in A$, $v\in B$, then
\[
                    u=\frac{z-tv}{1-t}\in\frac{P-tB}{1-t}.
\]
The set on the right is contained in a cube of side length
$(1+t)h/(1-t)\le3h$, so at most $4^k$ dyadic cubes $A$ of side
length $h$ can meet it. Since $|A|=|P|$, we have
\[
 \sum_{\substack{A,B\subset Q^*\\
             P\cap((1-t)A+tB)\ne\varnothing}}|A||B|
 \le 4^k|P|\sum_{B\subset Q^*}|B|=4^k|P||Q^*|.
\]
For $1/2<t\le1$ we fix $A$ and count $B$ in the same way. Since
$|Q^*|=5^k|Q|$, this proves the estimate for each $Q$.

We now sum over $Q$ with the restriction $A\subset I$. Suppose
first that $\ell_Q\le\ell_I$. Since $A\subset I\cap Q^*$, we may
choose $z\in A$. For every $y\in Q^*$,
\[
 \supnorm{y-c_I}\le \supnorm{y-z}+\supnorm{z-c_I}
       <5\ell_Q+\tfrac12\ell_I\le\tfrac{11}{2}\ell_I.
\]
Thus $Q^*\subset11I$. Dropping the restriction $A\subset I$
in the inner sum and using \eqref{eq:pair-cube}, we obtain
\[
 \begin{aligned}
 \sum_{\ell_Q\le\ell_I}
      \sum_{\substack{A,B\subset Q^* A\subset I}}\lambda_{Q,A,B}
 &\le\sum_{\substack{\ell_Q\le\ell_I\\Q^*\cap I\ne\varnothing}}
            \sum_{A,B\subset Q^*}\lambda_{Q,A,B}\\
 &\lesssim\sum_{\substack{\ell_Q\le\ell_I\\Q^*\cap I\ne\varnothing}}
            \sum_{\substack{P\in\Dg,\ P\subset Q^*\\\ell_P=2^{-n}\ell_Q}}
                     a_P^2|P|
 \lesssim\sum_{\substack{P\in\Dg,\ P\subset11I\\\ell_P\le\ell_I}}
                     a_P^2|P|.
 \end{aligned}
\]
For the last inequality, fix $P$. The identity $\ell_Q=2^n\ell_P$
determines the side length of $Q$. At this scale
at most $5^k$ cubes $Q$ satisfy $P\subset Q^*$. Partition $11I$
into $11^k$ dyadic cubes $I_j$ of side length $\ell_I$. By dyadic
nesting and \eqref{eq:affine-packing},
\[
 \sum_{\substack{P\in\Dg,\ P\subset11I\\\ell_P\le\ell_I}}a_P^2|P|
 =\sum_{j=1}^{11^k}\sum_{\substack{P\in\Dg\\P\subset I_j}}a_P^2|P|
 \lesssim\sum_{j=1}^{11^k}|I_j|\lesssim |I|.
\]

Suppose next that $\ell_Q>\ell_I$. Since $A\subset I$ and
$\ell_A=2^{-n}\ell_Q$, we have
\[
                        \ell_I<\ell_Q\le2^n\ell_I.
\]
There are at most $n$ dyadic scales in this range. Using
$w_{AB}\lesssim1$ and summing first over $B$, we get
\[
 \sum_{B\subset Q^*}\lambda_{Q,A,B}
 \lesssim\frac{|A|}{|Q|}\sum_{B\subset Q^*}|B|
 =\frac{|A||Q^*|}{|Q|}\lesssim |A|.
\]
Thus at each scale $s$,
\[
 \sum_{\ell_Q=s}\sum_{\substack{A,B\subset Q^*\\ A\subset I}}
 \lambda_{Q,A,B}
 \lesssim\sum_{\ell_Q=s}\sum_{\substack{A\subset Q^*\\ A\subset I}}|A|
 \le\sum_{\ell_Q=s}|Q^*\cap I|\le 5^k|I|.
\]
At each scale every point belongs to at most $5^k$ cubes $Q^*$.
Summing over the scales gives $Cn|I|$ and proves the first packing
estimate. The second follows by symmetry.

By H\"older's inequality, \eqref{eq:bilin} is bounded by
\[
 \left(\sum_{Q,A,B}\lambda_{Q,A,B}
       \left(\frac1{|A|}\int_A f\right)^p\right)^{1/p}
 \left(\sum_{Q,A,B}\lambda_{Q,A,B}
       \left(\frac1{|B|}\int_B g\right)^{p'}\right)^{1/p'}.
\]
For $A,B\in\Dg$, set
\[
 \alpha_A=\frac1{|A|}\sum_{Q,B}\lambda_{Q,A,B},\qquad
 \gamma_B=\frac1{|B|}\sum_{Q,A}\lambda_{Q,A,B},
\]
where the sums are over the triples in \eqref{eq:bilin} with
$A$ and $B$ fixed, respectively. The two packing estimates give
\[
 \sum_{A\subset I}\alpha_A|A|\lesssim(1+n)|I|,
 \qquad
 \sum_{B\subset I}\gamma_B|B|\lesssim(1+n)|I|.
\]
Grouping the terms in the first factor according to $A$ and
applying Lemma~\ref{lem:embedding} with $C=1$, we obtain
\[
 \left(\sum_A\alpha_A|A|
       \left(\frac1{|A|}\int_A f\right)^p\right)^{1/p}
 \lesssim_p(1+n)^{1/p}\|f\|_p.
\]
Similarly, grouping the terms in the second factor according to
$B$ gives a bound of $C_p(1+n)^{1/p'}\|g\|_{p'}$. Hence
\eqref{eq:bilin} is bounded by
\[
              C_p(1+n)\|f\|_p\|g\|_{p'}
\]
uniformly in $t\in[0,1]$. Multiplying by $2^{-n}$ and summing
over $n$ completes the proof, since
$\sum_{n\ge0}(1+n)2^{-n}<\infty$.
\end{proof}

\begin{proof}[Proof of the first part of Theorem~\ref{thm:geometry}]
If $E$ is uniformly rectifiable, Proposition~\ref{prop:trap}
gives the $L^p(du)$ bound for $\mathfrak K$ for every $1<p<\infty$.
Since $K_V\le\mathfrak K$, the same bound holds for $K_V$.
Taking $p=2$ proves \textup{(1)}$\Rightarrow$\textup{(3)}.

Conversely, if $K_V$ is bounded on $L^p(du)$ for some $1<p<\infty$,
testing on cubes as in the estimate following Definition~\ref{def:energy}
gives \textup{(2)}.
If $\mathfrak E(K_V)<\infty$, Proposition~\ref{prop:jump} gives the
packing condition for the jump cubes and hence uniform rectifiability
of $E$. This proves \textup{(2)}$\Rightarrow$\textup{(1)}.

The same equivalences hold for $\mathfrak K$. Under \textup{(1)},
Proposition~\ref{prop:trap} gives the operator bound and hence
$\mathfrak E(\mathfrak K)<\infty$. The converse follows from
$\mathfrak E(K_V)\le\mathfrak E(\mathfrak K)$.
\end{proof}

\subsection{The scalar kernel on a Heisenberg lift}\label{sec:heis}

Suppose $k=1$ and $V:\R\to\R$ satisfies \eqref{eq:onegrid}.
We lift the graph of $V$ from $\R^2$ to the first Heisenberg group
$\mathbb H_1$. On this lift, $K_V$ agrees with a kernel of Chousionis
and Li. We can therefore apply both Theorem~\ref{thm:geometry} and
the result of Chousionis, Li and Zhang \cite[Corollary~1.4]{CLZpositive}
to the same operator. It follows that the closure of the planar graph
is uniformly rectifiable if and only if the closure of its lift lies
in a $1$-Ahlfors regular curve in $\mathbb H_1$.

On $\mathbb H_1$ we use the group law
\begin{equation}\label{eq:heis-law}
 (x,y,z)(x',y',z')=
 \left(x+x',y+y',z+z'+\frac{xy'-yx'}2\right).
\end{equation}
For $p=(x,y,z)$, we use the Kor\'anyi gauge and the associated
left-invariant distance
\[
       \|p\|_{\mathbb H_1}=\big((x^2+y^2)^2+z^2\big)^{1/4},
       \qquad d_H(p,q)=\|p^{-1}q\|_{\mathbb H_1}.
\]
We denote by $K_{\mathrm{CL}}$ the kernel
\begin{equation}\label{eq:cl-kernel}
             K_{\mathrm{CL}}(p)=\frac{z^2}{\|p\|_{\mathbb H_1}^5},
             \qquad p=(x,y,z)\ne(0,0,0).
\end{equation}
Chousionis and Li \cite{CL} introduced this kernel as part of a
family of nonnegative kernels to study the relation between
$L^2$-boundedness of singular integrals and $1$-rectifiability
in the Heisenberg group.

Set $F(u)=\int_0^u V(t)\,dt$ and define
\begin{equation}\label{eq:liftcurve}
 \Gamma(u)=\left(V(u),u,F(u)-\frac{uV(u)}2\right),
 \qquad E_{\mathbb H_1}=\overline{\Gamma(\R)}.
\end{equation}
The first two coordinates of $\Gamma(u)$ are those of
$G(u)=(u,V(u))$ in reverse order. The choice of the third
coordinate gives
\[
        K_V(u,v)=K_{\mathrm{CL}}\big(\Gamma(u)^{-1}\Gamma(v)\big)
                       \qquad (u\ne v),
\]
as we verify below.

\begin{theorem}[Canonical lift]\label{thm:lift}
Suppose that $V:\R\to\R$ satisfies \eqref{eq:onegrid} and let
$\Gamma$ and $E_{\mathbb H_1}$ be as in \eqref{eq:liftcurve}.
Then $E_{\mathbb H_1}$ is $1$-Ahlfors regular. With
$\mu_H=\HH^1_{\mathbb H_1}|_{E_{\mathbb H_1}}$, the following
assertions are equivalent.
\begin{enumerate}
\item The set $E=\overline{\{(u,V(u)):u\in\R\}}\subset\R^2$ is
uniformly $1$-rectifiable.
\item $E_{\mathbb H_1}$ is contained in a $1$-Ahlfors regular curve
in $\mathbb H_1$.
\item For every ball $B$ of radius $r$ centered on $E_{\mathbb H_1}$,
\begin{equation}\label{eq:lift-test}
 \sup_{\delta>0}\int_B
 \int_{\substack{q\in B\\ d_H(p,q)>\delta}}
 K_{\mathrm{CL}}(p^{-1}q)\,d\mu_H(q)\,d\mu_H(p)\lesssim r.
\end{equation}
\end{enumerate}
\end{theorem}

\begin{proof}
A direct computation using \eqref{eq:liftcurve} gives
\begin{equation}\label{eq:height}
 \Gamma(u)^{-1}\Gamma(v)
 =\big(V(v)-V(u),\,v-u,\,(v-u)R(u,v)\big).
\end{equation}
Indeed, the third coordinate is
\[
 F(v)-F(u)-\frac{v-u}{2}(V(u)+V(v))
 =\int_u^v V(t)\,dt-\frac{v-u}{2}(V(u)+V(v))
 =(v-u)R(u,v).
\]
This is the identity in F\"assler and Orponen \cite[eq.~(3.51)]{FO},
with the horizontal coordinates interchanged and the sign of
the vertical coordinate reversed.

It follows from \eqref{eq:height} that
\[
 d_H(\Gamma(u),\Gamma(v))=\rho(u,v),
 \qquad K_{\mathrm{CL}}(\Gamma(u)^{-1}\Gamma(v))=K_V(u,v).
\]
Moreover, if $u,v$ belong to a dyadic interval $I$, then
\eqref{eq:onegrid} gives
\[
       |V(v)-V(u)|\le D_0|I|,\qquad |R(u,v)|\le D_0|I|.
\]
Consequently,
\[
       |u-v|\le d_H(\Gamma(u),\Gamma(v))
       \lesssim_{D_0}|I|.
\]
The argument at the beginning of Section~\ref{sec:jumps} now shows
that $\nu=\Gamma_\#du$ is $1$-Ahlfors regular with support
$E_{\mathbb H_1}$ and that $\nu\approx\mu_H$.

Under $\Gamma$ the condition $d_H(p,q)>\delta$ becomes
$\rho(u,v)>\delta$, which can differ from $|u-v|>\delta$ when
$V$ has jumps. Since both kernels are nonnegative, we may remove
the truncations by monotone convergence. For nonnegative $f$ and $g$,
\eqref{eq:height} and the definition of $\nu$ give
\begin{equation}\label{eq:lift-transfer}
 \iint K_{\mathrm{CL}}(p^{-1}q)f(p)g(q)\,d\nu(p)\,d\nu(q)
 =\iint K_V(u,v)f(\Gamma(u))g(\Gamma(v))\,du\,dv.
\end{equation}
Since $u$ is the second coordinate of $\Gamma(u)$ and
$\nu\approx\mu_H$, it follows from \eqref{eq:lift-transfer} that
$K_V$ is bounded on $L^2(du)$ if and only if $K_{\mathrm{CL}}$
is bounded on $L^2(\mu_H)$.
Theorem~\ref{thm:geometry} identifies the first bound with
\textup{(1)}, and Chousionis, Li and Zhang
\cite[Corollary~1.4]{CLZpositive} identify the second with
\textup{(2)}. This proves their equivalence.
Testing the $L^2(\mu_H)$ estimate against $\one_B$ in both variables
gives \eqref{eq:lift-test}, since $\mu_H(B)\lesssim r$.

It remains to prove \textup{(3)}$\Rightarrow$\textup{(1)}.
Let $J$ be a dyadic interval. Since
$\diam_{\mathbb H_1}\Gamma(J)\lesssim |J|$, the set $\Gamma(J)$
is contained in a ball of radius $C|J|$ centered on the lift.
By \eqref{eq:lift-test}, monotone convergence and the comparability
of $\nu$ and $\mu_H$, we obtain
\[
                  \int_J\int_J K_V(u,v)\,du\,dv\lesssim |J|.
\]
Now let $I$ be an arbitrary interval. Choose a dyadic number $L$
such that $|I|\le L<2|I|$. Then $I$ can be covered, up to its
endpoints, by two adjacent dyadic intervals $J_1,J_2$ of length $L$.
The preceding estimate applies to $J_1$ and $J_2$. For the mixed
term, we use $K_V(u,v)\le |u-v|^{-1}$ to obtain
\begin{equation}\label{eq:mixed-interval}
 \int_{J_1}\int_{J_2}K_V(u,v)\,dv\,du
 \le\int_0^L\int_0^L\frac{da\,db}{a+b}=2L\log 2.
\end{equation}
By symmetry the same bound holds with $J_1$ and $J_2$ interchanged.
It follows that
\begin{equation}\label{eq:full-interval}
                  \int_I\int_I K_V(u,v)\,du\,dv\lesssim |I|.
\end{equation}
Thus $\mathfrak E(K_V)<\infty$, and \textup{(1)} follows from
Theorem~\ref{thm:geometry}.
\end{proof}

\section{Simultaneous projections and changes of parameter}\label{sec:proj}

\subsection{Packing projected differences}
In the second part of Theorem~\ref{thm:geometry}, condition
\eqref{eq:bigproj} concerns each projection $\Phi_\xi$ separately.
To deduce \eqref{eq:bp}, we need a single set $F\subset Q$ in
each cube $Q$, with $|F|\ge\theta|Q|$, such that
\begin{equation}\label{eq:simultaneous-separation}
 |\Phi_\xi(u)-\Phi_\xi(v)|\ge b_0|u-v|
 \qquad\text{for all }u,v\in F\text{ and all unit vectors }\xi.
\end{equation}
By Definition~\ref{def:projections}, the second term of $K_{V,c}$
in \eqref{eq:kernel} is positive exactly when
$|\Phi_\xi(u)-\Phi_\xi(v)|<c|u-v|$ for some unit vector $\xi$.
This vector may depend on the pair $u,v$.
For a related use of conical energies to characterize big pieces
of Lipschitz graphs, see D\k{a}browski \cite{Dab}.

\begin{samepage}
\begin{definition}[Marked cubes]\label{def:marked}
Fix $c>0$. A dyadic cube $Q$ of side length $s$ is \emph{marked}
if it is a jump cube in the sense of Definition~\ref{def:jump}
or if there exist $u\in Q$ and $v\in\R^k$ such that
\begin{equation}\label{eq:marked-separation}
 s/2<|u-v|\le s,\qquad q(u,v)<c|u-v|.
\end{equation}
For $s\in2^\Z$, let
\begin{equation}\label{eq:marked-union}
 A_s=\bigcup_{\substack{Q\text{ marked}\\\ell_Q=s}}Q .
\end{equation}
Each $A_s$ is Borel since it is a countable union of dyadic cubes.
\end{definition}
\end{samepage}

\begin{proposition}[Simultaneous separation]\label{prop:codes}
Assume \eqref{eq:onegrid} and \eqref{eq:free}. Then each of the
conditions \textup{(a)}--\textup{(d)} in Theorem~\ref{thm:geometry}
is equivalent to the following condition.
\begin{enumerate}
\item[\textup{(e)}] For some $c>0$, the family of marked cubes in
Definition~\ref{def:marked} satisfies the Carleson packing~condition.
\end{enumerate}
\end{proposition}

\begin{proof}
\emph{\textup{(a)} implies \textup{(e)}.}
Since $E$ is uniformly rectifiable, the jump cubes satisfy the
Carleson packing condition by Proposition~\ref{prop:jump}.
It remains to consider the marked cubes outside~$\mathcal J$.
Since these cubes are dyadic, we need \eqref{eq:bigproj} only
for $Q\in\Dg$.

Let $Q\in\Dg\setminus\mathcal J$ have side length $s$. Let
$A_{Q^*}$ be the affine map chosen after \eqref{eq:affine-error},
and write $B=B_{Q^*}$ for its linear part. By \eqref{eq:affine-star},
$\|B\|\lesssim1$.

Fix $0<\alpha_0<1$. We claim that
\begin{equation}\label{eq:uniform-error}
 \sup_{u\in Q^*}\HS{V(u)-A_{Q^*}(u)}\le\alpha_0s
\end{equation}
for all $Q\in\Dg\setminus\mathcal J$ except for a family satisfying
the Carleson packing condition.

Indeed, suppose that for some $u\in Q^*$,
\[
 \HS{V(u)-A_{Q^*}(u)}>\alpha_0s.
\]
Let $P$ be the dyadic cube of side length $\delta s$ containing
$u$, where $0<\delta\le1$ is dyadic and will be chosen below.
Since $Q^*$ is a union of dyadic cubes of side length $s$, we
have $P\subset Q^*$. By \eqref{eq:onegrid}, for every $v\in P$,
\[
 \HS{V(v)-A_{Q^*}(v)}
 \ge \alpha_0s-(D_0+\sqrt k\,\|B\|)\delta s
 \ge \frac{\alpha_0s}{2},
\]
provided that $\delta$ is sufficiently small. By \eqref{eq:affine-star},
we may choose $\delta$ independently of $Q$. Consequently,
\begin{equation}\label{eq:marked-lower}
 a_{Q^*}\ge\frac{1}{\ell_{Q^*}|Q^*|}
 \int_P\HS{V(v)-A_{Q^*}(v)}\,dv
 \gtrsim_k\alpha_0\delta^k.
\end{equation}
The claim now follows from \eqref{eq:affine-packing}.

For each of the remaining cubes $Q$ and each unit vector
$\xi\in\R^d$, let
\[
 B_\xi h=P_{L_\xi^\perp}(Bh)^*\xi,\qquad
 \sigma=\min_{|h|=1}|B_\xi h|.
\]
The shortest semiaxis of $B_\xi(B_{\R^k}(0,1))$ has length
$\sigma$, which could a priori be zero. For sufficiently small
$\alpha_0$, we shall bound $\sigma$ from below independently of
$Q$ and $\xi$.

Choose a unit vector $e\in\R^k$ such that $|B_\xi e|=\sigma$.
Suppose that $\sigma+\alpha_0<1$. We can cover the orthogonal
projection of $Q$ onto $e^\perp$ by at most
$C(k)(\sigma+\alpha_0)^{1-k}$ balls of radius $(\sigma+\alpha_0)s$.
If the projections of $u,v\in Q$ lie in the same ball, then
by \eqref{eq:uniform-error},
\[
 |\Phi_\xi(u)-\Phi_\xi(v)|
 \le |B_\xi(u-v)|+2\alpha_0s
 \le \|B_\xi\|\,|P_{e^\perp}(u-v)|
       +\sigma|\langle u-v,e\rangle|+2\alpha_0s
 \lesssim(\sigma+\alpha_0)s,
\]
where we have used $\|B_\xi\|\le\|B\|\lesssim1$. Thus
$\Phi_\xi(Q)$ can be covered by at most $C(k)(\sigma+\alpha_0)^{1-k}$
sets, each of diameter at most $C(\sigma+\alpha_0)s$. By
\eqref{eq:bigproj} and the definition of Hausdorff content, we obtain
\[
 \eta s^k\le\Vol(\Phi_\xi(Q))
 \lesssim(\sigma+\alpha_0)^{1-k}\big((\sigma+\alpha_0)s\big)^k
 =(\sigma+\alpha_0)s^k.
\]
In either case, $\sigma+\alpha_0\ge2b$ for some $b>0$ independent
of $Q$, $\xi$ and $\alpha_0$. Choosing $\alpha_0<b/4$, we obtain
$\sigma\ge b$.

Let $u\in Q$ and $v\in\R^k$ satisfy $s/2<|u-v|\le s$. Since $Q^*=5Q$, we have $v\in Q^*$. By \eqref{eq:uniform-error},
for every unit vector $\xi\in\R^d$ we have
\[
 |\Phi_\xi(u)-\Phi_\xi(v)|
 \ge |B_\xi(u-v)|-2\alpha_0s
 \ge b|u-v|-2\alpha_0s
 \ge (b-4\alpha_0)|u-v|.
\]
Taking the minimum over $\xi$, we obtain
\[
 q(u,v)\ge c|u-v|,\qquad c=b-4\alpha_0>0.
\]
Thus every marked cube is either a jump cube or a cube for
which \eqref{eq:uniform-error} fails.
Since both families satisfy the Carleson packing condition,
this proves \textup{(e)}.

\smallskip\noindent
\emph{\textup{(e)} implies \textup{(b)}.}
Apply the selection argument in the proof of
Proposition~\ref{prop:jump} to the family of marked cubes.
By \eqref{eq:selection-size}, for every cube $Q\subset\R^k$,
there exists a measurable set $F\subset Q$ with $|F|\ge\theta|Q|$,
where $\theta>0$ is independent of $Q$.

Given distinct $u,v\in F$, choose $s\in2^\Z$ such that
$s/2<|u-v|\le s$. By \eqref{eq:selection-pair}, the dyadic cube
$P$ of side length $s$ containing $u$ is unmarked. In particular,
$P$ is not a jump cube. Since $v\in P^*$, we have
\[
 \HS{V(u)-V(v)}\le\diam V(P^*)\le Ms\le2M|u-v|.
\]
Moreover, by Definition~\ref{def:marked},
\[
 q(u,v)\ge c|u-v|.
\]
This proves \textup{(b)} with $A=2M$ and $b_0=c$.

\smallskip\noindent
\emph{\textup{(b)} implies \textup{(a)}.}
Let $Q\subset\R^k$ be any cube and choose $F\subset Q$ as in \textup{(b)}.
We may assume that $F$ is Borel by replacing it with a Borel
subset of the same measure. By the first inequality in \eqref{eq:bp},
$V|_F$ is Lipschitz with Lipschitz constant at most $A$. The
extension argument at the end of the proof of
Proposition~\ref{prop:jump}, with $A$ in place of $2M$, shows
that $E$ is uniformly $k$-rectifiable.

To prove \eqref{eq:bigproj}, fix a unit vector $\xi\in\R^d$. Then
\[
 |\Phi_\xi(u)-\Phi_\xi(v)|\ge q(u,v)\ge b_0|u-v|,
 \qquad u,v\in F.
\]
Let $\{U_j\}$ be any countable cover of $\Phi_\xi(Q)$. Then the
sets $F\cap\Phi_\xi^{-1}(U_j)$ cover $F$, and each has diameter
at most $b_0^{-1}\diam U_j$. Consequently,
\[
 \theta|Q|\le |F|\lesssim_k b_0^{-k}\sum_j(\diam U_j)^k.
\]
Taking the infimum over all such covers gives
\[
 \Vol(\Phi_\xi(Q))\gtrsim_k \theta b_0^k|Q|,
\]
which proves \eqref{eq:bigproj}.

\smallskip\noindent
\emph{\textup{(e)} implies \textup{(d)}.}
Every jump cube is marked, so the jump cubes satisfy the Carleson
packing condition. Hence $E$ is uniformly rectifiable by
Proposition~\ref{prop:jump}. Proposition~\ref{prop:trap} and the
bound $K_V\le\mathfrak K$ following \eqref{eq:chord-kernel} give
the $L^p$ bound for $K_V$ for every $1<p<\infty$.

It remains to estimate the second term of $K_{V,c}$ in
\eqref{eq:kernel}. For $s/2<|u-v|\le s$, this term is bounded
by $C_cs^{-k}$. Moreover, if it is positive, then by \eqref{eq:marked-separation} the dyadic cube
$Q$ of side length $s$ containing $u$ is marked and $v\in Q^*$.
Hence, for nonnegative $f\in L^p$ and $g\in L^{p'}$,
\[
 \iint\big(K_{V,c}(u,v)-K_V(u,v)\big)f(u)g(v)\,du\,dv
 \lesssim_c\sum_{Q\text{ marked}}\frac1{|Q|}
           \left(\int_Q f\right)\left(\int_{Q^*}g\right)
 \lesssim_{c,p}\|f\|_p\|g\|_{p'},
\]
where the last inequality follows from H\"older's inequality and
Lemma~\ref{lem:embedding}, as in the proof of
Proposition~\ref{prop:trap}. This proves \textup{(d)}.

\smallskip\noindent
\emph{\textup{(d)} implies \textup{(c)}.}
This follows from the estimate after Definition~\ref{def:energy}.

\smallskip\noindent
\emph{\textup{(c)} implies \textup{(e)}.}
Suppose that $\mathfrak E(K_{V,c})<\infty$ for some $c>0$. We shall
prove \textup{(e)} with $c/2$ in place of $c$. Since $K_V\le K_{V,c}$,
the jump cubes satisfy the Carleson packing condition by
Proposition~\ref{prop:jump}.

Let $Q$ be a dyadic cube of side length $s$ which is marked
for $c/2$ but is not a jump cube. By Definition~\ref{def:marked},
there exist $u\in Q$ and $v\in\R^k$ such that
\[
 s/2<|u-v|\le s,\qquad q(u,v)<\frac c2|u-v|.
\]
Choose a unit vector $\xi$ such that
\[
 q(u,v)=|\Phi_\xi(u)-\Phi_\xi(v)|.
\]
Let $P_u$ and $P_v$ be the dyadic cubes of side length $\delta s$
containing $u$ and $v$, respectively, where $0<\delta\le1$ is
dyadic and will be chosen below. For every $u'\in P_u$ and
$v'\in P_v$, we have, by \eqref{eq:onegrid},
\[
 q(u',v')\le|\Phi_\xi(u')-\Phi_\xi(v')|
 \le q(u,v)+2D_0\delta s
 \le\frac c2|u'-v'|+(2D_0+c\sqrt k)\delta s.
\]
Since $s/2<|u-v|\le s$, we may choose $\delta$ sufficiently small,
independently of $Q$, so that
\begin{equation}\label{eq:marked-stability}
 \frac s4\le |u'-v'|\le2s,\qquad
 q(u',v')\le\frac{3c}{4}|u'-v'|.
\end{equation}
It follows from \eqref{eq:kernel} that
\[
 K_{V,c}(u',v')\ge\frac{c^2}{16|u'-v'|^k}\gtrsim_c s^{-k}.
\]
Consequently,
\begin{equation}\label{eq:marked-integral}
 \int_{P_u}\int_{P_v}K_{V,c}(u',v')\,dv'\,du'
 \gtrsim_c s^{-k}|P_u||P_v|=\delta^{2k}|Q|.
\end{equation}

For each such $Q$, fix a pair $u,v$ as above. We claim that the
sets $P_u\times P_v$ have bounded overlap. Indeed, if
$(u',v')\in P_u\times P_v$, then \eqref{eq:marked-stability} gives
\[
 \frac12|u'-v'|\le s\le4|u'-v'|.
\]
Thus there are at most four possible dyadic values of $s$. For
each such $s$, the inclusion $u'\in P_u\subset Q$ uniquely
determines $Q$.

Let $I$ be a dyadic cube. If $Q\subset I$, then
\[
 P_u\subset Q\subset I,\qquad P_v\subset Q^*\subset5I.
\]
Summing \eqref{eq:marked-integral} over all such $Q\subset I$
and using the bounded overlap, we obtain
\[
 \sum_{\substack{Q\subset I,\ Q\notin\mathcal J\\
                  Q\text{ marked for }c/2}}|Q|
 \lesssim_{c,\delta}\int_{5I}\int_{5I}K_{V,c}(u',v')\,dv'\,du'
 \le\mathfrak E(K_{V,c})|5I|\lesssim |I|.
\]
Together with the estimate for jump cubes, this proves the Carleson
packing condition for the cubes marked with $c/2$. Since
\textup{(e)} requires only one positive choice of the constant,
this proves \textup{(e)} and completes the proof of
Theorem~\ref{thm:geometry}.
\end{proof}

We shall use the following consequence of Definition~\ref{def:marked}
in Section~\ref{sec:transfer} and Subsection~\ref{sec:outer-parameter}.
Suppose that $u\notin A_s$ and $s/2<|u-v|\le s$. Write
\[
 D=H+T,\qquad H=V(v)-V(u),\quad T\in\Sspace.
\]
Since the dyadic cube $Q$ of side length $s$ containing $u$ is
unmarked and $v\in Q^*$, we have
\[
 \|H\|\le Ms\le2M|u-v|,\qquad q(u,v)\ge c|u-v|.
\]
We claim that
\begin{equation}\label{eq:ret}
 \begin{aligned}
 \smin(D)&\ge c|u-v|,\\
 \lambda\|T\|&\le\smin(D)+2M|u-v|,\\
 \|D\|&\lesssim\smin(D).
 \end{aligned}
\end{equation}
The first inequality follows from \eqref{eq:quot}. To prove the
second, choose a unit vector $\xi$ such that $|D^*\xi|=\smin(D)$.
By \eqref{eq:free},
\[
 \lambda\|T\|\le|T^*\xi|
 \le|D^*\xi|+|H^*\xi|
 \le\smin(D)+2M|u-v|.
\]
Combining the first two inequalities, we obtain
\[
 \|D\|\le\|H\|+\|T\|
 \le\left(\frac{2M}{c}+\frac{1+2M/c}{\lambda}\right)\smin(D).
\]
When $u=v$, the last inequality in \eqref{eq:ret} follows directly
from \eqref{eq:free}. Consequently, if $\kappa>0$ is sufficiently
small and
\[
 \smin(D)<\kappa\|D\|,
\]
then $u\ne v$ and $u\in A_s$, where $s$ is the unique dyadic
number satisfying $s/2<|u-v|\le s$.

\subsection{A packing estimate for inverse images}
In Theorem~\ref{thm:disk}, we have $u=\pi(a)$, where $a\in\R^m$
is the horizontal coordinate of the center. By \eqref{eq:ret},
if transversality fails for two centers with parameters $u$ and
$v$ satisfying $s/2<|u-v|\le s$, then $a\in\pi^{-1}(A_s)$.
Even for a single cube $Q\subset\R^k$, the set $\pi^{-1}(Q)$
may have arbitrarily many connected components. The next lemma
shows that the packing estimate for marked cubes in $\R^k$
passes to their inverse images in $\R^m$ under any noncollapsing
map $\pi$ as in Theorem~\ref{thm:disk}.

\begin{samepage}
\begin{lemma}[Inverse images under a noncollapsing map]\label{lem:pull}
Let $\pi:\R^m\to\R^k$ be a noncollapsing map in the sense of
Definition~\ref{def:noncollapsing}. Then there exist constants
$C>0$ and $\gamma>0$ such that for every cube $I\subset\R^m$
and every measurable set $D\subset\R^k$,
\begin{equation}\label{eq:ainfty}
 |I\cap\pi^{-1}(D)|\le C|I|\left(\frac{|D|}{\ell_I^k}\right)^\gamma.
\end{equation}
Suppose that $\mathcal F$ is a family of dyadic cubes in $\R^k$
satisfying the Carleson packing condition with constant $B$.
For each $s\in2^\Z$, set
\begin{equation}\label{eq:family-union}
 B_s=\bigcup_{\substack{Q\in\mathcal F\\\ell_Q=s}}Q.
\end{equation}
Then for every cube $I\subset\R^m$ and every fixed $C_1\ge1$,
\begin{equation}\label{eq:lift}
 \sum_{s\le C_1\ell_I}|I\cap\pi^{-1}(B_s)|\lesssim_{B,C_1}|I|.
\end{equation}
\end{lemma}
\end{samepage}

\begin{proof}
We first prove \eqref{eq:ainfty} for Borel sets $D$. Let
$I\subset\R^m$ be a cube. Applying the theorem of David and Semmes
\cite[Theorem 6.1 and Proposition 9.7]{DSmap} to the ball inscribed
in $I$, we obtain a measurable set $F\subset I$ with
$|F|\ge2\theta|I|$ and a linear map $\mathfrak L:\R^m\to\R^{m-k}$
of bounded norm such that the map
\[
 a\longmapsto(\pi(a),\mathfrak L(a))
\]
is bi-Lipschitz on $F$. Here $\theta>0$ and all the bounds are
independent of $I$.

The image of $F\cap\pi^{-1}(D)$ under the map $(\pi,\mathfrak L)$
is contained in $D\times\mathfrak L(I)$. Since this map is
bi-Lipschitz on $F$ and $\diam\mathfrak L(I)\lesssim\ell_I$, we have
\[
 |F\cap\pi^{-1}(D)|\le C|D|\ell_I^{m-k}.
\]
Choose $\eta>0$ so that $C\eta\le\theta$. If $|D|\le\eta\ell_I^k$,
then $|F\cap\pi^{-1}(D)|\le\theta|I|$. Since $|F|\ge2\theta|I|$,
we obtain
\begin{equation}\label{eq:pull-small}
 |D|\le\eta\ell_I^k\quad\Longrightarrow\quad
 |I\cap\pi^{-1}(D)|\le(1-\theta)|I|.
\end{equation}

Suppose that $|D|\le\eta\ell_I^k$. By repeatedly bisecting each
side of $I$, select the maximal subcubes $P$ satisfying
\[
 |P\cap\pi^{-1}(D)|>(1-\theta)|P|.
\]
By the Lebesgue differentiation theorem, these cubes cover almost
all of $I\cap\pi^{-1}(D)$.

Among the parents of the selected cubes, retain only the maximal
ones. These parents are pairwise disjoint. Each such parent $S$
has a selected child $P$. By the maximality of $P$,
\[
 |S\cap\pi^{-1}(D)|\le(1-\theta)|S|,\qquad
 |P\cap\pi^{-1}(D)|>(1-\theta)|P|.
\]

Since $\pi$ is Lipschitz and $\ell_S=2\ell_P$, there exists a
cube $R\subset\R^k$ of side length $C\ell_P$ containing $\pi(S)$,
where $C$ depends only on the dimensions and $\Lip(\pi)$. Observe
that
\[
 P\cap\pi^{-1}(D\cap R)=P\cap\pi^{-1}(D).
\]
Applying \eqref{eq:pull-small} to $P$ and $D\cap R$, we obtain
\[
 |D\cap R|>\eta\ell_P^k.
\]
Consequently, for every $y\in\pi(S)$,
\[
 M_{\rm HL}\one_D(y)\ge\frac{|D\cap R|}{|R|}>\frac{\eta}{C^k}.
\]
Thus $\pi(S)\subset D'$, where
\[
 D'=\{y\in\R^k:M_{\rm HL}\one_D(y)>c_1\eta\},\qquad c_1=C^{-k}.
\]

Since the cubes $S$ are pairwise disjoint and cover almost all of
$I\cap\pi^{-1}(D)$, we have
\begin{equation}\label{eq:pull-iterate}
 |I\cap\pi^{-1}(D)|
 =\sum_S|S\cap\pi^{-1}(D)|
 \le(1-\theta)\sum_S|S|
 \le(1-\theta)|I\cap\pi^{-1}(D')|,
\end{equation}
where the last inequality follows from $\pi(S)\subset D'$.
By the weak type $(1,1)$ estimate for the Hardy--Littlewood maximal
operator, $|D'|\le C_2|D|$, where $C_2\ge2$ is independent of $I$
and $D$.

Suppose first that $0<|D|\le\eta\ell_I^k$. Choose a positive
integer $n$ such that
\[
 C_2^{n-1}|D|\le\eta\ell_I^k<C_2^n|D|.
\]
Since the measure increases by a factor of at most $C_2$ at each
step, we may iterate \eqref{eq:pull-iterate} $n$ times. Thus, with
$\gamma=-\log(1-\theta)/\log C_2>0$, we obtain
\[
 |I\cap\pi^{-1}(D)|
 \le(1-\theta)^n|I|
 =C_2^{-n\gamma}|I|
 \le |I|\left(\frac{|D|}{\eta\ell_I^k}\right)^\gamma.
\]
If $|D|>\eta\ell_I^k$, the estimate is immediate. If $|D|=0$,
then $M_{\rm HL}\one_D\equiv0$, so $D'=\varnothing$ and hence
$|I\cap\pi^{-1}(D)|=0$. Thus the inverse image of every Borel
null set is null. Since every Lebesgue measurable set differs
from a Borel set by a subset of a Borel null set,
\eqref{eq:ainfty} holds for all Lebesgue measurable sets.

To prove \eqref{eq:lift}, fix a dyadic cube $R\subset\R^k$.
For $y\in R$, let
\[
 \mathcal N_R(y)=\sum_{\substack{Q\in\mathcal F\\Q\subset R}}\one_Q(y).
\]
We claim that
\begin{equation}\label{eq:pull-tail}
 |\{y\in R:\mathcal N_R(y)\ge n\}|
 \lesssim e^{-c_B n}|R|,\qquad n\ge1,
\end{equation}
where $c_B>0$ depends only on $B$.

Indeed, by the Carleson packing condition,
\[
 \int_R\mathcal N_R(y)\,dy
 =\sum_{\substack{Q\in\mathcal F\\Q\subset R}}|Q|\le B|R|.
\]
Set $n_0=\lceil 2B+1\rceil$. Along each descending chain of dyadic
cubes starting at $R$, stop at the $n_0$th cube in $\mathcal F$,
if there is one. The stopping cubes $P$ are pairwise disjoint and
their union is $\{y\in R:\mathcal N_R(y)\ge n_0\}$.
Consequently,
\[
 \sum_P|P|\le\frac1{n_0}\int_R\mathcal N_R(y)\,dy\le\frac12|R|.
\]

We now repeat the same argument in each $P$, counting only those
cubes in $\mathcal F$ strictly contained in $P$. At each step,
the total measure of the selected cubes decreases by at least a
factor of two. It follows by induction that
\[
 |\{y\in R:\mathcal N_R(y)\ge jn_0\}|
 \le2^{-j}|R|,\qquad j\ge0.
\]
Taking $j=\lfloor n/n_0\rfloor$, we obtain
\[
 |\{y\in R:\mathcal N_R(y)\ge n\}|
 \le2e^{-c_Bn}|R|,\qquad c_B=\frac{\log 2}{n_0}.
\]

Let $I\subset\R^m$ be a cube, and let $s_0$ be the largest dyadic
number satisfying $s_0\le C_1\ell_I$. Since $\pi$ is Lipschitz and
\[
 \tfrac12 C_1\ell_I<s_0\le C_1\ell_I,
\]
only a bounded number of dyadic cubes $R$ of side length $s_0$
intersect $\pi(I)$. For each such $R$, \eqref{eq:family-union} gives
\[
 \mathcal N_R(y)=\sum_{s\le s_0}\one_{B_s}(y),\qquad y\in R.
\]
Since $|R|=s_0^k\le C_1^k\ell_I^k$, it follows from
\eqref{eq:ainfty} and \eqref{eq:pull-tail} that
\[
 |I\cap\pi^{-1}(\{y\in R:\mathcal N_R(y)\ge n\})|
 \lesssim_{C_1}e^{-\gamma c_Bn}|I|.
\]
Consequently, summing first over $n\ge1$ and then over the bounded
number of cubes $R$, we obtain
\[
 \sum_{s\le C_1\ell_I}|I\cap\pi^{-1}(B_s)|
 =\sum_R\int_{I\cap\pi^{-1}(R)}\mathcal N_R(\pi(a))\,da
 \lesssim_{B,C_1}|I|.
\]
This proves \eqref{eq:lift} and completes the proof.
\end{proof}

\section{Packing transverse intersections}\label{sec:inc}
We estimate the contribution of transverse intersections using
cubes in the horizontal variables in place of balls. The proof
is independent of Sections~\ref{sec:jumps}--\ref{sec:proj}.

\begin{introdef}[Long and short disks]\label{def:long-short}
Let $0<k\le h$. The \emph{long disk} $\mathfrak D$ with center $x=(a,b)$,
radius $h$ and slope $V\in\R^{d\times m}$ is parametrized by
\begin{equation}\label{eq:long-param}
 X_{\mathfrak D}(t)=(a+t,b+Vt),\qquad t\in[-h,h)^m.
\end{equation}
The \emph{short disk} with center $z=(c,e)$ and radius $k$ is parametrized by
\begin{equation}\label{eq:short-param}
 X_z(s)=(c+s,e+U(z)s),\qquad \supnorm{s}\le k.
\end{equation}
The terms long and short refer to the radii in the horizontal variables.
The slope $V$ is arbitrary and need not equal $U(x)$. The slope of the
short disk is prescribed by the field $U$ at its center.
\end{introdef}

\begin{introdef}[Angular scale]\label{def:angular-scale}
If $U(z)\ne V$, the \emph{angular scale} of the two disks is the unique
dyadic number $q$ such that $q\le\|U(z)-V\|<2q$.
\end{introdef}

Fix a long disk $\mathfrak D$. At an intersection $X_{\mathfrak D}(t)=X_z(s)$,
\eqref{eq:contact} with $U(x)$ replaced by $V$ gives
\[
 e-b-V(c-a)=-(U(z)-V)s.
\]
At angular scale $q$ the vertical distance from the short center
to the plane containing $\mathfrak D$ is therefore at most
$2\sqrt m\,kq$. We sum first over the radii $k$ and then over
the angular scales $q$.

\begin{itemize}
\item At a fixed angular scale, short disks of many different radii
may meet $\mathfrak D$ near the same point. To each intersection
we associate a dyadic cube in $[-h,h)^m$ of side length $k$ containing
$t$. In Subsection~\ref{sec:sum-radii} we use the nesting of these
cubes to sum over all the short radii at once.

\item A short disk may meet long disks of many different slopes.
In Subsection~\ref{sec:tube-weight} we assign weights to the dyadic
angular scales for each short disk. Their sum is uniformly bounded.
We use the weights to estimate the contributions of tubes of
vertical width comparable to $kq$ about the short disk.
\end{itemize}
We deduce Theorem~\ref{thm:inc} from the packing estimate in
Lemma~\ref{lem:packing}.

\subsection{An estimate on the short centers}
Let $U$ satisfy \eqref{eq:vertical}. Fix $\eps>0$ with
$\sqrt m\,\eps L\le1/100$ and set $h_j=2^{-j}\eps$ for
$0\le j\le J$. For $z=(c,e)$ the average over the parameter
cube of side $2k$ is
\[
 C_k f(z)=\frac{1}{(2k)^m}\int_{\supnorm{s}\le k} f(X_z(s))\,ds .
\]
The integer $J\ge0$ is arbitrary. We take $h=h_i$ and
$k=h_j$ with $0\le i\le j\le J$, so $h_i\ge h_j$.

For $\supnorm{s}\le4\eps$, set $P_{c,s}(e)=e+U(c,e)s$.
By \eqref{eq:vertical},
\[
 |P_{c,s}(e)-P_{c,s}(e')| \approx|e-e'|.
\]
For fixed $w$, the map $e\mapsto w-U(c,e)s$ is a contraction.
Iteration from zero gives its unique fixed point $e=\mathcal I_{c,s}(w)$
as a limit of Borel functions. Thus $F_s(z)=X_z(s)$ has Borel inverse
$F_s^{-1}(u,w)=(u-s,\mathcal I_{u-s,s}(w))$.
Changing variables in $e$ and translating $c$ by $s$, we obtain
\begin{equation}\label{eq:adjoint}
 \int_{\R^{m+d}} g(F_s(z))\,dz\approx\int_{\R^{m+d}} g(y)\,dy
 \qquad(g\ge0,\ \supnorm{s}\le4\eps).
\end{equation}
Minkowski's inequality now gives $\|C_k f\|_r\lesssim\|f\|_r$
for $1\le r\le\infty$ and $0<k\le4\eps$.

We shall also use the following consequence of \eqref{eq:adjoint}
in Sections~\ref{sec:transfer} and~\ref{sec:full}. For $0<k\le4\eps$ set
\begin{equation}\label{eq:adjoint-average}
 \widetilde C_k v(y)=\frac{1}{(2k)^m}
       \int_{\supnorm{s}\le k}v(F_s^{-1}(y))\,ds .
\end{equation}
Applying \eqref{eq:adjoint} to $g(y)=f(y)v(F_s^{-1}(y))$ and
averaging in $s$ gives $\int v C_k f\approx\int f\widetilde C_k v$
for $f,v\ge0$. Hence $C_k^*v\approx\widetilde C_k v$ almost
everywhere for $v\ge0$.

Let $\Pi$ be a positive $\sigma$-finite Borel measure on the family
of long disks. Suppose the integral of their normalized measures
against $\Pi$ has density $\omega$, so that
\begin{equation}\label{inc:sup}
 \int f(y)\omega(y)\,dy
 =\int\frac{1}{(2h)^m}\int_{[-h,h)^m}
      f(X_{\mathfrak D}(t))\,dt\,d\Pi(\mathfrak D)
 \qquad(f\ge0).
\end{equation}
Taking $f=1$ gives $\int \omega(y)\,dy=\int d\Pi(\mathfrak D)$.

\smallskip\noindent
\emph{The short centers.}
Fix a long disk $\mathfrak D$ of radius $h_i$ and a point
$X_{\mathfrak D}(t)$ on it. The short disk of radius $h_j$ centered
at $z=(c,e)$ contains this point if and only if there is an $s$ such that
\[
 a+t=c+s,\qquad b+Vt=e+U(c,e)s,\qquad \supnorm{s}\le h_j.
\]
Write $\delta=c-a$ for the horizontal displacement of the short center.
The first equation gives $s=t-\delta$. For each $\delta$ with
$\supnorm{t-\delta}\le h_j$, the second equation determines $e$ uniquely.
Thus the short center is
\begin{equation}\label{eq:short-center}
 z=z(\mathfrak D,\delta,t)=(c,e_t),\qquad
 c=a+\delta,\qquad e_t=\mathcal I_{c,t-\delta}(b+Vt).
\end{equation}
Fix $0<\kappa\le1$. By Definition~\ref{def:transversality}, the intersection
is transverse if
\begin{equation}\label{inc:transverse}
 \smin(U(z)-V)\ge\kappa\|U(z)-V\|>0.
\end{equation}
In this case the two affine planes meet in an $(m-d)$-dimensional
affine plane, and the ratio of the largest to the smallest singular
value of $U(z)-V$ is at most $1/\kappa$.

For $i\le j\le J$ let
\[
 \mathcal C_j(\mathfrak D)=
 \{(\delta,t):t\in[-h,h)^m,\ \supnorm{t-\delta}\le h_j,\
                    \eqref{inc:transverse}\text{ holds}\},
\]
where $z$ in \eqref{inc:transverse} is given by \eqref{eq:short-center}.
Each pair $(\delta,t)\in\mathcal C_j(\mathfrak D)$ determines
the center $z$ of a short disk of radius $h_j$ and a point
$P=X_{\mathfrak D}(t)=X_z(t-\delta)$ where it meets $\mathfrak D$
transversely. We call the triple $\xi=(j,\delta,t)$ a
\emph{crossing} on $\mathfrak D$.

\begin{figure}[!htbp]
\centering
\begin{tikzpicture}[
    font=\small, line join=round, line cap=round, >=latex,
    long rim/.style={draw=navy,line width=.85pt},
    short rim/.style={draw=clay,line width=.85pt},
    hidden rim/.style={line width=.55pt,dash pattern=on 2.6pt off 2pt},
    vector/.style={->,line width=.85pt,shorten >=2.7pt,shorten <=2.4pt},
    point/.style={circle,draw=black,fill=black,line width=.75pt,inner sep=0pt,minimum size=4.9pt},
    other point/.style={point,fill=white}]
  \definecolor{clay}{RGB}{154,65,20}
  \def\longellipse{(0,0) ellipse [x radius=3.92cm,y radius=1.4cm]}
  \def\shortellipse{(0,0) ellipse [x radius=1.96cm,y radius=2.14cm]}
  \coordinate (X) at (0,0);
  \coordinate (Z) at (.375,1.70);
  \coordinate (P) at (1.2152,.63);
  \coordinate (Q) at (-1.2152,.63);
  \path[long rim,fill=navy!10] \longellipse;
  \begin{scope}
    \clip (-3,-1.4) rectangle (3,.63);
    \begin{scope}[shift={(Z)},xslant=.35046729]
      \path[fill=clay!7!navy!12] \shortellipse;
      \draw[short rim,hidden rim,draw=clay!65] \shortellipse;
    \end{scope}
  \end{scope}
  \begin{scope}
    \clip (-3,.63) rectangle (3,4);
    \begin{scope}[shift={(Z)},xslant=.35046729]
      \path[short rim,fill=clay!13] \shortellipse;
    \end{scope}
    \begin{scope}
      \clip[shift={(Z)},xslant=.35046729] \shortellipse;
      \draw[long rim,hidden rim,draw=navy!48] \longellipse;
    \end{scope}
  \end{scope}
  \draw[line width=1.1pt] (-1.69741,.63) -- (1.69741,.63);
  \node[navy] at (-2.63,-.11) {Long disk $\mathfrak D$};
  \node[clay] at (.75,2.98) {Short disk};
  \fill[navy] (X) circle (2pt) node[right=2pt] {$x$};
  \fill[clay] (Z) circle (2pt) node[above=2pt] {$z$};
  \node[point,label=above:$P$] at (P) {};
  \node[other point,label=above:$P'$] at (Q) {};
  \begin{scope}[xshift=7.92cm]
    \coordinate (a) at (0,-1);
    \coordinate (c) at (0,1.8);
    \coordinate (u) at (1.24,.8);
    \coordinate (uprime) at (-1.24,.8);
    \draw[clay!75!black,line width=.55pt] (-2,-.2) rectangle (2,3.8);
    \path[short rim,fill=clay!13] (c) circle[radius=2cm];
    \draw[clay,->,thin,shorten <=2.5pt] (c) -- node[above=1pt] {$h_j$} (2,1.8);
    \draw[black!42,thin] (-2,.8) -- (2,.8);
    \draw[line width=1.1pt] (-1.73205,.8) -- (1.73205,.8);
    \draw[vector,preaction={draw=white,line width=2.8pt}] (a) -- (c);
    \draw[vector,navy] (a) -- (u);
    \draw[vector,clay] (c) -- (u);
    \node[anchor=east] at (-.06,1.28) {$\delta=c-a$};
    \node[navy] at (.61,-.585) {$t$};
    \node[clay] at (1.12,1.39) {$s$};
    \fill[navy] (a) circle (2pt) node[below=2pt] {$a$};
    \fill[clay] (c) circle (2pt) node[above=2pt] {$c$};
    \draw[thin,black!65] (u) -- (2.17,.19) node[black,anchor=west,inner sep=2pt] {$a+t$};
    \draw[thin,black!65] (uprime) -- (-2.17,.19) node[black,anchor=east,inner sep=2pt] {$a+t'$};
    \node[point] at (u) {};
    \node[other point] at (uprime) {};
  \end{scope}
\end{tikzpicture}
\caption{The full short disk projects horizontally onto the square
$c+[-h_j,h_j]^2$. The part shown as an ellipse projects onto the region
bounded by the inscribed circle. The projections of $P$ and $P'$ are
$a+t$ and $a+t'$, respectively.}
\label{fig:crossing}
\end{figure}
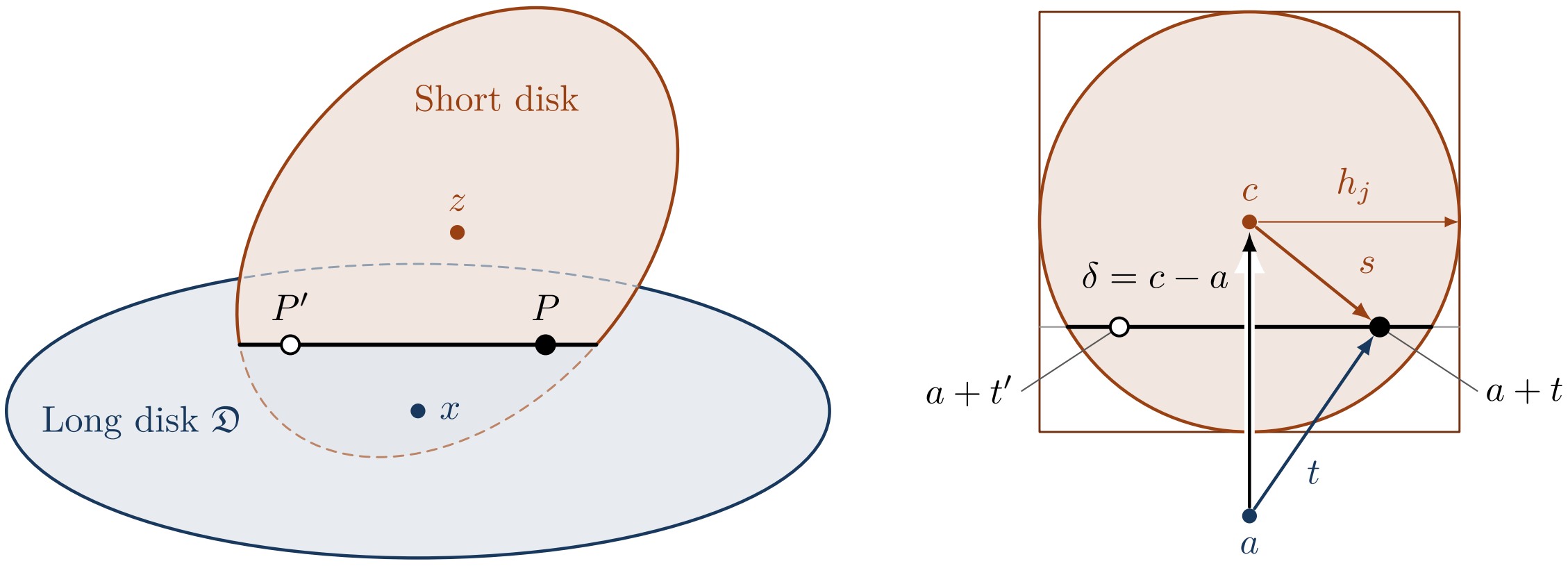

In Figure~\ref{fig:crossing} ($m=2$, $d=1$), the points $P$ and $P'$
on the common segment give two different crossings $(j,\delta,t)$ and
$(j,\delta,t')$ of the same two disks.

On the set of crossings on $\mathfrak D$, define the measure $\nu$ by
\begin{equation}\label{eq:crossing-measure}
 \int H(\xi)\,d\nu(\xi)
 =\sum_{j=i}^J h_j^{-m}\int_{\mathcal C_j(\mathfrak D)}
      H(j,\delta,t)\,d\delta\,dt \qquad(H\ge0).
\end{equation}
For each $j$, set $k=h_j$ and define the density $M_j$ on the short
centers by
\begin{equation}\label{inc:short}
 \int v(z)M_j(z)\,dz
 =\int_{i\le j}\frac{1}{(2h)^m}
 \int_{\mathcal C_j(\mathfrak D)} v(z)\,k^{-m}\,d\delta\,dt\,d\Pi(\mathfrak D)
 \qquad(v\ge0).
\end{equation}
Here $z=z(\mathfrak D,\delta,t)$ on the right. To see that $M_j$ exists
when $\omega\in L^r$, $1\le r<\infty$, drop the transversality condition
and set $s=t-\delta$. Then $z=F_s^{-1}(X_{\mathfrak D}(t))$.
Including all long disks in the integral and using \eqref{inc:sup},
we bound the right-hand side of \eqref{inc:short} by
\[
 k^{-m}\int_{\supnorm{s}\le k}\int \omega(y)v(F_s^{-1}(y))\,dy\,ds
 \lesssim k^{-m}\int_{\supnorm{s}\le k}\int \omega(F_s(z))v(z)\,dz\,ds
 =2^m\int v(z)C_k \omega(z)\,dz ,
\]
where the inequality follows from \eqref{eq:adjoint}. Thus the
measure in \eqref{inc:short} is absolutely continuous and
$0\le M_j\lesssim C_k \omega$ almost everywhere. In particular,
$M=\max_{0\le j\le J}M_j$ belongs to $L^r$, with a bound that
may depend on $J$.

\begin{theorem}[Transverse intersections]\label{thm:inc}
The following bounds hold uniformly in $J$ and $\Pi$ whenever
the respective right-hand sides are finite.
\par\nobreak\noindent\begin{minipage}[c]{.47\linewidth}
\begin{equation}\label{inc:weak}
 \tau|\{M>\tau\}|\lesssim\|\omega\|_1 \quad(\tau>0),\vphantom{\sqrt{2}}
\end{equation}
\end{minipage}\hfill%
\begin{minipage}[c]{.52\linewidth}
\begin{equation}\label{inc:strong}
 \|M\|_r\lesssim_r\|\omega\|_r \quad(1<r<1+\sqrt2).\vphantom{\sqrt{2}}
\end{equation}
\end{minipage}\par\nobreak\smallskip\noindent
The implicit constants also depend on $m,d$ and $\kappa$.
\end{theorem}

For the maximal theorem we use \eqref{inc:strong} with $r=2$.
The bound is uniform in the slopes of the long disks because we
estimate the volume of the union over all long disks before
integrating against $\Pi$.

\subsection{Two projections of a family of intersections}
Let $E\subset\R^{m+d}$ be a Borel set of finite measure, partitioned
into Borel sets $E_0,\ldots,E_J$, and set $f_j=\one_{E_j}$. On each
fixed long disk $\mathfrak D$ define $d\mu(\xi)=f_j(z)\,d\nu(\xi)$.
Here $j$ is the first coordinate of $\xi=(j,\delta,t)$, so $\mu$
counts crossings at all the short radii.

Let $J_t$ be the half-open dyadic subcube of $[-h,h)^m$ of side $k=h_j$
containing $t$. We suppress its dependence on $j$. Its image
$X_{\mathfrak D}(J_t)=\{(a+v,b+Vv):v\in J_t\}$ is a portion of the long disk
containing $X_{\mathfrak D}(t)$. For a family $\mathcal F$ of pairs $(\mathfrak D,\xi)$ set
$\mathcal F_{\mathfrak D}=\{\xi:(\mathfrak D,\xi)\in\mathcal F\}$. For any family $\mathcal A$ of crossings
on one disk write $J(\mathcal A)=\bigcup_{\xi\in\mathcal A}J_t$. Define
\begin{equation}\label{eq:both-projections}
 \DiskImage(\mathcal F)=\bigcup_{(\mathfrak D,\xi)\in\mathcal F}X_{\mathfrak D}(J_t),\qquad
 \CenterImage(\mathcal F)=\{z:(\mathfrak D,\xi)\in\mathcal F\}.
\end{equation}
For each crossing, the first set in \eqref{eq:both-projections}
includes the image of the whole cell $J_t$. The second includes
only the short center. We use Lebesgue outer measure for both sets.

\begin{lemma}[Packing and projections]\label{lem:packing}
For every $1/2<\beta<2-\sqrt2$ there exist finite nonnegative Borel
functions $\RowDens(\mathfrak D,\xi)$ and $\ColDens(\mathfrak D,\xi)$, depending on $\beta$ and
the $E_j$ and independent of $\Pi$, such that
\begin{equation}\label{inc:proj}
 |\DiskImage(\{\RowDens>s\})|\lesssim_\beta |E|/s\quad(s>0),\qquad
 |\CenterImage(\{\ColDens>s_1\})|\lesssim_\beta |E|/s_1\quad(s_1\ge1).
\end{equation}
Here $\{\RowDens>s\}$ and $\{\ColDens>s_1\}$ are sets of pairs $(\mathfrak D,\xi)$.
For fixed $\mathfrak D$ we write $\RowDens(\xi)$ and $\ColDens(\xi)$.
Let $s,s_1>0$ and let $\mathcal F$ be a Borel family of pairs on which
$\RowDens\le s$ and $\ColDens\le s_1$. Then for every long disk $\mathfrak D$,
\begin{equation}\label{inc:mass}
 \mu(\mathcal F_{\mathfrak D})\lesssim_\beta
 \min(s,s_1)^\beta s_1^{1-\beta}|J(\mathcal F_{\mathfrak D})|.
\end{equation}
\end{lemma}

We first fix $s_1$ and use $\CenterImage$ to exclude a small set
of short centers. We then use $\DiskImage$ to estimate the contribution
of each level set of $\RowDens$ on the long disks.

\begin{proof}[Proof of Theorem~\ref{thm:inc} assuming Lemma~\ref{lem:packing}]
Fix $1/2<\beta<2-\sqrt2$, $u>0$ and a Borel set
$E\subset\{M>u\}$ of finite measure.
Using Borel versions of the $M_j$, assign each $z\in E$ to the first
$j$ for which $M_j(z)=M(z)$. By \eqref{inc:proj} and outer regularity,
we can fix $s_1\ge1$, depending only on $\beta,m,d,\kappa$, and cover
$\CenterImage(\{\ColDens>s_1\})$ by a Borel set $S$ of measure at most $|E|/2$.
Let $\mathcal F$ consist of the pairs with $z\in E_j\setminus S$.
Then $\ColDens\le s_1$ on $\mathcal F$ and \eqref{inc:short} gives
\[
 \frac{u}{2}|E|\le\int_{E\setminus S}M
 =\sum_j\int_{E_j\setminus S}M_j
 =\int\frac{\mu(\mathcal F_{\mathfrak D})}{(2h)^m}\,d\Pi(\mathfrak D).
\]

Let $\mathcal F_0$ be the part of $\mathcal F$ with $\RowDens>1/2$, and for $n\ge1$
let $\mathcal F_n$ be the part with $2^{-n-1}<\RowDens\le2^{-n}$. The part with $\RowDens=0$ has zero
$\mu$-measure by \eqref{inc:mass} as $s\downarrow0$. For $n\ge0$
cover $\DiskImage(\{\RowDens>2^{-n-1}\})$ by a Borel set $L_n$ of measure
at most $C_\beta 2^n|E|$, using \eqref{inc:proj} and outer regularity.
By \eqref{inc:mass}, the mass of $\mathcal F_n$ on $\mathfrak D$ is bounded by
$C_\beta 2^{-n\beta}$ times the measure of the union of its cells.
For $n=0$ apply \eqref{inc:mass} first on $\mathcal F_0\cap\{\RowDens\le s\}$
and let $s\to\infty$. Since the images of these cells lie in $L_n$,
\eqref{inc:sup} gives
\[
 u|E|\lesssim_\beta\sum_{n\ge0}2^{-n\beta}\int_{L_n}\omega .
\]
This proves \eqref{inc:weak} by summing the geometric series.

For \eqref{inc:strong}, the condition $1<r<1+\sqrt2$ allows us to
choose $\beta$ as above with $\beta>1/r'$, and then
$r<p_0<1/(1-\beta)$. Split each integral
in this bound at $\omega=u$. H\"older's inequality on
$\{\omega\le u\}$ and the convergence of
$\sum_n2^{-n(\beta-1/p_0')}$ give
\[
 u|E|\lesssim_r\int_{\{\omega>u\}}\omega+
 |E|^{1/p_0'}\left(\int_{\{\omega\le u\}}\omega^{p_0}\right)^{1/p_0}.
\]
Divide by $u$, apply Young's inequality and take the supremum over $E$.
It follows that
$|\{M>u\}|\lesssim_r u^{-1}\int_{\{\omega>u\}}\omega
+u^{-p_0}\int_{\{\omega\le u\}}\omega^{p_0}$.
Integrating against $ru^{r-1}\,du$ proves \eqref{inc:strong} by Tonelli's
theorem, since $1<r<p_0$.
\end{proof}

\subsection{Geometry on a long disk}\label{sec:long-geometry}
To prove Lemma~\ref{lem:packing}, we compare the heights of the
two affine planes above the same horizontal point $v$. For $z=(c,e)$ set
\[
\begin{aligned}
 Y_{\mathfrak D}(v)&=b+V(v-a),&Y_z(v)&=e+U(z)(v-c),\\
 F(v)&=\|U(v,Y_{\mathfrak D}(v))-V\|,&G_z(v)&=\|U(v,Y_z(v))-U(z)\|.
\end{aligned}
\]
At a crossing let $D=U(z)-V$, $\Delta=\|D\|$ and let $q=q_\xi$
be the unique dyadic number with $q\le\Delta<2q$. Since the planes meet
above $a+t=c+s$, we have $Y_z(v)-Y_{\mathfrak D}(v)=D(v-c-s)$. When
$\supnorm{v-c}\le5\eps$, it follows that
$L|Y_z(v)-Y_{\mathfrak D}(v)|\le6\sqrt m\,\eps L\Delta\le0.06\Delta$.
At $v=c$ the bound improves to $0.01\Delta$. Thus
\begin{equation}\label{inc:geom}
 0.99\Delta\le F(c)\le1.01\Delta,\qquad
 |F(v)-G_z(v)|\le1.06\Delta,\qquad F(v)+G_z(v)\ge0.94\Delta.
\end{equation}

Transversality allows us to replace $d$ coordinates of $t$ by the
coordinates of $e_t$. Fix $\mathfrak D,j,\delta$, so that $c=a+\delta$ is fixed.
Let $H$ be a Borel subset of a cube of side $\ell$ such that
$(\delta,t)\in\mathcal C_j(\mathfrak D)$ and $\Delta\ge\Delta_0>0$ for every $t\in H$.
We claim that
\begin{equation}\label{inc:local}
 \int_H v_0(e_t)\,dt\lesssim_\kappa
 \ell^{m-d}\Delta_0^{-d}\int_{\R^d} v_0(e)\,de\qquad(v_0\ge0).
\end{equation}
By the Cauchy--Binet argument following
Definition~\ref{def:transversality}, at each $t\in H$ there is a set
$I$ of $d$ column indices with $\smin(D_I)\gtrsim_\kappa\Delta$.
Partition $H$ into at most $\binom md$ Borel sets so that the same
$I$ works throughout each set.

On each set fix the coordinates outside $I$. For $t,t'$ on the same slice take
$D=U(c,e_t)-V$. Since $P_{c,t-\delta}(e_t)=b+Vt$, we have
$P_{c,t'-\delta}(e_t)=b+Vt+U(c,e_t)(t'-t)$. Consequently
\[
 c_\kappa\Delta_0|t-t'|\le |D(t'-t)|
 =|P_{c,t'-\delta}(e_t)-P_{c,t'-\delta}(e_{t'})|
 \le1.01|e_t-e_{t'}|.
\]
On each slice the inverse of $t\mapsto e_t$ has Lipschitz constant
at most $C_\kappa/\Delta_0$. Apply the corresponding volume estimate
on each slice and integrate in the remaining $m-d$ coordinates
to obtain \eqref{inc:local}. If $e_t\in A$ throughout $H$ for a
Borel set $A$, replacing $v_0$ by $v_0\one_A$ restricts the integral
on the right to $A$. In particular, integrating in $\delta$ and
letting $\Delta_0\downarrow0$ shows that a null set of short centers
has zero mass on every long disk.

\subsection{Packing at one angular scale}\label{sec:sum-radii}
Fix a long disk $\mathfrak D$. We first estimate the contribution of all
short disks whose slopes satisfy $q\le\|U(z)-V\|<2q$, where $q>0$
is dyadic. Throughout this subsection let $0<\theta<1$.

For $r=h_j$, $0\le j\le J$, let $Q_r(c)$ be the half-open cube of
side length $r$ on the grid $r\Z^m$ containing $c$. For fixed $c$,
the cubes $9Q_r(c)$ are nested. For a measurable set $A$, a cube $Q$
and a Borel function $g$ on $Q$, write
\begin{equation}\label{inc:fractions}
 \fracOn{A}{Q}=\frac{|A\cap Q|}{|Q|},\qquad
 \pi_{g,Q}(v)=\fracOn{\{g\le g(v)\}}{Q}\quad(v\in Q).
\end{equation}
Then
\begin{equation}\label{inc:rank}
 |\{v\in Q:\pi_{g,Q}(v)\le u\}|\le u|Q|\quad(0<u<1),\qquad
 \int_Q\pi_{g,Q}^{-\theta}\le\frac{|Q|}{1-\theta}.
\end{equation}
Indeed, the set on the left is the union of all sublevel sets
$\{g\le t\}$ in $Q$ of measure at most $u|Q|$. These sets are nested,
so a countable subfamily has the same union. The second inequality
follows by integrating the first.

Set $a_0(\xi)=\fracOn{\{G_z\le8\Delta\}}{9Q_k(c)}$. For $v\in9Q_k(c)$
we have $\supnorm{v-c}\le5k$. Hence, by \eqref{inc:geom}, if
$F(v)\le F(c)$, then $G_z(v)\le F(c)+1.06\Delta\le2.07\Delta$.
It follows that $\pi_{F,9Q_k(c)}(c)\le a_0(\xi)$.

We claim that $a_0^{-\theta}$ is $\mu$-integrable on each long disk.
Indeed, fix $j$ and a cube $Q$ of side length $k=h_j$ on the grid
$k\Z^m$. Since $d\delta=dc$ and the set of admissible $t$ for each
$c$ has measure at most $(2k)^m$, \eqref{inc:rank} gives
\[
 k^{-m}\int_{Q-a}
 \int_{\{t:(\delta,t)\in\mathcal C_j(\mathfrak D)\}}
 a_0(j,\delta,t)^{-\theta} f_j(z)\,dt\,d\delta
 \le 2^m\int_Q\pi_{F,9Q}(c)^{-\theta}\,dc
 \lesssim_\theta |Q|.
\]
Only finitely many $j$ occur, and $c$ ranges over a bounded set for
each $j$. This proves the claim. In particular, $a_0>0$ for $\mu$-almost every crossing. We take
$a_0^0=1$ and interpret negative powers of zero as $+\infty$.

Recall that $q_\xi$ denotes the angular scale of the crossing $\xi$,
that is, the unique dyadic number satisfying
$q_\xi\le\|U(z)-V\|<2q_\xi$. Let $I$ range over the dyadic subcubes of
$[-h,h)^m$ containing $J_t$, including $J_t$ itself. For $\alpha=0,\theta$
define
\begin{equation}\label{inc:band}
 \BandDens_\alpha(\xi)=\max_{I\supseteq J_t}\frac1{|I|}
 \int_{\substack{q_{\xi'}=q_\xi,\ t'\in I\\ k'\ge\ell_I}}
 a_0(\xi')^{-\alpha}\,d\mu(\xi').
\end{equation}
Here $\xi'=(j',\delta',t')$ is a crossing on the same long disk
$\mathfrak D$, and $k'=h_{j'}$. The integral includes all crossings at the
same angular scale as $\xi$ for which the intersection point lies
in $X_{\mathfrak D}(I)$ and the short radius is at least $\ell_I$.
In particular, $J_t\subseteq I\subseteq J_{t'}$.

\smallskip\noindent
\emph{Summing over the radii.}
Let $\mathcal A$ be a Borel family of crossings on $\mathfrak D$ at the same
angular scale $q$. Suppose that $\BandDens_0\le s$, $\BandDens_\theta\le s_1$
and $a_0\le u$ on $\mathcal A$. Then
\begin{equation}\label{inc:oneangle}
 \mu(\mathcal A)\lesssim\min(s,s_1u^\theta)|J(\mathcal A)|.
\end{equation}
Assume that $\mathcal A\ne\varnothing$. Partition $[-h,h)^m$ into maximal
dyadic cubes $Q$ which contain no cell $J_t$ with $\xi\in\mathcal A$.
Such a partition exists since every cell has side length at least $h_J$.

Fix one such cube $Q$ and let $I$ be its dyadic parent. By maximality,
$I$ contains a cell $J_{t_*}$ for some $\xi_*\in\mathcal A$. On the other hand,
for every $\xi\in\mathcal A$ with $t\in Q$, we have $Q\subsetneq J_t$ by the
choice of $Q$. Hence $I\subseteq J_t$ and $k\ge\ell_I$.
Applying \eqref{inc:band} at $\xi_*$ with this choice of $I$ gives
\[
 \mu(\{\xi\in\mathcal A:t\in Q\})
 \le |I|\min\{\BandDens_0(\xi_*),u^\theta\BandDens_\theta(\xi_*)\}
 \le 2^m|Q|\min(s,s_1u^\theta).
\]
The cubes $Q$ contributing to the sum are disjoint and contained in
$J(\mathcal A)$. Summing over $Q$ proves \eqref{inc:oneangle}.

\smallskip\noindent
\emph{The two projections.}
We now prove \eqref{inc:proj} with $\BandDens_0$ and $\BandDens_\theta$ in place
of $\RowDens$ and $\ColDens$, respectively. Both estimates follow from the weak
$(1,1)$ inequality for the Hardy--Littlewood maximal function in the
vertical variable.

Fix $0<\theta<1$ and $v\in\R^m$. Recall that $Y_z(v)=e+U(z)(v-c)$
is the height above $v$ of the affine plane containing the short disk
centered at $z=(c,e)$. Since $v\in9Q_k(c)$ if and only if $c\in9Q_k(v)$,
we define a measure $\sigma_v$ on $\R^d$ by
\[
 \sigma_v(A)=\sum_{j=0}^J k^{-m}\int_{9Q_k(v)}
 \int_{\substack{(c,e)\in E_j\\Y_z(v)\in A}}
 \pi_{G_z,9Q_k(c)}(v)^{-\theta}\,de\,dc,
\]
where $A\subseteq\R^d$ is Borel and $k=h_j$. By Tonelli's theorem
and \eqref{inc:rank},
\[
 \int_{\R^m}\sigma_v(\R^d)\,dv
 =\sum_{j=0}^J k^{-m}\int_{E_j}\int_{9Q_k(c)}
 \pi_{G_z,9Q_k(c)}(v)^{-\theta}\,dv\,dz
 \lesssim_\theta\sum_{j=0}^J|E_j|=|E|.
\]
Set $T(v,w)=\sup_{b>0} b^{-d}\sigma_v(B(w,b))$. Since the supremum
may be taken over positive rational $b$, $T$ is Borel. Applying the
weak $(1,1)$ maximal inequality in $w$ and integrating in $v$ gives
\[
 |\{(v,w):T(v,w)>s\}|
 \lesssim s^{-1}\int_{\R^m}\sigma_v(\R^d)\,dv
 \lesssim_\theta |E|/s.
\]

We claim that $\BandDens_0(\xi)\lesssim T(v,w)$ for every
$(v,w)\in X_{\mathfrak D}(J_t)$ and that $\BandDens_\theta(\xi)\lesssim T(c,e_t)$.
Fix a cube $I$ in \eqref{inc:band} and let $\xi'=(j',\delta',t')$ be
a crossing in the integral. Thus $t,t'\in I$, $k\le\ell_I\le k'$ and
$q_{\xi'}=q_\xi=q$. For either $(v,w)\in X_{\mathfrak D}(J_t)$ or
$(v,w)=(c,e_t)$, we have $\supnorm{v-a-t}\le k$ and
$|Y_{\mathfrak D}(v)-w|\le\sqrt m\,k\Delta$. Since $t,t'\in I$,
it follows that $\supnorm{v-a-t'}\le2\ell_I$. Consequently,
$\supnorm{v-c'}\le2\ell_I+k'\le3k'$, so $c'\in9Q_{k'}(v)$. Moreover,
\[
 |Y_{z'}(v)-w|
 \le |Y_{z'}(v)-Y_{\mathfrak D}(v)|+|Y_{\mathfrak D}(v)-w|
 \le \sqrt m(2\ell_I\Delta'+k\Delta)
 \le 6\sqrt m\,\ell_I q.
\]
When $v=c$, we also obtain from \eqref{inc:geom} that
$G_{z'}(c)\le F(c)+1.06\Delta'\le1.01\Delta+1.06\Delta'<8\Delta'$,
since $\Delta,\Delta'\in[q,2q)$. Thus
$\pi_{G_{z'},9Q_{k'}(c')}(c)\le a_0(\xi')$.

Take $(v,w)\in X_{\mathfrak D}(J_t)$ when $\alpha=0$ and $(v,w)=(c,e_t)$
when $\alpha=\theta$. In either case,
$a_0(\xi')^{-\alpha}\le\pi_{G_{z'},9Q_{k'}(c')}(v)^{-\theta}$.
Let $B=B(w,8\sqrt m\,\ell_I q)$. Fix $j',\delta'$ with
$k'\ge\ell_I$ and set
$H=\{t'\in I:(\delta',t')\in\mathcal C_{j'}(\mathfrak D),\ q_{\xi'}=q\}$.
We need only consider $H\ne\varnothing$, in which case $c'\in9Q_{k'}(v)$.
Since $\Delta'\ge q$ on $H$, applying \eqref{inc:local} with $\Delta_0=q$ gives
\[
 \int_H a_0(\xi')^{-\alpha}f_{j'}(c',e_{t'})\,dt'
 \lesssim_\kappa \ell_I^{m-d}q^{-d}
 \int_{\substack{(c',e')\in E_{j'}\\Y_{z'}(v)\in B}}
 \pi_{G_{z'},9Q_{k'}(c')}(v)^{-\theta}\,de',
\]
where $z'=(c',e')$ on the right. Multiplying by $k'^{-m}/|I|$,
integrating in $d\delta'=dc'$ and summing over $j'$ with $k'\ge\ell_I$,
we obtain
\[
 \frac1{|I|}\int_{\substack{q_{\xi'}=q,\ t'\in I\\ k'\ge\ell_I}}
 a_0(\xi')^{-\alpha}\,d\mu(\xi')
 \lesssim_\kappa \frac{\sigma_v(B)}{(\ell_I q)^d}\lesssim T(v,w).
\]
Taking the maximum over $I$ proves the claim. The weak $(1,1)$ estimate
for $T$ now gives \eqref{inc:proj} for $\BandDens_0$ and $\BandDens_\theta$.

\subsection{A weight on the angular scales}\label{sec:tube-weight}
Fix a long disk $\mathfrak D$. For a crossing $\xi$ at angular scale $q$,
\eqref{inc:geom} implies that on $9Q_r(c)$, with $k\le r\le\eps$,
\[
 \{G_z\le q/8\}\subseteq\{q/2\le F\le3q\}
 \subseteq\{G_z\le16q\}.
\]
The function $F$ depends only on the long disk. Thus the sets
$\{q/2\le F\le3q\}$ have bounded overlap as $q$ ranges over the
dyadic numbers. To sum \eqref{inc:oneangle} over $q$, we must also
consider scales at which $\{G_z\le q/8\}$ occupies a much smaller
fraction of $9Q_r(c)$ than $\{G_z\le16q\}$. For these scales we
use a weight depending only on the short disk and the angular scale.

Fix $1/2<\beta<2-\sqrt2$ and set $p=\sqrt2$. Since
$\beta/(1-\beta)<p<2-\beta$, we may choose $\zeta>0$ sufficiently
small that, with $\theta=1-\zeta$,
\[
 1<\ell_*:=(1+3\zeta)\left(\frac{\beta}{1-\beta}+\zeta\right)
 <p<1+\theta(1-\beta).
\]
In what follows the implicit constants may depend on $\beta$.

Fix a short disk with center $z=(c,e)$ and radius $k=h_j$.
For each dyadic number $0<u<1$, consider all dyadic numbers
$\lambda>0$ for which there exists a radius $r\in\{h_j,h_{j-1},\ldots,h_0\}$
satisfying
\begin{equation}\label{inc:list}
 \fracOn{\{G_z\le16\lambda\}}{9Q_r(c)}>u,\qquad
 \fracOn{\{G_z\le\lambda/8\}}{9Q_r(c)}<\frac{u^p}{4}.
\end{equation}
For each fixed $r$ there are at most seven such dyadic numbers.
Indeed, if $\lambda_2\ge128\lambda_1$, then
$\{G_z\le16\lambda_1\}\subseteq\{G_z\le\lambda_2/8\}$, contradicting
\eqref{inc:list}.

For each such $\lambda$, choose the smallest radius $r$ satisfying
both inequalities in \eqref{inc:list}. Order the $\lambda$'s by
increasing radius and, for equal radii, by increasing $\lambda$.
Let $n_u(\lambda)$ be the position of $\lambda$ in this order,
starting with $1$. Set $n_u(\lambda)=\infty$ if no such radius exists.
If $q$ satisfies \eqref{inc:list} at a radius $r\le R$, then each
$\lambda$ preceding $q$ satisfies \eqref{inc:list} at a radius at most $R$.

Define
\[
 w_{j,z}(\lambda)=\sup_{\substack{u\in2^\Z\\0<u<1}}
 u^\zeta n_u(\lambda)^{-1-\zeta},\qquad w_\xi=w_{j,z}(q_\xi).
\]
Then $0\le w_{j,z}(\lambda)\le1$, and
\begin{equation}\label{inc:sumw}
 \sum_{\lambda\in2^\Z} w_{j,z}(\lambda)
 \le\sum_{\substack{u\in2^\Z\\0<u<1}}u^\zeta
 \sum_{n=1}^\infty n^{-1-\zeta}\lesssim_\zeta1 .
\end{equation}

\subsection{The two weighted estimates}\label{sec:weighted}
Fix a long disk $\mathfrak D$ of radius $h=h_i$. For each fixed displacement
$\delta$ define the measure $\mu_\delta$ by
\[
 \int g(\xi)\,d\mu_\delta(\xi)
 =\sum_{j=i}^J h_j^{-m}
 \int_{\{t:(\delta,t)\in\mathcal C_j(\mathfrak D)\}}
 g(j,\delta,t)f_j(z)\,dt\qquad(g\ge0),
\]
where $z=z(\mathfrak D,\delta,t)$. Thus $d\mu=d\mu_\delta\,d\delta$.
For each crossing $\xi=(j,\delta,t)$ set
\[
 \FiberDens(\xi)=\int_{k'\ge k}[w_{\xi'}]^\zeta\,d\mu_\delta(\xi'),\qquad
 \CellDens(\xi)=\int_{J_{t'}\supseteq J_t}
       \frac{w_{\xi'}}{|J_{t'}|}\,d\mu(\xi').
\]
In the first integral we fix the horizontal coordinate $c=a+\delta$
of the short center and sum over all radii $k'\ge k$. In the second
integral we allow the horizontal coordinate to vary and sum over all
cells $J_{t'}$ containing $J_t$, including $J_t$ itself. Both integrals
include all angular scales.

We now define the functions in Lemma~\ref{lem:packing} by
\[
 \RowDens=\max\{\BandDens_0,\CellDens\},\qquad \ColDens=\max\{\BandDens_\theta,\FiberDens\}.
\]
Both functions are finite by \eqref{inc:rank}, since $w_\xi\le1$
and there are only finitely many radii. They are Borel
since their definitions involve only integrals of Borel functions
and countably many comparisons. We have proved \eqref{inc:proj}
for $\BandDens_0$ and $\BandDens_\theta$. It remains to estimate
$\DiskImage(\{\CellDens>s\})$ and $\CenterImage(\{\FiberDens>s_1\})$.

\smallskip\noindent
\emph{Short centers.}
Set $q_1=1/\zeta$. We shall prove that
$|\CenterImage(\{\FiberDens>s_1\})|\lesssim_\beta s_1^{-q_1}|E|$ for $s_1>0$.
Let $A_b^v$ denote normalized averaging over balls of radius $b$
in the vertical variable. For each dyadic $\lambda>0$ set
\[
 \mathcal V_\lambda
 =\sum_{j=0}^J A^v_{C_0h_j\lambda}
       \big(f_j[w_{j,\cdot}(\lambda)]^\zeta\big),\qquad C_0=16\sqrt m .
\]

Fix a crossing $\xi=(j,\delta,t)$ and write $z=(c,e_t)$. Every
crossing $\xi'=(j',\delta,t')$ in the integral defining $\FiberDens(\xi)$
has the same horizontal coordinate $c$. Hence by \eqref{inc:geom},
\[
 0.99\Delta\le F(c)\le1.01\Delta,\qquad
 0.99\Delta'\le F(c)\le1.01\Delta'.
\]
In particular, $\Delta'\approx\Delta$, and there are at most two
possible dyadic values of $q_{\xi'}$. Suppose $q_{\xi'}=\lambda$.
Since $k'\ge k$, we have
\[
 |e_{t'}-e_t|
 \le |e_{t'}-Y_{\mathfrak D}(c)|+|e_t-Y_{\mathfrak D}(c)|
 \le \sqrt m(k'\Delta'+k\Delta)< C_0k'\lambda.
\]
Applying \eqref{inc:local} on the cube $\supnorm{t'-\delta}\le k'$
with $\Delta_0=\lambda$, we obtain
\begin{equation}\label{eq:fiber-local}
 k'^{-m}\int_{\substack{(\delta,t')\in\mathcal C_{j'}(\mathfrak D)\\q_{\xi'}=\lambda}}
 f_{j'}(c,e_{t'})[w_{\xi'}]^\zeta\,dt'
 \lesssim_\kappa \frac{1}{(k'\lambda)^d}
 \int_{B(e_t,C_0k'\lambda)}
 f_{j'}(c,e')[w_{j',(c,e')}(\lambda)]^\zeta\,de'.
\end{equation}
Summing first over $i\le j'\le j$ and then over the possible values
of $\lambda$ gives
$\FiberDens(\xi)\lesssim_\kappa\sup_{\lambda\in2^\Z}\mathcal V_\lambda(z)$.

Let $g\ge0$ with $\|g\|_{q_1'}=1$, and let $M^v$ denote the
Hardy--Littlewood maximal operator in the vertical variable.
By Fubini's theorem and H\"older's inequality,
\[
 \begin{aligned}
 \int\mathcal V_\lambda g
 &=\sum_{j=0}^J\int_{E_j}[w_{j,z}(\lambda)]^\zeta
                   A^v_{C_0h_j\lambda}g(z)\,dz\\
 &\le\sum_{j=0}^J\int_{E_j}[w_{j,z}(\lambda)]^\zeta M^vg(z)\,dz\\
 &\le\left(\sum_{j=0}^J\int_{E_j}w_{j,z}(\lambda)\,dz\right)^{1/q_1}
          \|M^vg\|_{q_1'}.
 \end{aligned}
\]
In the last inequality we used the disjointness of the $E_j$ and
the identity $\zeta q_1=1$. Since $\|M^vg\|_{q_1'}\lesssim_{q_1}1$,
duality and \eqref{inc:sumw} yield
\[
 \sum_{\lambda\in2^\Z}\|\mathcal V_\lambda\|_{q_1}^{q_1}
 \lesssim_{q_1}\sum_{j=0}^J\int_{E_j}
                    \sum_{\lambda\in2^\Z}w_{j,z}(\lambda)\,dz
 \lesssim_\beta |E|.
\]
Consequently, by Chebyshev's inequality,
\begin{equation}\label{eq:fiber-cheb}
 |\CenterImage(\{\FiberDens>s_1\})|
 \lesssim s_1^{-q_1}\sum_{\lambda\in2^\Z}\|\mathcal V_\lambda\|_{q_1}^{q_1}
 \lesssim_\beta s_1^{-q_1}|E|.
\end{equation}
Since $q_1>1$, this proves the desired estimate for $s_1\ge1$.

\smallskip\noindent
\emph{Long disks.}
We shall prove that $|\DiskImage(\{\CellDens>s\})|\lesssim_\beta s^{-1}|E|$
for every $s>0$. For each short disk with center $z=(c,e)$ and
radius $k=h_j$, and each dyadic $\lambda>0$, define the tube
\[
 \mathcal T(j,z,\lambda)=
 \{(v,w):\supnorm{v-c}\le2k,\ |w-Y_z(v)|\le C_0k\lambda\}.
\]
Each vertical section over the horizontal cube is a ball of radius
$C_0k\lambda$, so $|\mathcal T(j,z,\lambda)|\approx k^{m+d}\lambda^d$.
Set
\begin{equation}\label{eq:tube-sum}
 W_*(y)=\sum_{j=0}^J\sum_{\lambda\in2^\Z}
 \int_{E_j}\frac{w_{j,z}(\lambda)}{|\mathcal T(j,z,\lambda)|}
          \one_{\mathcal T(j,z,\lambda)}(y)\,dz.
\end{equation}
By Tonelli's theorem and \eqref{inc:sumw},
$\int W_*(y)\,dy=\sum_{j=0}^J\int_{E_j}\sum_{\lambda\in2^\Z}
 w_{j,z}(\lambda)\,dz\lesssim_\beta |E|$.

We claim that $\CellDens(\xi)\lesssim_\kappa W_*(y)$ for every
$y\in X_{\mathfrak D}(J_t)$. Write $y=X_{\mathfrak D}(u)$ with $u\in J_t$.
For every crossing $\xi'$ in the integral defining $\CellDens(\xi)$,
we have $u\in J_t\subseteq J_{t'}$. Hence
\[
 \supnorm{a+u-c'}\le\supnorm{u-t'}+\supnorm{t'-\delta'}\le2k',\quad
 |Y_{z'}(a+u)-Y_{\mathfrak D}(a+u)|\le\Delta'|u-t'|\le\sqrt m\,k'\Delta'.
\]
Thus $y\in\mathcal T(j',z',\lambda)$ whenever $q_{\xi'}=\lambda$.

Fix $j',\delta'$ and $\lambda$. The factor $k'^{-2m}$ below comes
from $k'^{-m}$ in $d\mu$ and $1/|J_{t'}|=k'^{-m}$ in $\CellDens$.
Applying \eqref{inc:local} on $\supnorm{t'-\delta'}\le k'$
with $\Delta_0=\lambda$, we obtain
\[
 k'^{-2m}
 \int_{\substack{(\delta',t')\in\mathcal C_{j'}(\mathfrak D)\\
 J_{t'}\supseteq J_t,\ q_{\xi'}=\lambda}}
 w_{\xi'}f_{j'}(c',e_{t'})\,dt'
 \lesssim_\kappa
 \int_{\substack{(c',e')\in E_{j'}\\y\in\mathcal T(j',z',\lambda)}}
 \frac{w_{j',z'}(\lambda)}{|\mathcal T(j',z',\lambda)|}\,de',
\]
where $z'=(c',e')$ on the right and we have used
$k'^{-2m}(2k')^{m-d}\lambda^{-d}\approx|\mathcal T(j',z',\lambda)|^{-1}$.
Integrating in $d\delta'=dc'$ and summing over $j'$ and $\lambda$
proves the claim. Chebyshev's inequality gives
$|\DiskImage(\{\CellDens>s\})|\lesssim_\kappa s^{-1}\int W_*\lesssim_\beta |E|/s$,
completing the proof of \eqref{inc:proj}.

\subsection{Summing the angular scales}\label{sec:sum-angles}
\begin{proof}[Conclusion of the proof of Lemma~\ref{lem:packing}]
It remains to prove \eqref{inc:mass}. Fix a long disk $\mathfrak D$ and
suppose $\RowDens\le s$ and $\ColDens\le s_1$ on $\mathcal F_{\mathfrak D}$. Let $K$ be maximal
with respect to inclusion among the cells $J_t$ with $\xi\in\mathcal F_{\mathfrak D}$,
and set $R=\ell_K$.

For each crossing with $J_t\subseteq K$ we have $t\in K$ and
$\supnorm{c-(a+t)}=\supnorm{\delta-t}\le k\le R$. Hence $c\in a+3K$.
Since this cube has side length $3R$, there are at most $4^m$ possible
choices of $Q_R(c)$ and consequently of $9Q_R(c)$.
Fix one such cube $P=9Q_R(c)$ and let
\[
 \mathcal A=\{\xi\in\mathcal F_{\mathfrak D}:J_t\subseteq K,\ 9Q_R(c)=P\}.
\]
Notice that $9Q_r(c)\subseteq P$ for every $\xi\in\mathcal A$ and every
radius $k\le r\le R$. Since the maximal cells $K$ are pairwise
disjoint and their union is $J(\mathcal F_{\mathfrak D})$, it suffices to prove
$\mu(\mathcal A)\lesssim_\beta s_0^\beta s_1^{1-\beta}|K|$,
where $s_0=\min(s,s_1)$.

For each fixed displacement $\delta$ let
$\mathcal A_\delta=\{\xi=(j,\delta',t)\in\mathcal A:\delta'=\delta\}$. We claim that
\begin{equation}\label{inc:weighted}
 \int_{\mathcal A_\delta}[w_\xi]^\zeta\,d\mu_\delta\le s_1,\qquad
 \int_{\mathcal A}w_\xi\,d\mu\le s_0|K|.
\end{equation}
If $\mathcal A_\delta\ne\varnothing$, choose a crossing $\xi_*\in\mathcal A_\delta$
whose short disk has the smallest radius. By the definition of $\FiberDens$,
\[
 \int_{\mathcal A_\delta}[w_\xi]^\zeta\,d\mu_\delta
 \le\FiberDens(\xi_*)\le\ColDens(\xi_*)\le s_1.
\]
We have $w_\xi\le [w_\xi]^\zeta$ since $0\le w_\xi\le1$ and $0<\zeta<1$.
Also $9Q_R(c)=P$ implies $c\in\tfrac19P$. Integrating in $d\delta=dc$ gives
$\int_{\mathcal A} w_\xi\,d\mu\le s_1|\tfrac19P|=s_1|K|$.

On the other hand, by Fubini's theorem,
\[
 \int_{\mathcal A}w_\xi\,d\mu
 =\int_K\left(\int_{\{\xi\in\mathcal A:\,u\in J_t\}}
              \frac{w_\xi}{|J_t|}\,d\mu(\xi)\right)du.
\]
For each $u\in J(\mathcal A)$ choose a crossing $\xi_*\in\mathcal A$ for which
$J_{t_*}$ is the smallest of the cells containing $u$. These cells are
nested, so $J_{t_*}\subseteq J_t$ for every crossing in the inner
integral. The inner integral is therefore bounded by
$\CellDens(\xi_*)\le\RowDens(\xi_*)\le s$. Integrating over $K$ gives
$\int_{\mathcal A}w_\xi\,d\mu\le s|K|$. Combining the two bounds proves
\eqref{inc:weighted}.

For $\xi\in\mathcal A$, write $q=q_\xi$ and set
\[
 A_\xi=\max_{k\le r\le R}\fracOn{\{G_z\le16q\}}{9Q_r(c)},\qquad
 d_\xi=\max_{k\le r\le R}\fracOn{\{G_z\le q/8\}}{9Q_r(c)},
\]
where both maxima are over $r\in\{h_0,\ldots,h_J\}$ with $k\le r\le R$. Since $8\Delta<16q$, taking $r=k$ gives $a_0(\xi)\le A_\xi$.
Thus $A_\xi>0$ for $\mu$-almost every $\xi$. For each such $\xi$ choose
the unique dyadic number $0<u<1$ with $u<A_\xi\le2u$.

For $v\in P=9Q_R(c)$ we have $\supnorm{v-c}\le5R\le5\eps$.
Hence by \eqref{inc:geom} we have on $P$
\[
 \{G_z\le q/8\}\subseteq\{q/2\le F\le3q\}
 \subseteq\{F\le3q\}\subseteq\{G_z\le16q\}.
\]
Since $F(c)\le1.01\Delta<3q$, writing $\pi=\pi_{F,P}$ and taking
$r=R$ in the definition of $A_\xi$, we obtain
\begin{equation}\label{inc:smallrank}
 \pi(c)\le\fracOn{\{F\le3q\}}{P}
 \le\fracOn{\{G_z\le16q\}}{P}\le A_\xi\le2u.
\end{equation}
We split the crossings according to whether $d_\xi\ge u^p/4$
or $d_\xi<u^p/4$. In the second case, any radius at which the
maximum defining $A_\xi$ is attained satisfies both inequalities
in \eqref{inc:list} with $\lambda=q$.

\smallskip\noindent
\emph{Case 1.} Suppose $d_\xi\ge u^p/4$. For fixed $u$ and $q$, let
\[
 \mathcal A_{u,q}=\{\xi\in\mathcal A:q_\xi=q,\ u<A_\xi\le2u,\ d_\xi\ge u^p/4\}
\]
and set $Y_q=P\cap\{q/2\le F\le3q\}$. For each $\xi\in\mathcal A_{u,q}$ there
is a radius $k\le r\le R$ such that
\[
 \fracOn{Y_q}{9Q_r(c)}
 \ge\fracOn{\{G_z\le q/8\}}{9Q_r(c)}\ge u^p/4.
\]
Moreover, $a+J_t\subseteq9Q_r(c)$, since $\supnorm{a+x-c}\le2k\le2r$
for every $x\in J_t$. The weak $(1,1)$ inequality for the uncentered
Hardy--Littlewood maximal operator therefore gives
$|J(\mathcal A_{u,q})|\lesssim u^{-p}|Y_q|$. Since $a_0(\xi)\le A_\xi\le2u$
and $2u\le1$, \eqref{inc:oneangle} yields
\[
 \mu(\mathcal A_{u,q})
 \lesssim\min\{s_0,s_1(2u)^\theta\}u^{-p}|Y_q|
 \lesssim s_0^\beta s_1^{1-\beta}u^{\theta(1-\beta)-p}|Y_q|.
\]

For fixed $u$, sum only over those $q$ for which $\mathcal A_{u,q}\ne\varnothing$.
By \eqref{inc:smallrank} each set $P\cap\{F\le3q\}$ has measure at most
$2u|P|$. Since these sets are nested and the sets $Y_q$ have bounded
overlap, $\sum_{q:\,\mathcal A_{u,q}\ne\varnothing}|Y_q|\lesssim u|P|$.
Summing first over $q$ and then over the dyadic numbers $0<u<1$, we obtain
\[
 \sum_{u,q}\mu(\mathcal A_{u,q})
 \lesssim s_0^\beta s_1^{1-\beta}|P|
                  \sum_u u^{1+\theta(1-\beta)-p}
 \lesssim_\beta s_0^\beta s_1^{1-\beta}|K|,
\]
where the last inequality follows from $p<1+\theta(1-\beta)$ and
$|P|=9^m|K|$.

\smallskip\noindent
\emph{Case 2.} Let $\mathcal A_2$ consist of the crossings with
$d_\xi<u^p/4$. For each such crossing, $q$ satisfies
\eqref{inc:list} at some radius $r\le R$. We use this to bound
$w_\xi$ from below by a function of $c$ alone.

\smallskip\noindent
\emph{Estimating $n_u(q)$.}
For each dyadic number $\lambda>0$ set
\[
 P_\lambda^-=P\cap\{F\le\lambda/16\},\qquad
 B_\lambda=P\cap\{\lambda/16<F\le17\lambda\}.
\]
For $v\in P$, let $N(v)$ be the number of dyadic $\lambda$ for which
$v\in P_\lambda^-$ and there exists a cube $Q=9Q_r(c')\subseteq P$
containing $v$ such that
\begin{equation}\label{inc:count}
 \fracOn{P_\lambda^-}{Q}\le\fracOn{B_\lambda}{Q}^{\,p},
 \qquad \fracOn{B_\lambda}{Q}>0.
\end{equation}

We claim that $n_u(q)\le12+N(c)$. Each $\lambda$ up to and including
$q$ in the ordering following \eqref{inc:list} satisfies both
inequalities there on some cube $Q=9Q_r(c)$ with $k\le r\le R$.
In particular, $c\in Q\subseteq P$. If $\lambda\le q/128$, then
$\{G_z\le16\lambda\}\subseteq\{G_z\le q/8\}$, which gives
$d_\xi\ge\fracOn{\{G_z\le q/8\}}{Q}>u$, a contradiction.
There are only twelve dyadic numbers, including $q$, strictly between
$q/128$ and $64q$, namely $2^lq$ with $-6\le l\le5$.

It remains to consider $\lambda\ge64q$. First,
$F(c)\le1.01\Delta<2.02q<\lambda/16$, so $c\in P_\lambda^-$.
Moreover, by \eqref{inc:geom}, for every $v\in P$ we have
\[
 |F(v)-G_z(v)|\le1.06\Delta<2.12q<\lambda/16.
\]
Consequently, on $P$,
\[
 \{F\le\lambda/16\}\subseteq\{G_z\le\lambda/8\},\qquad
 \{\lambda/8<G_z\le16\lambda\}
 \subseteq\{\lambda/16<F\le17\lambda\}.
\]
The first inclusion and \eqref{inc:list} give
$\fracOn{P_\lambda^-}{Q}<u^p/4$. By the second inclusion,
\[
 \fracOn{B_\lambda}{Q}
 \ge\fracOn{\{G_z\le16\lambda\}}{Q}
    -\fracOn{\{G_z\le\lambda/8\}}{Q}
 >u-\frac{u^p}{4}>\frac{3u}{4}.
\]
Since $(3/4)^p>1/4$, condition \eqref{inc:count} holds. Thus every
such $\lambda$ is counted by $N(c)$, which proves the claim.

Set $H=1+N+\pi^{-1/2}$ on $P$, where $\pi=\pi_{F,P}$. For each
$\xi\in\mathcal A_2$, the definition of $w_\xi$, \eqref{inc:smallrank}
and the bound $n_u(q)\le12+N(c)$ give
\[
 w_\xi\ge u^\zeta n_u(q)^{-1-\zeta}
 \gtrsim_\zeta\pi(c)^\zeta(1+N(c))^{-1-\zeta}.
\]
Since $\pi(c)\ge H(c)^{-2}$ and $1+N(c)\le H(c)$, it follows that
\begin{equation}\label{inc:wlower}
 w_\xi\gtrsim_\zeta H(c)^{-2\zeta}H(c)^{-1-\zeta}=H(c)^{-1-3\zeta}.
\end{equation}

\smallskip\noindent
\emph{Estimating $H$.}
We shall prove that
\begin{equation}\label{inc:H}
 \int_P H^{\ell_*}\lesssim_\beta |P|.
\end{equation}
Since $\ell_*<2$, \eqref{inc:rank} gives $\int_P\pi^{-\ell_*/2}\lesssim_\beta |P|$.
It remains to show that $\int_P N^{\ell_*}\lesssim_\beta |P|$.

We first divide the cubes $9Q_r(c')$ into $9^m$ families so that any
two cubes in the same family are either nested or disjoint. Indeed,
each such cube is of the form $x+[0,9r)^m$, where $x\in r\Z^m$.
Group the cubes according to the residue of $x/h_J$ modulo $9$ in
each coordinate. If two cubes in the same family have side lengths
$9r$ and $9r'$, with $r\le r'$, then their lower corners $x,x'$ satisfy
\[
 x-x'\in r\Z^m\cap9h_J\Z^m=9r\Z^m,
\]
since $r/h_J$ is a power of $2$. As $r'/r$ is also a power of $2$,
the two cubes are either nested or disjoint.

For each $\lambda$ select in each family the maximal cubes $Q\subseteq P$
satisfying \eqref{inc:count}, and denote their collection by
$\mathcal Q_\lambda$. Let $g\ge0$ and write
$M_{p'}g=(M_{\mathrm{HL}}(g^{p'}))^{1/p'}$, where $M_{\mathrm{HL}}$ is the uncentered
Hardy--Littlewood maximal operator over cubes. For every
$Q\in\mathcal Q_\lambda$, H\"older's inequality and \eqref{inc:count} give
\[
 \int_{Q\cap P_\lambda^-}g
 \le |Q|\fracOn{P_\lambda^-}{Q}^{1/p}
          \left(\frac1{|Q|}\int_Q g^{p'}\right)^{1/p'}
 \le |Q|\fracOn{B_\lambda}{Q}\inf_{v\in Q}M_{p'}g(v)
 \le\int_{Q\cap B_\lambda}M_{p'}g.
\]
By the definition of $N$ and the maximality of the selected cubes,
\[
 \int_P Ng
 \le\sum_\lambda\sum_{Q\in\mathcal Q_\lambda}
                 \int_{Q\cap P_\lambda^-}g
 \le\sum_\lambda\sum_{Q\in\mathcal Q_\lambda}
                 \int_{Q\cap B_\lambda}M_{p'}g
 \lesssim\sum_\lambda\int_{B_\lambda}M_{p'}g
 \lesssim\int_P M_{p'}g.
\]
Here the cubes in $\mathcal Q_\lambda$ have overlap at most $9^m$ for
each fixed $\lambda$, and the sets $B_\lambda$ have bounded overlap
as $\lambda$ varies. Since $\ell_*<p$, we have $\ell_*'>p'$. Thus the
Hardy--Littlewood maximal inequality yields
\[
 \int_P Ng\lesssim |P|^{1/\ell_*}\|M_{p'}g\|_{\ell_*'}
 \lesssim_\beta |P|^{1/\ell_*}\|g\|_{\ell_*'}.
\]
By duality, $\|N\|_{L^{\ell_*}(P)}\lesssim_\beta |P|^{1/\ell_*}$,
which proves \eqref{inc:H}.

\smallskip\noindent
\emph{Completing the proof.}
Since $w_\xi>0$ on $\mathcal A_2$, we may write
$1=[w_\xi]^\beta [w_\xi]^{-\beta}$. H\"older's inequality gives
\[
 \mu(\mathcal A_2)
 \le\left(\int_{\mathcal A_2}w_\xi\,d\mu\right)^\beta
 \left(\int_{\mathcal A_2}[w_\xi]^{-\beta/(1-\beta)}\,d\mu\right)^{1-\beta}.
\]
The first integral is bounded by $s_0|K|$ by \eqref{inc:weighted}.
To estimate the second integral, recall that
$\ell_*=(1+3\zeta)(\beta/(1-\beta)+\zeta)$. By \eqref{inc:wlower},
\[
 [w_\xi]^{-\beta/(1-\beta)}
 =[w_\xi]^\zeta [w_\xi]^{-(\beta/(1-\beta)+\zeta)}
 \lesssim_\beta [w_\xi]^\zeta H(c)^{\ell_*}.
\]
Since $H(c)$ depends only on the horizontal coordinate $c=a+\delta$,
Fubini's theorem, \eqref{inc:weighted} and \eqref{inc:H} give
\[
 \int_{\mathcal A_2}[w_\xi]^{-\beta/(1-\beta)}\,d\mu
 \lesssim_\beta\int_P H(c)^{\ell_*}
       \left(\int_{\mathcal A_{c-a}}[w_\xi]^\zeta\,d\mu_{c-a}\right)dc
 \le s_1\int_P H(c)^{\ell_*}\,dc
 \lesssim_\beta s_1|K|.
\]
It follows that $\mu(\mathcal A_2)\lesssim_\beta s_0^\beta s_1^{1-\beta}|K|$.

Combining Cases 1 and 2, we sum over the at most $4^m$ choices of $P$
for each $K$ and then over the disjoint maximal cells $K$. This gives
\[
 \mu(\mathcal F_{\mathfrak D})\lesssim_\beta
 \min(s,s_1)^\beta s_1^{1-\beta}|J(\mathcal F_{\mathfrak D})|,
\]
which proves \eqref{inc:mass} and completes the proof of
Lemma~\ref{lem:packing}.
\end{proof}

\subsection{A planar example}\label{sec:example}
Both spatial tests in \cite[Lemma 4.1]{Long} can be arbitrarily
large while the densities $\RowDens,\ColDens$ of
Subsection~\ref{sec:weighted} are arbitrarily small. This can happen
even for a smooth field when all the short segments under consideration
have the same slope. For $m=d=1$ set
\[
 \mathcal P_E(x,w)=\sup_{r>0}\frac1{2r}\sum_j\int_{E_j}
    \one_{\{|c-x|\le h_j,\ |Y_z(x)-w|\le r\}}\,\frac{dc\,de}{h_j}.
\]
For disjoint $E_j$, Long's operator \cite[(4.1)]{Long} satisfies
$\mathcal R\one_E\ge \mathcal P_E/8$. Indeed, the rank factor there is at
least one, the horizontal window has radius $4h_j$, and the
normalizing factor in the horizontal variable is $1/(8h_j)$.
The restriction to rational vertical radii in that definition is
immaterial, by approximation from above.

Fix $N\ge1$ and $0<\delta_0<1/100$. On a fixed long disk we construct
a family $\mathcal A$ of crossings with $\mu(\mathcal A)>0$ and common
cell $J_t=I$ such that
\begin{equation}\label{inc:gap}
 \sup_{\xi\in\mathcal A}(\RowDens(\xi)+\ColDens(\xi))\le\delta_0/2,\qquad
 \inf_{\xi\in\mathcal A} \mathcal P_E(z)\ge N/8,\qquad
 \inf_{y\in I}\mathcal P_E(X_{\mathfrak D}(y))\ge N/4.
\end{equation}

Fix $0<\lambda\le1$ and write $z=(v+u,\lambda u)$. If $U(z)=\lambda$,
then $Y_z(x)=\lambda(x-v)$. The line meets the horizontal axis at
$(v,0)$, a horizontal distance $|u|$ from $z$.

Take $\eps=\kappa=1$, $J=2N+1$, $k=2^{-N-1}$, $I=[2k,3k)$
and $\eta=\delta_0 h_J=\delta_0\,2^{-N}k$. For $1\le j\le J$ and $\ell=h_j$ set
\[
 E_j=\{(v+u,\lambda u):\ell/2\le u\le3\ell/4,\ v\in D_\ell\},\qquad
 D_\ell=\begin{cases}
 [5k/2,5k/2+\eta],&\ell\ge k,\\
 [3k/2,7k/2],&\ell<k .
 \end{cases}
\]
Set $E_0=\varnothing$, $E=\bigcup_j E_j$ and $f_j=\one_{E_j}$.
The $E_j$ are disjoint since the $u$ intervals are disjoint.
Choose a smooth $U$ of the horizontal variable
alone, valued in $[0,\lambda]$, zero on $(-\infty,0]$ and equal
to $\lambda$ on $[k/2,\infty)$. Its Lipschitz constant can be made
arbitrarily small by decreasing $\lambda>0$.

Take any long segment of radius one centered at $(a,b)$ with
$-\eta\le a\le0$, $0\le b\le\lambda\eta$ and $V=U(a,b)=0$.
Since $k\le1/4$ and $\eta<\ell/100$, all the short segments cross it.
Indeed,
\[
 t=v-a+b/\lambda\in(0,1),\qquad |t-\delta|=|b/\lambda-u|<\ell .
\]
The map $(v,u)\mapsto(\delta,t)$ has absolute Jacobian one,
so $d\mu=\ell^{-1}\,dv\,du$ on each $E_j$. Let $\mathcal A$ consist of
the crossings with $j=N+1$ and $z\in E_{N+1}$. They have common cell $I$,
and $\mu(\mathcal A)=\eta/4$.

For $z\in E$ we have $a_0=1$ since $G_z\le\lambda=\Delta$.
Also $G_z=0$ on $[k/2,\infty)$, which occupies at least $4/9$
of every $9Q_r(c)$ since $c\ge k$. Thus \eqref{inc:list} never
holds and $\CellDens=\FiberDens=0$. Since $4/9>1/8$, the same
observation rules out marking in \cite[(3.1)]{Long} at every radius.
In \eqref{inc:band} every cell contains $I$, so only radii
$\ell\ge k$ contribute. For each of them $t\in[5k/2,5k/2+3\eta]\subset I$
and the mass is $\eta/4$. Thus the maximum is attained at $I$ and
$\RowDens=\ColDens=(N+1)\eta/(4k)\le\delta_0/4$ on $\mathcal A$.

For both lower bounds take $r=\lambda\eta$ in $\mathcal P_E(x,w)$.
The vertical condition becomes $|v-(x-w/\lambda)|\le\eta$.
At $(x,w)\in E_{N+1}$ we have $x-w/\lambda\in D_k$, so the whole
interval $D_\ell$ qualifies for every $\ell>k$. At $(a+y,b)$,
$y\in I$, the condition selects an interval of length $2\eta$
inside $D_\ell$ for every $\ell<k$. In either case
$|v+u-x|\le3\ell/4+2\eta<\ell$. Since $dc\,de=\lambda\,dv\,du$,
the contributions per radius are $\lambda\eta(\ell/4)/(2r\ell)=1/8$
and $1/4$, respectively. There are $N$ radii of each kind.

\section{The ordered square and the exceptional intersections}\label{sec:transfer}

We now take $U(x)$ as the slope of the long disk centered at
$x=(a,b)$. Let $\Omega\subset\R^{m+d}$ be Borel and assume
\eqref{eq:vertical}. Fix $\eps>0$ with $\sqrt m\,\eps L\le1/100$
and set $h_i=2^{-i}\eps$ and $Q_i=[-h_i,h_i)^m$ for $0\le i\le J$.
As in the Introduction, $k$ denotes the dimension of the parameter
space.

\begin{corollary}[Ordered averages]\label{cor:ordered}
Suppose that for some $0<\kappa\le1$,
\begin{equation}\label{eq:ordered-pair}
 \smin(U(z)-U(x))\ge\kappa\|U(z)-U(x)\|,\qquad x,z\in\Omega.
\end{equation}
Let $f=(f_0,\ldots,f_J)$, where the $f_i$ are nonnegative integrable
functions supported on $\Omega$, and let
$T_jf=C_{h_j}\bigl(\sum_{i=0}^j C_{h_i}^*f_i\bigr)$.
Then, uniformly in $J$,
\begin{equation}\label{eq:ordered-weak}
 \tau\left|\left\{z\in\Omega:\max_{0\le j\le J}T_jf(z)>\tau\right\}\right|
 \lesssim_\kappa\sum_{i=0}^J\|f_i\|_1\qquad(\tau>0).
\end{equation}
\end{corollary}

\begin{proof}
We first drop the transversality assumption, as needed in
Subsection~\ref{sec:exceptional-pairs}. For $v\ge0$ supported on $\Omega$,
duality and the adjoint estimate following \eqref{eq:adjoint-average} give
\[
 \int vT_jf
 =\sum_{i\le j}\int f_i C_{h_i}C_{h_j}^*v
 \lesssim\sum_{i\le j}\int f_i(x)\frac{1}{|Q_i||Q_j|}
       \int_{Q_i}\int_{Q_j}v(z)\,ds\,dt\,dx,
\]
where $z=F_s^{-1}(X_x(t))$, so that $X_x(t)=X_z(s)$.
We write $\mathcal B_j(f,v)$ for the part of the last sum with
$\smin(U(z)-U(x))<\kappa\|U(z)-U(x)\|$. We call such pairs
\emph{exceptional}.

In \eqref{inc:sup}, integrate the long disks of radius $h_i$ and
slope $U(x)$ against $f_i(x)\,dx$ and sum in $i$. Then
$\omega=\sum_i C_{h_i}^*f_i$.
For transverse pairs, setting $\delta=t-s$ gives $2^{-m}\int vM_j$
by \eqref{inc:short}, since $|Q_j|=(2h_j)^m$.

If $U(z)=U(x)$, then $z=X_x(\delta)$ with $\delta\in 2Q_i$.
For fixed $\delta$, we have $t\in Q_i\cap(\delta+Q_j)$, a set of
measure at most $|Q_j|$. Consequently,
\begin{equation}\label{eq:ordered-split}
 \int vT_jf\lesssim
 \int v\left(M_j+\sum_i C_{2h_i}^*f_i\right)+\mathcal B_j(f,v).
\end{equation}
Under \eqref{eq:ordered-pair}, $\mathcal B_j(f,v)=0$.
Since $v$ is arbitrary, $\max_j T_jf\lesssim M+\sum_i C_{2h_i}^*f_i$
almost everywhere on $\Omega$. Both $\omega$ and $\sum_i C_{2h_i}^*f_i$
have $L^1$ norm $\sum_i\|f_i\|_1$, so \eqref{eq:ordered-weak}
follows from \eqref{inc:weak} and Chebyshev's inequality.
\end{proof}

\subsection{Reduction to the exceptional pairs}\label{sec:exceptional-pairs}
Let $T$ be the $L^2$ operator norm of
$f\mapsto\one_\Omega\max_i C_{h_i}|f|$. For each fixed $J$,
\eqref{eq:adjoint} gives $T<\infty$. By duality,
\begin{equation}\label{eq:dual-weight}
 T=\sup_{\mathbf g}\|w\|_2,\qquad w=\sum_i C_{h_i}^*g_i,
\end{equation}
where $\mathbf g=(g_0,\ldots,g_J)$, $g_i\ge0$,
$g_i=\one_\Omega g_i$ and $\|\sum_i g_i\|_2\le1$. Indeed,
\begin{equation}\label{eq:dual-test}
 \int |f|w=\sum_i\int g_i C_{h_i}|f|
 \le\int\Big(\sum_i g_i\Big)\max_i C_{h_i}|f|.
\end{equation}
For $g\ge0$ on $\Omega$ with $\|g\|_2\le1$, equality holds for
$g_i=g\one_{E_i}$, where $E_i$ is the set on which $i$ is the first
maximizing index. In general the $g_i$ need not have disjoint supports.

Expanding $\|w\|_2^2$ and using symmetry in $i,j$, we obtain
\begin{equation}\label{eq:ord}
 \|w\|_2^2\le2\sum_{i\le j}\int g_i C_{h_i}C_{h_j}^*g_j
             =2\sum_j\int g_j T_j\mathbf g.
\end{equation}
Since $h_i\ge h_j$ for $i\le j$, we apply \eqref{eq:ordered-split}
with $f_i=g_i$, $v=g_j$ and $\omega=w$.
It extends to nonnegative $L^2$ functions by monotone convergence.

By \eqref{inc:strong} with $r=2$ and the Cauchy--Schwarz inequality,
\begin{equation}\label{eq:ordered-maximal}
 \sum_j\int g_jM_j\le\Big\|\sum_jg_j\Big\|_2\|M\|_2
 \lesssim_\kappa\|w\|_2\le T.
\end{equation}
Since $2h_i=h_{i-1}$ for $i\ge1$, duality with $(g_1,\ldots,g_J,0)$
gives $\|\sum_{i=1}^J C_{2h_i}^*g_i\|_2\le T$. Also,
$\|C_{2\eps}^*g_0\|_2\lesssim1$ by \eqref{eq:adjoint}.
Writing $\mathcal B=\sum_j\mathcal B_j(\mathbf g,g_j)$, we obtain from \eqref{eq:ord}
\begin{equation}\label{eq:reduce}
 T^2\lesssim_\kappa 1+T+\sup_{\mathbf g}\mathcal B.
\end{equation}
It suffices to prove $\mathcal B\lesssim1+T$ uniformly in $J,\mathbf g$,
since \eqref{eq:reduce} then gives $T\lesssim1$, that is,
\begin{equation}\label{eq:finitesup}
 \left\|\one_\Omega\max_{0\le i\le J}C_{h_i}|f|\right\|_2
 \lesssim\|f\|_2.
\end{equation}

\begin{proposition}[A condition at intersections]\label{prop:transfer}
Let $k\ge1$ and let $\pi:\R^m\to\R^k$ be noncollapsing as in
Definition~\ref{def:noncollapsing}. Let $\mathcal F$ be a family of dyadic
cubes in $\R^k$ satisfying the Carleson packing condition, and let
$B_r$ be defined by \eqref{eq:family-union}.
Suppose that for some $0<\kappa\le1$ every exceptional pair
$x=(a,b),z=(c,e)\in\Omega$ with
\begin{equation}\label{eq:intersection-scale}
 X_x(t)=X_z(s),\quad t\in Q_i,\quad s\in Q_j,\quad i\le j,
 \qquad |\pi(a)-\pi(c)|>h_j
\end{equation}
satisfies
\begin{equation}\label{eq:discard}
 r/2<|\pi(a)-\pi(c)|\le r,\qquad \pi(a)\in B_r
 \quad\text{for some }r\in2^\Z.
\end{equation}
Then \eqref{eq:finitesup} holds uniformly in $J$.
\end{proposition}

\begin{proof}
Write $d_\pi=|\pi(a)-\pi(c)|$ and $F_i(a)=\|g_i(a,\cdot)\|_2$.
Since $g_i\ge0$, we have
$\sum_i\|F_i\|_2^2=\sum_i\|g_i\|_2^2\le\|\sum_i g_i\|_2^2\le1$.
We split $\mathcal B$ according to whether $d_\pi\le h_j$ or $d_\pi>h_j$.

\smallskip\noindent
\emph{Pairs with $d_\pi\le h_j$.}
For fixed $a,t,s$, the map $b\mapsto e=\mathcal I_{c,s}(P_{a,t}(b))$
is uniformly bi-Lipschitz. By Cauchy--Schwarz in $b$,
$\int_{\R^d}g_i(a,b)g_j(c,e)\,db\lesssim F_i(a)F_j(c)$.
Changing variables from $s$ to $c=a+t-s$, we have
$t\in Q_i\cap(c-a+Q_j)$, a set of measure at most $|Q_j|$.
Thus these pairs contribute at most
\[
 C\sum_{i\le j}h_i^{-m}
 \iint_{\substack{|a-c|\le2\sqrt m h_i\\d_\pi\le h_j}}
 F_i(a)F_j(c)\,da\,dc.
\]
For fixed $a$, the admissible $c$ form a set of measure
$\lesssim h_i^m(h_j/h_i)^{k\gamma}$ by \eqref{eq:ainfty}, and likewise
with $a,c$ interchanged. Using $2F_i(a)F_j(c)\le F_i(a)^2+F_j(c)^2$,
we bound the sum by
\begin{equation}\label{eq:near-sum}
 C\sum_{i\le j}2^{-(j-i)k\gamma}
 \bigl(\|F_i\|_2^2+\|F_j\|_2^2\bigr)
 \lesssim\sum_i\|F_i\|_2^2\le1.
\end{equation}

\smallskip\noindent
\emph{Pairs with $d_\pi>h_j$.}
Let $r$ be as in \eqref{eq:discard} and write $y=a+t=c+s$.
Since $h_j<d_\pi\le r$ and $|a-c|\le2\sqrt m h_i$, we have
\[
 |\pi(y)-\pi(a)|\le\Lip(\pi)|s|+d_\pi\lesssim r,
 \qquad r<2d_\pi\lesssim h_i.
\]
In summing over dyadic $r$ we keep only the restrictions
$|\pi(y)-\pi(a)|\le Cr$, $r\le Ch_i$ and $\pi(a)\in B_r$.
Since none involves $j$ or $s$, we can sum over all short radii.
By the adjoint estimate following \eqref{eq:adjoint-average},
$\sum_j\widetilde C_{h_j}g_j(X_x(t))\lesssim w(X_x(t))$
for almost every $(x,t)$. Let $F(y)=\|w(y,\cdot)\|_2$.
Since $b\mapsto P_{a,t}(b)$ is uniformly bi-Lipschitz,
Cauchy--Schwarz in $b$ bounds the contribution from these pairs
by $C\sum_i\int F_iH_i$, where
\[
 H_i(a)=\sum_{r\le Ch_i}\one_{B_r}(\pi(a))\,h_i^{-m}
 \int_{\substack{|y-a|\le\sqrt m h_i\\|\pi(y)-\pi(a)|\le Cr}}F(y)\,dy.
\]

Fix $1<p<2$ and set $\delta=k\gamma(1-1/p)$. Let $\ell_i$ be the
unique dyadic number satisfying $h_i\le\ell_i<2h_i$, and let $Q$
be a dyadic cube of side length $\ell_i$. For $a\in Q$ and fixed $r$, the
domain of integration in $H_i(a)$ lies in $C'Q$ and has measure
$\lesssim h_i^m(r/h_i)^{k\gamma}$ by \eqref{eq:ainfty}.
Hence H\"older's inequality gives
\[
 H_i(a)\lesssim b_i(a)\left(\frac1{|C'Q|}\int_{C'Q}F^p\right)^{1/p},
 \qquad b_i(a)=\sum_{r\le Ch_i}(r/h_i)^\delta\one_{B_r}(\pi(a)),
\]
where $C'$ depends only on $m$. Since $\delta>0$, the functions
$b_i$ are uniformly bounded.

For each dyadic cube $Q\subset\R^m$ with $\ell_Q=\ell_i$, let
$w_Q=|Q|^{-1}\int_Q b_i$, and set $w_Q=0$ otherwise.
Since $\ell_{i+1}=\ell_i/2$, for every dyadic cube $I$ we have
\[
 \sum_{Q\subseteq I}w_Q|Q|
 =\sum_{\ell_i\le\ell_I}\int_I b_i
 \le\sum_{r\le C\ell_I}|I\cap\pi^{-1}(B_r)|
       \sum_{h_i\ge r/C}(r/h_i)^\delta\lesssim |I|,
\]
where the last inequality follows from \eqref{eq:lift} and the
convergence of the geometric series. Since $b_i^2\lesssim b_i$,
applying Lemma~\ref{lem:embedding} to $F^p$ with exponent $2/p$ gives
\begin{equation}\label{eq:far-square}
 \sum_i\|H_i\|_2^2\lesssim\sum_Q w_Q|Q|
 \left(\frac1{|C'Q|}\int_{C'Q}F^p\right)^{2/p}
 \lesssim\|F\|_2^2\le T^2.
\end{equation}
Cauchy--Schwarz gives $\sum_i\int F_iH_i\lesssim T$.
Combining the two cases gives $\mathcal B\lesssim1+T$.
\end{proof}

\subsection{The full range of radii}\label{sec:fullrange}
\begin{proof}[Proof of Theorem~\ref{thm:disk}]
\emph{Small radii.}
Suppose $\sqrt m\,\eps L\le1/100$. For $k\ge1$, let $u=\pi(a)$
and $v=\pi(c)$. By \eqref{eq:model}, $U(z)-U(x)=V(v)-V(u)+S(z)-S(x)$
with $S(z)-S(x)\in\Sspace$. For the family of marked cubes,
$B_r=A_r$ by \eqref{eq:family-union} and \eqref{eq:marked-union}.
For sufficiently small $\kappa>0$, the observation after
\eqref{eq:ret} gives \eqref{eq:discard} for every exceptional pair.
The marked cubes satisfy the Carleson packing condition by
Proposition~\ref{prop:codes}. Proposition~\ref{prop:transfer}
therefore gives \eqref{eq:finitesup}.

When $k=0$, all slope differences belong to $\Sspace$.
Hence \eqref{eq:free} excludes exceptional pairs for $\kappa\le\lambda$,
and \eqref{eq:finitesup} follows from \eqref{eq:reduce} with
$\mathcal B=0$.

For $h_J\le r\le\eps$, choose $j$ such that $r\le h_j<2r$.
Since $B(0,r)\subset Q_j$ and $|Q_j|\lesssim r^m$, we have
$\mathcal A_r(|f|)\lesssim C_{h_j}(|f|)$. Letting $J\to\infty$, we obtain
\eqref{eq:main} from \eqref{eq:finitesup} by monotone convergence.
If $L=0$, we may further let $\eps\to\infty$.

\smallskip\noindent
\emph{The largest radius.}
Suppose now that $\eps L\le1$. The preceding argument applies up to
radius $\eps/(100\sqrt m)$. For $\eps/(100\sqrt m)\le r\le\eps$,
we have $\mathcal A_r(|f|)\lesssim \mathcal A_\eps(|f|)$. By dilation, it suffices
to bound $\mathcal A_1$ when $L\le1$.

For fixed $a$, let $\Omega_a=\{b:(a,b)\in\Omega\}$. By \eqref{eq:model},
$P_{\Sspace^\perp}U(a,\cdot)$ is constant on $\Omega_a$, where the
orthogonal complement is taken in the Hilbert--Schmidt inner product.
A Lipschitz function has derivative zero almost everywhere on any
measurable set where it is constant. Thus for almost every
$x=(a,b)\in\Omega$, we have $D_e:=\partial_b U(a,b)[e]\in\Sspace$
for every $e\in\R^d$.

For $|t|<1$, the derivative of $b\mapsto b+U(a,b)t$ is
$e\mapsto e+D_e t$. Since $\|D_e\|\le|e|$, we have
$|e+D_e t|\ge(1-|t|)|e|$. The vertical Jacobian
$J_x(t)=\det(I+[e\mapsto D_e t])$ never vanishes and is positive
by continuity since $J_x(0)=1$.

The inverse image of the unit ball under this linear map has volume
$\omega_d/J_x(t)$ and radial function $|e+D_e t|^{-1}$.
Computing its volume in polar coordinates gives
\begin{equation}\label{eq:polar}
 J_x(t)^{-1}=\int_{S^{d-1}}|e+D_e t|^{-d}\,d\sigma(e),
\end{equation}
where $\sigma$ is normalized surface measure on $S^{d-1}$.

For $0<\gamma<1$, we have
\begin{equation}\label{eq:jac-moment}
 \int_{|t|<1}\frac{(1-|t|)^\gamma}{J_x(t)}\,dt
 \le\int_{S^{d-1}}\int_{|t|<1}|e+D_e t|^{-d+\gamma}\,dt\,d\sigma(e)
 \lesssim_\gamma1.
\end{equation}
The first inequality follows from \eqref{eq:polar} and
$1-|t|\le |e+D_e t|$. For the second, fix $e\in S^{d-1}$.
If $|e+D_e t|<s<1/2$ for some $|t|<1$, then $\|D_e\|\ge1/2$.
Since $D_e\in\Sspace$, \eqref{eq:free} gives $\smin(D_e)\ge\lambda/2$.
Integrating first in the $d$ directions orthogonal to $\ker D_e$
gives $|\{t\in B(0,1):|e+D_e t|<s\}|\lesssim s^d$.
The region $s/2\le |e+D_e t|<s$ therefore contributes at most
$Cs^\gamma$ to the inner integral. Summing over dyadic $s\le1/2$
and using the constant bound on the remaining region proves the
second inequality.

More generally, for any linear family $e\mapsto D_e$ satisfying
$\|D_e\|\le |e|$, the estimate \eqref{eq:jac-moment} holds whenever
$0<\gamma<1$ and $\gamma>d-(m+1)/2$. Indeed, for $e\in S^{d-1}$,
the inequality $|e+D_e t|<s<1/2$ implies
$\langle-D_e^*e,t\rangle>1-s$. Since $|D_e^*e|\le1$, the admissible
$t$ lie in a cap of the unit ball of height at most $s$ and base
radius at most $\sqrt{2s}$. Its volume is therefore $O(s^{(m+1)/2})$.
The dyadic sum converges since $(m+1)/2-d+\gamma>0$.

Applying Cauchy--Schwarz in $t$ with weight $J_x(t)(1-|t|)^{-\gamma}$
and using \eqref{eq:jac-moment}, we obtain
\[
 \int_\Omega |\mathcal A_1 f(x)|^2\,dx
 \lesssim_\gamma \int_{|t|<1}\frac{1}{(1-|t|)^\gamma}
     \int_\Omega |f(X_x(t))|^2 J_x(t)\,dx\,dt\lesssim_\gamma\|f\|_2^2.
\]
Indeed, for fixed $a$ and $|t|<1$, the map $b\mapsto b+U(a,b)t$
is injective since $L|t|<1$. Changing variables in $b$ and then
translating $a$ by $t$, we bound the inner integral by $\|f\|_2^2$.
The remaining integral converges since $\gamma<1$.
This proves \eqref{eq:main}.

\smallskip\noindent
\emph{Differentiation.}
Fix $0<\eps_0\le1$ with $\eps_0 L\le1$. On the part of $\Omega$
where $|x|,\|U(x)\|\le n$, the relevant disks lie in $B(0,3n+2)$.
Write $f\one_{B(0,3n+2)}=\varphi+v$ with $\varphi\in C_c$ and
$\|v\|_2$ arbitrarily small. For $g_x(y)=|f(y)-f(x)|$, continuity
gives
\[
 \lim_{\eps\downarrow0} (M_\eps^U g_x)(x)
 =\limsup_{r\downarrow0}(\mathcal A_rg_x)(x)\le M_{\eps_0}^Uv(x)+|v(x)|.
\]
Apply \eqref{eq:main} and Chebyshev's inequality, then let $\|v\|_2$
tend to zero and $n$ tend to infinity.
\end{proof}

\begin{remark}[The largest disk]\label{rem:largest-disk}
When $m\ge2d-2$, we have $d-(m+1)/2\le1/2$. Taking $\gamma=3/4$
in \eqref{eq:jac-moment}, we see that the $L^2$ bound for $\mathcal A_\eps$
requires only the vertical Lipschitz condition \eqref{eq:vertical}
and $\eps L\le1$.
\end{remark}

\begin{remark}[The planar graph threshold]\label{rem:planar-sharp}
For $m=d=1$ take Long's example \cite[Section 6.5]{Long},
$U(a,b)=b/\max(1,a)$, so $L=1$.
If $1<a<\eps$, the segment passes through the origin at $t=-a$.
The function $f(y)=(|y|\log(1/|y|))^{-1}$ for $0<|y|<e^{-1}$,
zero elsewhere, belongs to $L^2(\R^2)$ but has infinite integral on
every such segment. Thus even weak type $(2,2)$ fails for $\eps>1$.
Dilation gives the assertion for general $L>0$.
\end{remark}

\subsection{A nonconstant parameter and a free vertical component}
\label{sec:tent}
For $k=1$ and $m=d=2$, we construct a field satisfying the
hypotheses of Theorem~\ref{thm:disk} whose range contains arbitrarily
large finite sets of matrices with pairwise differences of rank one.
Here and in Subsection~\ref{sec:fold} we use the functions
\[
 \tau(u)=\dist(u,\{0\}\cup\{\pm2^j:j\in\Z\}),\qquad
 R_0(u)=\tfrac12(u+3\tau(u)).
\]
Between consecutive zeros of $\tau$, both functions are affine on each
side of the midpoint, with slopes $(1,2)$ or $(-1,-1)$.

Every interval $I\subset[0,\infty)$ contains a subinterval of length
at least $|I|/8$ on which both functions are affine. Indeed, the right
half of $I$ contains at most one power of two in its interior. It
therefore contains an interval of length at least $|I|/4$ lying
between two consecutive powers of two. At least half of this interval
lies on one side of their midpoint. For an arbitrary interval
$I\subset\R$, we first take the longer part on one side of zero.
By symmetry of $\tau$, the same argument gives a subinterval of length
at least $|I|/16$.

Let $J_0=\left(\begin{smallmatrix}0&-1\\1&0\end{smallmatrix}\right)$,
$\Sspace=\R J_0$, and
\[
 V(u)=\operatorname{diag}(\tau(u),R_0(u))+\one_{[0,\infty)}(u)I_2.
\]
Since $J_0$ is an isometry, \eqref{eq:free} holds with $\lambda=1$.
Moreover, $V$ is Lipschitz on each of the half-lines $(-\infty,0)$
and $[0,\infty)$, so \eqref{eq:onegrid} holds.
On the subinterval obtained above, omitting the endpoint zero if
necessary, we have $V(u)-V(v)=t\operatorname{diag}(1,s)$ with
$|t|=|u-v|$ and $s\in\{1,2\}$. Since $L_\xi=\xi^\perp$,
\[
 q(u,v)=|t|\min_{|\xi|=1}(\xi_1^2+s\xi_2^2)=|u-v|.
\]
Thus condition \textup{(b)} of Theorem~\ref{thm:geometry} holds with
$\theta=1/16$, $A=\sqrt5$ and $b_0=1$.

Take
\[
 \pi(a)=\tau(a_1+\sin a_2),\qquad
 U(a,b)=V(\pi(a))+\tanh(b_1)J_0.
\]
Applying the preceding observation to a diameter of $B(a,r)$ parallel
to the first coordinate axis gives $|\pi(B(a,r))|\ge r/8$.
Thus $\pi$ is noncollapsing. Since $U$ is Lipschitz in $b$ with
$L=1$, Theorem~\ref{thm:disk} applies.

Nevertheless, \eqref{eq:ainfty} fails with $\gamma=1$. Indeed,
fix $a_2\in[-2,2]$. For $4\delta<2^j<1$, the disjoint intervals
$2^j-\sin a_2+(0,\delta)$ lie in $[-2,2]$ and are each mapped
isometrically onto $(0,\delta)$ by $\pi$. Integrating in $a_2$ gives
\[
 \big|[-2,2]^2\cap\pi^{-1}((0,\delta))\big|
 \gtrsim\delta\log(1/\delta)
\]
for all sufficiently small $\delta>0$.

In any finite partition of the range of $U$, some class contains
two matrices whose difference has rank one. Indeed, choose
arbitrarily many distinct dyadic numbers $d_j\in(0,1/4)$ and let
$0<t<\min_j d_j/2$. Fixing $a_2$ and $b$, set $x_j=(a_j,b)$, where
$a_j=(1+d_j+t-\sin a_2,a_2)$. Then $\pi(a_j)=d_j+t$,
$\tau(d_j+t)=t$ and $R_0(d_j+t)=d_j/2+2t$. Hence
\[
 U(x_i)-U(x_j)=\frac{d_i-d_j}{2}
 \begin{pmatrix}0&0\\0&1\end{pmatrix},
\]
which has rank one whenever $i\ne j$.

This remains true after removing any prescribed null set of centers,
since each map $(t,a_2,b)\mapsto x_j$ preserves Lebesgue measure.
The same construction with $\pi(a)=a_1+\sin a_2$, omitting the
translation by $1$, also exhibits the jump of $V$ at zero.

\subsection{An application with two coupled normal coordinates}\label{sec:coupled}
In the example below, varying only the first vertical coordinate of
the center may give a rank-one difference of slopes. The corresponding
disks cannot intersect when $\eps L<1$.

In the coordinates of Subsection~\ref{sec:heis}, the intrinsic graph of
$\phi:\R^2\to\R$ over the vertical plane in $\mathbb H_1$ is parametrized by
\[
 (0,u,b)(\phi(u,b),0,0)=(\phi(u,b),u,b-u\phi(u,b)/2).
\]
A characteristic solves $b'(u)=\phi(u,b(u))$. Along it we have
(cf.~\cite[Lemma 3.1]{CLZintrinsic})
\begin{equation}\label{eq:char}
 \frac{d}{du}\phi(u,b(u))=\nabla^\phi\phi(u,b(u)).
\end{equation}
For smooth $\phi$, we have $\nabla^\phi\phi=\partial_u\phi+\phi\partial_b\phi$.

To prove \eqref{eq:char} under the hypotheses of the following
proposition, fix $u$ and let $\Phi=\phi(u,b(u))$. By the group law,
after translating the graph point over $(u,b(u))$ to the identity,
the graph point over $(u+h,b(u)+\Phi h)$ has base coordinates $(h,0)$.
Hence intrinsic differentiability gives
\[
 \phi(u+h,b(u)+\Phi h)=\Phi+h\nabla^\phi\phi(u,b(u))+o(|h|).
\]
Since $b'(u)=\Phi$, we have $b(u+h)=b(u)+\Phi h+o(|h|)$.
Vertical Lipschitz continuity lets us replace $b(u)+\Phi h$ by
$b(u+h)$ with error $o(|h|)$, proving \eqref{eq:char}.

\begin{proposition}[Coupled normal coordinates]\label{thm:coupled}
Let $m=d=2$. Suppose that $\phi:\R^2\to\R$ is intrinsically $C^1$
and uniformly $L$-Lipschitz in its second variable. Assume that
\begin{equation}\label{eq:grad}
 0<\lambda_0\le\nabla^\phi\phi\le\Lambda.
\end{equation}
Let $V:\R\to\R$ satisfy \eqref{eq:onegrid} and suppose that the closure
of its graph is uniformly rectifiable. Assume that for some $\eta>0$
each dyadic interval $I$ contains $u<u'$ with $V(u')-V(u)\ge\eta|I|$.

For $x=(u,v,b_1,b_2)\in\R^4$, define
\begin{equation}\label{eq:coupled}
 U(x)=\begin{pmatrix}\phi(u,b_1+v^2/2)&-v\\ v&V(u)\end{pmatrix}.
\end{equation}
Then $\|M_\eps^U f\|_2\lesssim\|f\|_2$ uniformly for $\eps L\le1$,
with no restriction on $|v|$.
\end{proposition}

\begin{proof}
As in the proof of Proposition~\ref{prop:codes}, for each dyadic interval
$I$ outside a family satisfying the Carleson packing condition we can
choose an affine function $A_I$ of uniformly bounded slope with
$\sup_{u\in5I}|V(u)-A_I(u)|\le(\eta/12)|I|$.
The assumption on $V$ implies that $A_I'\ge5\eta/6$. Hence, whenever
$u\in I$ and $|I|/2<|u'-u|\le|I|$, we have $u'\in5I$ and
\[
 V(u')-V(u)=q(u'-u),\qquad \eta/2\le q\le C.
\]

At an intersection $X_x(t)=X_{x'}(s)$ with
$\supnorm{t},\supnorm{s}\le\eps$, let $h=u'-u=t_1-s_1$,
$\ell=v'-v=t_2-s_2$, $\beta=b_1+v^2/2$ and $\Phi=\phi(u,\beta)$.
Define $\beta'$ and $\Phi'$ similarly and write $\Delta\Phi=\Phi'-\Phi$.
The first vertical coordinate of the intersection equation gives
\[
 b_1'-b_1=\Phi h-v\ell-\Delta\Phi\,s_1+\ell s_2.
\]
Since $(v'^2-v^2)/2=v\ell+\ell^2/2$, the terms involving $v\ell$
cancel, yielding
\begin{equation}\label{eq:cancel}
 \beta'-\beta-\Phi h=-\Delta\Phi\,s_1+\tfrac12\ell(t_2+s_2).
\end{equation}

Let $\gamma$ be the characteristic through $(u,\beta)$, so that
$\gamma(u)=\beta$ and $\gamma'(u)=\Phi$. By \eqref{eq:char} and
\eqref{eq:grad}, $\lambda_0\le\gamma''\le\Lambda$. Hence
$\gamma'(u')=\Phi+ah$ and $|\gamma(u')-\beta-\Phi h|\le\tfrac12\Lambda h^2$
for some $a\in[\lambda_0,\Lambda]$. Since $\gamma'(u')=\phi(u',\gamma(u'))$,
the Lipschitz continuity of $\phi$ in its second variable and
\eqref{eq:cancel} give
\[
 |\Delta\Phi-ah|\le L|\beta'-\gamma(u')|
 \le L\bigl(\tfrac12\Lambda h^2+\eps(|\Delta\Phi|+|\ell|)\bigr).
\]
Since $|h|\le2\eps$ and $|\Delta\Phi|\le|\Delta\Phi-ah|+\Lambda|h|$,
it follows that for $L\eps\le1/2$,
\begin{equation}\label{eq:contactphi}
 \Delta\Phi=ah+O_\Lambda\bigl(L\eps(|h|+|\ell|)\bigr).
\end{equation}

For $h\ne0$, choose a dyadic interval $I\ni u$ with
$|I|/2<|h|\le|I|$. If $I$ lies outside the exceptional family, then
\[
 D=U(x')-U(x)=
 \begin{pmatrix}\Delta\Phi&-\ell\\ \ell&qh\end{pmatrix},
 \qquad \eta/2\le q\le C.
\]
By \eqref{eq:contactphi},
\[
 \det D=qh\Delta\Phi+\ell^2
 \ge\frac{\lambda_0\eta}{2}h^2+\ell^2-O(L\eps)(h^2+\ell^2).
\]
If $h=0$, then $\det D=\ell^2$. In either case,
$\|D\|\lesssim|h|+|\ell|$ by \eqref{eq:contactphi}.
Thus for $L\eps\le c_*$ with $0<c_*\le1/2$ sufficiently small,
$\det D\gtrsim\|D\|^2$. Since $\smin(D)\|D\|=|\det D|$, we obtain
$\smin(D)\gtrsim\|D\|$.

For small enough $\kappa>0$, every exceptional pair satisfies
\eqref{eq:discard} with $\pi(u,v)=u$ and $B_r$ the union of exceptional
intervals of length $r$. Proposition~\ref{prop:transfer} gives the local bound.

Since $\eps L\le1$, the preceding argument and comparison of balls
with cubes give the estimate for $r\le c_*\eps$. For $c_*\eps\le r\le\eps$, we have
$\mathcal A_r(|f|)\le c_*^{-2}\mathcal A_\eps(|f|)$. Since $m=d=2$ and $U$ is
$L$-Lipschitz in the vertical variables, Remark~\ref{rem:largest-disk}
gives $\|\mathcal A_\eps(|f|)\|_2\lesssim\|f\|_2$. This completes the proof.
\end{proof}

\subsection{An example beyond the hypotheses of Theorem~\ref{thm:disk}}
\label{sec:coupled-example}
The following field satisfies the hypotheses of
Proposition~\ref{thm:coupled} but lies outside the scope of
Theorem~\ref{thm:disk}. Two centers with the same horizontal
coordinates can have slopes differing by a matrix of rank one.
For small radii the corresponding disks cannot intersect.

Let $\phi(u,b)=u+\delta\tanh(b-u^2/2)$, where $0<\delta<1/2$.
Writing $s=b-u^2/2$, we have
$\nabla^\phi\phi=\partial_u\phi+\phi\partial_b\phi
=1+\delta^2\tanh(s)\operatorname{sech}^2(s)$.
Thus \eqref{eq:grad} holds with $\lambda_0=3/4$ and $\Lambda=5/4$.
Moreover, $\phi$ is $\delta$-Lipschitz in its second variable.

Define
\[
 V(u)=\begin{cases}
 u,&u\le0,\\
 u-2^j,&2^j\le u<2^{j+1},\quad j\in\Z.
 \end{cases}
\]
Every dyadic interval in $[0,\infty)$ either lies in a single branch
of $V$ or has left endpoint zero. Hence \eqref{eq:onegrid} holds.
As in Subsection~\ref{sec:tent}, every interval $I$ contains a
subinterval of length at least $|I|/8$ on which $V$ is affine with
slope one. This verifies both the assumption on the increments of $V$
with $\eta=1/16$ and condition \textup{(b)} of Theorem~\ref{thm:geometry}
with $\Sspace=\{0\}$. Consequently, the closure of the graph of $V$
is uniformly rectifiable.

For any finite set of distinct $d_j\in2^\Z$, let $u_j=d_j+t$,
where $0<t<\min_j d_j$, and set $b_{1,j}=s+u_j^2/2-v^2/2$.
Keeping $s,v,b_2$ fixed, let $x_j=(u_j,v,b_{1,j},b_2)$. Then
\[
 U(x_j)=\begin{pmatrix}
 u_j+\delta\tanh s&-v\\ v&t
 \end{pmatrix}.
\]
Thus every pairwise difference has rank one. This remains true
after removing any prescribed null set of centers, since each map
$(t,v,s,b_2)\mapsto x_j$ preserves Lebesgue measure.

These rank-one differences can occur at intersections of arbitrarily
small disks. Indeed, take $s=v=0$ and $d_j<\eps$ for all $j$.
For $h=u_j-u_i$, we have $|h|/2<\eps$ and
\[
 X_{x_i}(h/2,0)=X_{x_j}(-h/2,0).
\]

Rank-one differences also arise by varying $b_1$ alone. This
precludes the representation \eqref{eq:model} under \eqref{eq:free},
since every nonzero matrix in $\Sspace$ has full rank. However, at
an intersection, \eqref{eq:cancel} gives
$|b_1'-b_1|\le\delta\eps|b_1'-b_1|$, which is impossible for distinct
centers differing only in $b_1$ when $\delta\eps<1$.

\section{Exceptional scales depending on the full center}\label{sec:full}

Fix $0<\kappa\le1$. Recall that two centers $x=(a,b)$ and
$z=(c,e)$ of intersecting disks form an \emph{exceptional} pair if
\[
 \smin(U(z)-U(x))<\kappa\|U(z)-U(x)\|.
\]
In Proposition~\ref{prop:transfer}, for every exceptional pair
with $|\pi(a)-\pi(c)|>h_j$, we required that
\[
 \pi(a)\in B_r,\qquad r/2<|\pi(a)-\pi(c)|\le r
\]
for some $r\in2^\Z$. In particular, the set of scales $r$ for
which $\pi(a)\in B_r$ depends only on $a$.

Let $\Omega\subset\R^{m+d}$ be a Borel set. Throughout this section
we assume that $\|U\|\le B$ and $\Lip(U)\le L_1$ on $\R^{m+d}$.
As in \eqref{eq:vertical}, $L$ denotes the Lipschitz bound in the
vertical variable.

Fix $\eps_0>0$. For $x=(a,b)\in\Omega$, we call $r\in2^\Z$
an \emph{exceptional scale at $x$} if there exists
$z=(c,e)\in\Omega$ such that the pair $x,z$ is exceptional and
\[
 X_x(t)=X_z(s)\quad\text{for some } |t|,|s|\le\eps_0,
 \qquad r/2<|a-c|\le r.
\]
In the example in Subsection~\ref{sec:fold}, for every $a$ in a
fixed open set and every sufficiently small dyadic $r$, one can
choose $b$ so that $r$ is exceptional at $(a,b)$. The horizontal
projection of the exceptional centers thus contains this open
set at every such scale. We shall count exceptional scales at the full center
$x=(a,b)$.

For each $x=(a,b)\in\R^{m+d}$, let
\[
 V_x(t)=U(X_x(t))=U(a+t,b+U(x)t),\qquad t\in\R^m.
\]
Thus $V_x$ is the restriction of $U$ to the plane through $x$
with slope $U(x)$, written in the coordinates $t$. For $r>0$, set
\begin{equation}\label{eq:local-flat}
 \alpha(x,r)=\frac1r\inf_A\sup_{|t|\le r}\HS{V_x(t)-A(t)},
\end{equation}
where the infimum is taken over all affine maps
$A:\R^m\to\R^{d\times m}$.

The Lipschitz constants of $V_x$ are bounded independently of $x$.
Indeed,
\[
 \HS{V_x(t)-V_x(s)}
 \le\sqrt d\,L_1|X_x(t)-X_x(s)|
 \le\sqrt{d(1+B^2)}\,L_1|t-s|.
\]
The first inequality uses the Lipschitz bound for $U$ and
$\HS{D}\le\sqrt d\,\|D\|$ for $D\in\R^{d\times m}$.
For the second, we use
\[
 |X_x(t)-X_x(s)|^2
 =|t-s|^2+|U(x)(t-s)|^2
 \le(1+B^2)|t-s|^2.
\]

To see that $\alpha(x,r)$ is continuous in $(x,r)$ for $r>0$,
rescale to the unit ball. We have
\[
 r\alpha(x,r)=\inf_A\sup_{|t|\le1}\HS{V_x(rt)-A(t)},
\]
since $t\mapsto A(rt)$ runs through all affine maps as $A$ does.
Hence, by the triangle inequality,
\begin{equation}\label{eq:flat-continuity}
 |r\alpha(x,r)-r'\alpha(x',r')|
 \le\sup_{|t|\le1}\HS{V_x(rt)-V_{x'}(r't)}.
\end{equation}
By continuity of $(x,r,t)\mapsto V_x(rt)$ and compactness of the
closed unit ball, $V_{x'}(r't)$ converges uniformly to $V_x(rt)$
for $|t|\le1$ as $(x',r')\to(x,r)$. Hence $r\alpha(x,r)$ is
continuous, and so is $\alpha(x,r)$ for $r>0$.

\begin{theorem}[Affine approximation along disks]\label{thm:full}
Suppose there exists $\alpha_0>0$ such that, for every $x\in\Omega$,
\begin{equation}\label{eq:need}
 \alpha(x,r)\ge\alpha_0
 \qquad\text{whenever $r$ is an exceptional scale at $x$.}
\end{equation}
Then the maximal inequality \eqref{eq:main} holds for
$0<\eps\le\eps_*$, where $\eps_*>0$ and the constant in
\eqref{eq:main} depend only on $m,d,B,L_1,L,\kappa,\alpha_0$
and $\eps_0$. If $m\ge2d-2$, the inequality holds for every
finite $\eps>0$ satisfying $\eps L\le1$, with the constant
also allowed to depend on $\eps/\eps_*$.

Furthermore, if there exist $\eta,r_0>0$ such that
\begin{equation}\label{eq:tracevolume}
 \big|\{V_x(t)^*\xi:|t|\le r\}\big|_m\ge\eta r^m
\end{equation}
for every $x\in\Omega$, every unit vector $\xi\in\R^d$ and every
$0<r\le r_0$, then \eqref{eq:need} holds for a suitable choice
of $\kappa,\alpha_0$ and $\eps_0$.
\end{theorem}

\begin{proof}[Proof that \eqref{eq:tracevolume} implies \eqref{eq:need}]
Assume \eqref{eq:tracevolume}. Set
\[
 M=1+\sqrt{d(1+B^2)}\,L_1,\qquad
 \beta=\min\left\{1,\frac{\eta}{2^mM^{m-1}}\right\},\qquad
 \alpha_0=\frac{\beta}{10},\qquad \kappa=\frac{\beta}{8M}.
\]
Choose $\eps_0>0$ so that $L\eps_0\le\kappa$ and $4\eps_0\le r_0$.

Suppose that $r$ is an exceptional scale at $x=(a,b)$. Choose
$z=(c,e)\in\Omega$ and $t,s$ as in the definition, and set
\[
 h=c-a=t-s,\qquad D=U(z)-U(x).
\]
Since the pair $x,z$ is exceptional, there is a unit vector
$\xi\in\R^d$ such that $|D^*\xi|<\kappa\|D\|$. By
\eqref{eq:contact}, $z-X_x(h)=(0,-Ds)$. Thus \eqref{eq:vertical}
gives
\[
 \|D-(V_x(h)-V_x(0))\|
 =\|U(z)-U(X_x(h))\|\le L|s|\,\|D\|\le\kappa\|D\|.
\]
Since $\Lip(V_x)\le M$ and $\kappa\le1/2$, we have
$\|D\|\le2M|h|$. It follows that
\[
 |(V_x(h)-V_x(0))^*\xi|
 \le |D^*\xi|+\kappa\|D\|\le4\kappa M|h|.
\]

Suppose that $\alpha(x,r)<\alpha_0$. Choose an affine map $A$ with
\[
 \sup_{|u|\le r}\HS{V_x(u)-A(u)}<\alpha_0r
\]
and write $A(u)^*\xi=A(0)^*\xi+B_\xi u$, where $B_\xi$ is an
$m\times m$ matrix. Comparing $A$ with $V_x$ at $0$ and $h$ and
using $r/2<|h|\le r$, we obtain
\[
 \smin(B_\xi)\le\frac{|B_\xi h|}{|h|}
 \le 4\kappa M+\frac{2\alpha_0r}{|h|}
 <4\kappa M+4\alpha_0.
\]

To bound $\smin(B_\xi)$ from below, choose a unit vector
$v\in\R^m$ with $|B_\xi^*v|=\smin(B_\xi)$. For $|u|\le r$,
\[
 |\langle V_x(u)^*\xi-A(0)^*\xi,v\rangle|
 \le |\langle u,B_\xi^*v\rangle|+\alpha_0r
 \le r\big(\smin(B_\xi)+\alpha_0\big).
\]
Thus $\{V_x(u)^*\xi:|u|\le r\}$ has width at most
$2r(\smin(B_\xi)+\alpha_0)$ in the direction $v$ and diameter at
most $2Mr$. Since $r<2|t-s|\le4\eps_0\le r_0$, we may apply
\eqref{eq:tracevolume}. Bounding the volume by that of a box
with one edge parallel to $v$, we obtain
\[
 \eta r^m\le 2r\big(\smin(B_\xi)+\alpha_0\big)(2Mr)^{m-1}.
\]
Consequently,
\begin{equation}\label{eq:rank-bound}
 \beta\le\smin(B_\xi)+\alpha_0<4\kappa M+5\alpha_0=\beta.
\end{equation}
This contradiction proves \eqref{eq:need}.
\end{proof}

\smallskip\noindent
\emph{A dimension restriction.}
If $m$ is odd and $d\ge2$, then \eqref{eq:tracevolume} forces
$|\Omega|=0$.

Suppose to the contrary that $|\Omega|>0$. By Rademacher's theorem,
we can choose $x\in\Omega$ at which $U$ is differentiable.
Then $V_x$ is differentiable at $0$, and
\[
 \sup_{|t|\le r}\HS{V_x(t)-V_x(0)-DV_x(0)[t]}=o(r)
\]
as $r\to0$. For each unit vector $\xi\in\R^d$, define the linear
map $B_\xi:\R^m\to\R^m$ by
\[
 B_\xi h=(DV_x(0)[h])^*\xi.
\]
Apply the preceding width estimate with the first-order Taylor
polynomial of $V_x$ at $0$ as the affine map. For every unit vector
$\xi$, \eqref{eq:tracevolume} gives
\[
 \eta r^m\le 2r\big(\smin(B_\xi)+o(1)\big)(2Mr)^{m-1}.
\]
Dividing by $r^m$ and letting $r\to0$ gives
\[
 \smin(B_\xi)\ge\frac{\eta}{2^mM^{m-1}}>0.
\]
In particular, $B_\xi$ is invertible for every unit vector $\xi$.

On the other hand, since $B_{-\xi}=-B_\xi$ and $m$ is odd,
\[
 \det B_{-\xi}=-\det B_\xi.
\]
As $S^{d-1}$ is connected for $d\ge2$, the continuity of
$\xi\mapsto\det B_\xi$ implies that $\det B_\xi=0$ for some
$\xi\in S^{d-1}$, a contradiction.

There is no such dimension restriction on \eqref{eq:need},
as can be seen by taking $U$ to be constant.

\smallskip\noindent
\emph{Affine approximation on a single disk.}
The next lemma follows from Dorronsoro's theorem
\cite{Dorronsoro} in the form stated in \cite[Theorem~1.1]{Orponen}.

\begin{lemma}\label{lem:flat}
Let $V:\R^m\to\R^l$ be an $M_1$-Lipschitz map. Fix $C\ge1$ and
$\delta>0$. Given a cube $Q_0\subset\R^m$, let $\mathcal M$ be
the family of dyadic subcubes $Q$ of $Q_0$ satisfying
\begin{equation}\label{eq:flat-threshold}
 \inf_A\sup_{u\in CQ}|V(u)-A(u)|\ge\delta\ell_Q,
\end{equation}
where the infimum is taken over all affine maps $A:\R^m\to\R^l$.
Then $\mathcal M$ satisfies the Carleson packing condition
\begin{equation}\label{eq:flat-packing}
 \sum_{\substack{Q\in\mathcal M\\Q\subseteq I}}|Q|
 \lesssim_{m,l,M_1,C,\delta}|I|
\end{equation}
for every dyadic subcube $I$ of $Q_0$.
\end{lemma}

\begin{proof}
For each dyadic subcube $Q$ of $Q_0$, set $D=(C+2)Q$ and define
$a_D$ as in \eqref{eq:affine-error} by
\[
 a_D=\frac{1}{\ell_D|D|}\inf_A\int_D|V(v)-A(v)|\,dv.
\]
Choose $0<\rho\le1$ so that $M_1\rho\le\delta/2$. For every
$u\in CQ$, the ball $B=B(u,\rho\ell_Q)$ lies in $D$. Since the
average of an affine map $A$ over $B$ equals $A(u)$, we have
\[
 \begin{aligned}
 |V(u)-A(u)|
 &\le\frac1{|B|}\int_B|V(u)-V(v)|\,dv
      +\frac1{|B|}\int_B|V(v)-A(v)|\,dv\\
 &\le\frac{\delta}{2}\ell_Q+\frac1{|B|}\int_D|V(v)-A(v)|\,dv.
 \end{aligned}
\]
Taking the supremum over $u\in CQ$ and then the infimum over $A$,
we obtain, for $Q\in\mathcal M$,
\[
 \delta\ell_Q\le\frac{\delta}{2}\ell_Q
       +\frac{\ell_D|D|}{|B|}a_D.
\]
Since $\ell_D=(C+2)\ell_Q$ and $|B|\approx_m\rho^m|Q|$, this
gives $a_{(C+2)Q}\gtrsim_{m,C}\delta\rho^m$.

By Dorronsoro's theorem \cite{Dorronsoro},
\begin{equation}\label{eq:dorronsoro-sum}
 \sum_{Q\subseteq I}a_{(C+2)Q}^2|Q|\lesssim_{m,l,M_1,C}|I|.
\end{equation}
Here we apply \cite[Theorem~1.1]{Orponen} to each component of
$V$ after translation and dilation. We take $p=1$ for $m\ge2$.
For $m=1$, we use the estimate with $p=\infty$, since the mean
error is at most the uniform error. Restricting the sum to
$Q\in\mathcal M$ gives \eqref{eq:flat-packing}.
\end{proof}

For the maps $V_x$ defined above and each dyadic $r>0$, set
\[
 E_r=\{x\in\R^{m+d}:\alpha(x,r)\ge\alpha_0\}.
\]
By \eqref{eq:need}, if $r$ is an exceptional scale at $x\in\Omega$,
then $x\in E_r$. We shall estimate the contribution of all scales
$r$ for which $x\in E_r$.

\begin{lemma}[A square estimate for exceptional scales]\label{lem:cubic}
Fix $A_0\ge1$ and $\alpha_0>0$. There exists $r_*>0$, depending
only on $A_0,\alpha_0,B,L_1,m$ and $d$, such that
\begin{equation}\label{eq:cubicsq}
 \sum_{\substack{r\in2^\Z\\r\le r_*}}
 \|\one_{E_r}C_{A_0r}f\|_2^2\lesssim\|f\|_2^2.
\end{equation}
\end{lemma}

\begin{proof}
Let $\mathcal R$ be a finite set of dyadic radii $r\le r_*$. We
prove \eqref{eq:cubicsq} with the sum restricted to $\mathcal R$
and a constant independent of $\mathcal R$. Choose $r_*>0$ so
that $\sqrt m\,A_0r_*L_1\le1/100$. We shall decrease $r_*$
further if necessary.

For $r\in\mathcal R$, set
\[
 Y_r=\{X_z(s):z\in E_r,\ \supnorm{s}\le A_0r\}.
\]
The set $Y_r$ is closed. Indeed, suppose $X_{z_j}(s_j)$ converges,
where $z_j\in E_r$ and $\supnorm{s_j}\le A_0r$. The centers
$z_j$ are bounded, since
\[
 |X_{z_j}(s_j)-z_j|\le\sqrt{1+B^2}\,|s_j|
 \le\sqrt{m(1+B^2)}\,A_0r.
\]
Passing to a subsequence, we may assume that $(z_j,s_j)$ tends
to $(z,s)$. By continuity of $\alpha(\cdot,r)$, $E_r$ is closed,
so $z\in E_r$. Thus the limit is $X_z(s)\in Y_r$.

For $R\in\mathcal R$, set
\[
 S_R(y)=\sum_{\substack{r\in\mathcal R\\r\le R}}\one_{Y_r}(y).
\]
We first show that
\begin{equation}\label{eq:count}
 C_{A_0R}(S_R^2)(x)\lesssim1
\end{equation}
uniformly in $x\in\R^{m+d}$ and $R\in\mathcal R$.

\smallskip\noindent
\emph{Proof of \eqref{eq:count}.}
Fix $x\in\R^{m+d}$ and $R\in\mathcal R$. Set
$Q_0=[-A_0R,A_0R)^m$. If $t\in Q_0$ and $X_x(t)\in Y_r$ for
some $r\in\mathcal R$ with $r\le R$, then
\[
 X_x(t)=X_z(s)\qquad\text{for some }z\in E_r,\quad
 \supnorm{s}\le A_0r.
\]
Since $\|U\|\le B$, we have
\[
 |x-z|\le\sqrt{1+B^2}(|t|+|s|)\lesssim_{A_0,B,m}R.
\]

We shall compare the restrictions of $U$ to the two planes near
their point of intersection. For every $w\in\R^m$, we have
\[
 X_z(w)-X_x(t-s+w)=\big(0,(U(z)-U(x))(w-s)\big).
\]
Hence, for $|w|\le r$, the Lipschitz continuity of $U$ gives
\[
 \begin{aligned}
 \HS{V_z(w)-V_x(t-s+w)}
 &\le\sqrt d\,L_1\|U(z)-U(x)\|\,|w-s|\\
 &\le\sqrt d\,L_1^2|x-z|\,|w-s|\\
 &\lesssim_{A_0,B,m,d}L_1^2Rr.
 \end{aligned}
\]
Since $R\le r_*$, by choosing $r_*$ sufficiently small we obtain
\[
 \sup_{|w|\le r}\HS{V_z(w)-V_x(t-s+w)}\le\frac{\alpha_0r}{2}.
\]

Let $Q$ be the dyadic subcube of $Q_0$ of side length $2A_0r$
containing $t$. Since
\[
 \supnorm{w-s}\le(1+A_0)r\le\ell_Q,
\]
we have $t-s+w\in5Q$ whenever $|w|\le r$.

For any affine map $A$, the map $w\mapsto A(t-s+w)$ is affine.
Since $z\in E_r$, the preceding estimates give
\begin{equation}\label{eq:scale-flat}
 \alpha_0r\le\sup_{|w|\le r}\HS{V_z(w)-A(t-s+w)}
 \le\frac{\alpha_0r}{2}+\sup_{u\in5Q}\HS{V_x(u)-A(u)}.
\end{equation}
Consequently,
\[
 \inf_A\sup_{u\in5Q}\HS{V_x(u)-A(u)}
 \ge\frac{\alpha_0r}{2}=\frac{\alpha_0}{4A_0}\ell_Q.
\]

Let $\mathcal M$ be the family of all dyadic subcubes $Q$ of
$Q_0$ obtained in this way as $r$ and $t$ vary. Applying
Lemma~\ref{lem:flat} to $V_x$ with $C=5$ and
$\delta=\alpha_0/(4A_0)$, we obtain
\[
 \sum_{\substack{Q\in\mathcal M\\Q\subseteq I}}|Q|\lesssim |I|
\]
for every dyadic subcube $I$ of $Q_0$. The implicit constant is
independent of $x$ and $R$, since the Lipschitz constants of
$V_x$ are uniformly bounded.

For each $t\in Q_0$, every radius $r$ counted by $S_R(X_x(t))$
gives a cube $Q\in\mathcal M$ of side length $2A_0r$ containing
$t$. Distinct radii give distinct cubes, so
\begin{equation}\label{eq:scale-count}
 S_R(X_x(t))\le\sum_{Q\in\mathcal M}\one_Q(t).
\end{equation}
Squaring both sides and integrating over $Q_0$, we obtain
\[
 \begin{aligned}
 \int_{Q_0}S_R(X_x(t))^2\,dt
 &\le\sum_{P,Q\in\mathcal M}|P\cap Q|
 \le2\sum_{Q\in\mathcal M}
       \sum_{\substack{P\in\mathcal M\\P\subseteq Q}}|P|\\
 &\lesssim\sum_{Q\in\mathcal M}|Q|
 \lesssim |Q_0|.
 \end{aligned}
\]
The second inequality uses the nesting of intersecting dyadic
cubes. We apply the Carleson packing condition for $\mathcal M$
first inside each $Q$ and then inside $Q_0$. Dividing by $|Q_0|$
gives \eqref{eq:count}.

\smallskip
If $x\in E_R$, then $X_x(t)\in Y_R$ for $\supnorm{t}\le A_0R$.
Thus, by the Cauchy--Schwarz inequality and \eqref{eq:count},
\[
 |C_{A_0R}f(x)|^2
 \le C_{A_0R}\big((1+S_R)^2\big)(x)\,
       C_{A_0R}\left(\frac{\one_{Y_R}|f|^2}{(1+S_R)^2}\right)(x)
 \lesssim C_{A_0R}\left(\frac{\one_{Y_R}|f|^2}{(1+S_R)^2}\right)(x).
\]
Integrating over $E_R$ and applying \eqref{eq:adjoint}, we obtain
\begin{equation}\label{eq:radius-weighted}
 \|\one_{E_R}C_{A_0R}f\|_2^2
 \lesssim\int_{Y_R}\frac{|f(y)|^2}{(1+S_R(y))^2}\,dy.
\end{equation}

For fixed $y$, list the radii $R\in\mathcal R$ for which $y\in Y_R$
in increasing order $R_1<\cdots<R_N$. Then $S_{R_j}(y)=j$, so
\[
 \sum_{R\in\mathcal R}\frac{\one_{Y_R}(y)}{(1+S_R(y))^2}
 =\sum_{j=1}^N\frac1{(1+j)^2}
 \le\sum_{j=1}^N\left(\frac1j-\frac1{j+1}\right)\le1.
\]
Summing \eqref{eq:radius-weighted} over $R\in\mathcal R$ gives
\eqref{eq:cubicsq} for every finite set of radii. The general
case follows by monotone convergence.
\end{proof}

\begin{proof}[Proof of Theorem~\ref{thm:full}]
We have proved that \eqref{eq:tracevolume} implies \eqref{eq:need}.
It remains to deduce \eqref{eq:main} from \eqref{eq:need}.

\smallskip\noindent
\emph{Small radii.}
Let $r_*$ be given by Lemma~\ref{lem:cubic} with $A_0=2$.
Choose $\eps_*>0$ sufficiently small so that
\[
 \sqrt m\,\eps_*\le\eps_0,\qquad
 \sqrt m\,\eps_*L\le\frac1{100},\qquad
 4\sqrt m\,\eps_*\le r_*.
\]

Fix $0<\eps\le\eps_*$. We use the notation of
Subsection~\ref{sec:exceptional-pairs}. In particular, recall that
\[
 h_i=2^{-i}\eps,\qquad Q_i=[-h_i,h_i)^m,\qquad 0\le i\le J.
\]
By \eqref{eq:reduce}, it suffices to show that
\begin{equation}\label{eq:ordered-target}
 \mathcal B\lesssim 1+T
\end{equation}
uniformly in $J$ and $\mathbf g$.

For $i\le j$, consider an exceptional pair $x=(a,b)$ and $z=(c,e)$
in $\Omega$ such that
\[
 X_x(t)=X_z(s),\qquad t\in Q_i,\quad s\in Q_j.
\]
We split $\mathcal B$ according to whether $|c-a|\le h_j$ or
$|c-a|>h_j$, as in Proposition~\ref{prop:transfer}. For
$|c-a|\le h_j$, the first part of the proof of
Proposition~\ref{prop:transfer} with $\pi(a)=a$ bounds the
contribution by a constant.

Suppose now that $|c-a|>h_j$. Let $r$ be the unique dyadic number
satisfying
\[
 r/2<|c-a|\le r.
\]
Since $|t|,|s|\le\sqrt m\,\eps\le\eps_0$, $r$ is an exceptional
scale at $x$. Hence $x\in E_r$ by \eqref{eq:need}.

Moreover, since $t=c-a+s$, we have
\[
 \supnorm{t}\le |c-a|+h_j\le2r
\]
and
\[
 r<2|c-a|=2|t-s|\le2\sqrt m(h_i+h_j)\le4\sqrt m\,h_i.
\]
Thus, for each fixed $r$, we have the three conditions
\[
 x\in E_r,\qquad \supnorm{t}\le2r,\qquad r\le4\sqrt m\,h_i,
\]
none of which involves $j$ or $s$.

The integrand in $\mathcal B$ is nonnegative. Keeping only these
three conditions, we can sum over $0\le j\le J$ and integrate
over all of $Q_j$ in $s$.

Set
\[
 \widetilde w=\sum_{j=0}^J\widetilde C_{h_j}g_j.
\]
By the adjoint estimate following \eqref{eq:adjoint-average}, we have
\begin{equation}\label{eq:tilde-bound}
 \|\widetilde w\|_2\lesssim\|w\|_2\le T.
\end{equation}
Set
\[
 H(x)=\sup_{\substack{r\in2^\Z\\r\le r_*}}
       \one_{E_r}(x)C_{2r}\widetilde w(x).
\]
By Lemma~\ref{lem:cubic},
\[
 \|H\|_2^2\le
 \sum_{\substack{r\in2^\Z\\r\le r_*}}
 \|\one_{E_r}C_{2r}\widetilde w\|_2^2
 \lesssim\|\widetilde w\|_2^2\lesssim T^2.
\]

For each $i$ and each dyadic $r\le4\sqrt m\,h_i\le r_*$, enlarging
the domain of integration to $[-2r,2r]^m$ gives
\[
 \frac{\one_{E_r}(x)}{|Q_i|}
 \int_{Q_i\cap[-2r,2r]^m}\widetilde w(X_x(t))\,dt
 \le\left(\frac{2r}{h_i}\right)^m H(x).
\]
Since $\sum_{r\in2^\Z,\,r\le4\sqrt m\,h_i}(2r/h_i)^m\lesssim_m1$,
summing first in $r$ and then in $i$ gives
\begin{equation}\label{eq:ordered-final}
 \mathcal B\lesssim1+\sum_i\int g_i H
 \le1+\Big\|\sum_i g_i\Big\|_2\|H\|_2
 \lesssim1+T.
\end{equation}
Thus \eqref{eq:finitesup} follows from \eqref{eq:reduce}.
As in Subsection~\ref{sec:fullrange},
enclosing each ball in a cube of comparable size and letting
$J\to\infty$, we obtain \eqref{eq:main} for $0<\eps\le\eps_*$.

\smallskip\noindent
\emph{Larger radii.}
Suppose that $m\ge2d-2$ and $\eps L\le1$. For $\eps_*<r\le\eps$,
we have
\[
 \mathcal A_r(|f|)(x)\le\left(\frac{\eps}{\eps_*}\right)^m \mathcal A_\eps(|f|)(x).
\]
The desired estimate now follows from the $L^2$ bound for $\mathcal A_\eps$
in Remark~\ref{rem:largest-disk}.
\end{proof}

\smallskip\noindent
\emph{Intrinsic disks.}
Let $x\mapsto W_x$ be a Lipschitz field of $m$-planes in $\R^{m+d}$.
Suppose that on a Borel set $\Omega$, the planes $W_x$ are graphs
of slopes $U(x)$ in fixed orthogonal coordinates, with $\|U(x)\|\le1$.

In place of \eqref{eq:model} and the geometric hypotheses of
Theorem~\ref{thm:disk}, suppose that \eqref{eq:need} holds for a
bounded Lipschitz extension of $U$ to $\R^{m+d}$. As in the proof
of Theorem~\ref{thm:real}, we have
\[
 A_r^W(|f|)(x)\le2^{m/2}\mathcal A_r(|f|)(x),\qquad x\in\Omega.
\]
Consequently, Theorem~\ref{thm:full} gives
\begin{equation}\label{eq:intrinsic-local}
 \|\one_\Omega M_\eps^W f\|_2\lesssim\|f\|_2
\end{equation}
for $0<\eps\le\eps_*$.

In real codimensions one and two, this estimate extends to all
$\eps>0$ satisfying $\eps L_W\le1$, with the constant also allowed
to depend on $\eps/\eps_*$. Indeed, for $\eps_*<r\le\eps$, we have
\[
 A_r^W(|f|)(x)\le
 \left(\frac{\eps}{\eps_*}\right)^m A_\eps^W(|f|)(x),
\]
and the $L^2$ bound for $A_\eps^W$ follows from
Theorem~\ref{outer:theorem}.

For the real, complex and quaternionic hyperplanes in
Corollary~\ref{thm:hyperplanes}, every nonzero difference $D$
of slopes satisfies $\smin(D)=\|D\|$. Thus there are no exceptional
scales, and \eqref{eq:need} holds automatically.

When applying the definition of an exceptional scale in the
following example, we take $r<\eps_0$.

\subsection{A moving family of folds in four dimensions}\label{sec:fold}

Take $m=d=2$ and let $\tau,R_0$ be the functions from
Subsection~\ref{sec:tent}, restricted to $[0,1]$. Set
$q_0(t)=\dist(t,2\Z)$. For $x=(a,b)\in\R^2\times\R^2$, set
\[
 \psi(b)=\tfrac18\tanh b_1,\qquad
 u=a_1+\psi(b),\qquad v=q_0(u),\qquad w=q_0(a_2),
\]
and define
\begin{equation}\label{eq:fold}
 U(a,b)=\begin{pmatrix}\tau(v)&w\\-w&R_0(v)\end{pmatrix}.
\end{equation}
This field is Lipschitz. Since $\tau\le1/4$ and $R_0\le3/4$
on $[0,1]$, we have $\|U\|\le w+3/4\le7/4$. The term $\psi(b)$
allows the folds in the first horizontal variable to move as
$b_1$ varies.

\smallskip\noindent
\emph{The volume bound.}
Fix $x$ and $0<r\le1/2$. Before applying $q_0$ in each coordinate,
the two parameters at $X_x(t)$ are
\[
 (u,a_2)+t+\big(\psi(b+U(x)t)-\psi(b),0\big).
\]
The last term vanishes at $0$ and has Lipschitz constant at most
$7/32<1/4$. Hence the image of $|t|\le r$ contains the ball
of radius $3r/4$ about $(u,a_2)$, by the contraction mapping
theorem. In particular it contains the square of side $r$ centered
at $(u,a_2)$.

Each coordinate interval of this square meets at most one turning
point of $q_0$. Its image therefore has length at least $r/2$.
The resulting rectangle in the $(v,w)$-plane contains a rectangle
$I\times J$ with $|I|\ge r/16$ and $|J|\ge r/2$ such that
$\tau,R_0$ are affine on $I$ with slopes $(1,2)$ or $(-1,-1)$,
by Subsection~\ref{sec:tent}. For every unit vector $\xi$, the map
\[
 (v,w)\longmapsto
 \big(\tau(v)\xi_1-w\xi_2,\,w\xi_1+R_0(v)\xi_2\big)
\]
is affine on this rectangle and has absolute Jacobian
$|\tau'\xi_1^2+R_0'\xi_2^2|\ge1$. Its image has area at least
$r^2/32$ and is contained in $\{V_x(t)^*\xi:|t|\le r\}$.
Thus \eqref{eq:tracevolume} holds with $\eta=1/32$, and
Theorem~\ref{thm:full} applies on $\R^4$.

\smallskip\noindent
\emph{Rank-one differences.}
As in Subsection~\ref{sec:tent}, choose arbitrarily many distinct
dyadic numbers $d_j\in(0,1/4)$ and take $0<s<\min_j d_j/2$.
Fix $a_2,b$ and let $x_j=((d_j+s-\psi(b),a_2),b)$.
At $x_j$ the diagonal entries are $s$ and $d_j/2+2s$, while the
off-diagonal entries are independent of $j$. Hence
\[
 U(x_i)-U(x_j)=\operatorname{diag}\big(0,(d_i-d_j)/2\big)
 \qquad(i\ne j).
\]
Each map $(s,a_2,b)\mapsto x_j$ preserves Lebesgue measure.
We may therefore choose the $x_j$ simultaneously outside any
prescribed null set. Taking more points than classes shows that
no finite partition of the remaining centers can make every nonzero
slope difference within a class invertible.

Nor can a finite measurable partition ensure that
$\smin(U(x)-U(z))\ge\kappa\|U(x)-U(z)\|$ for almost every pair
in each class, for any fixed $\kappa>0$.
Indeed, we may also require each $x_j$ to be a density point of
its class. Two of these points belong to the same class, and we
can approximate this pair by pairs in that class satisfying the
bound. Continuity then contradicts the rank-one difference above.

\smallskip\noindent
\emph{The moving exceptional centers.}
Fix $0<\kappa\le1$, $|a_1|<1/16$ and a dyadic $0<r<1/16$.
Choose $b_1$ so that $u=r$, which is possible since
$|r-a_1|<1/8$. Along $t=(t_1,0)$ the first vertical coordinate
of $X_x(t)$ stays fixed because $\tau(r)=0$. Hence for
$0\le t_1\le r$ the first diagonal entry of $V_x(t)$ is
$\tau(r+t_1)=\min(t_1,r-t_1)$. It vanishes at both endpoints
and equals $r/2$ at the midpoint. An affine function takes the
average of its endpoint values at the midpoint, so the uniform
error is at least $r/4$. In particular, $\alpha(x,r)\ge1/4$.

To exhibit an exceptional intersection at this scale, set
$\delta=\kappa r/4$, $t=(r-\delta,0)$ and $z=(c,e)=X_x(t)$.
Then $X_x(t)=X_z(0)$, $r/2<|c-a|<r$ and
\[
 U(z)-U(x)=\operatorname{diag}(\delta,r/2+\delta),\qquad
 \frac{\smin(U(z)-U(x))}{\|U(z)-U(x)\|}
 =\frac{\kappa}{2+\kappa}<\kappa .
\]
The strict inequalities persist under small changes of $x,t,s$
with $z=F_s^{-1}(X_x(t))$. Since
$a_2$ was arbitrary, the horizontal projection of the exceptional
centers contains the whole slab $|a_1|<1/16$ at every such scale.

In particular, Proposition~\ref{prop:transfer} cannot be applied
with $\pi(a)=a$ uniformly in $J$. Indeed, for each dyadic
$2h_J<r<\min\{\eps,1/16\}$
we can take $i=0$ and $j=J$ in the preceding construction.
Then \eqref{eq:discard} would force $B_r$ to contain the slab.
In any dyadic cube $I$ contained in the slab, each such scale
$r\le\ell_I$ contributes $|I|$ to the packing sum. The number
of these scales tends to infinity with $J$.

\section{The sharp radius for intrinsic disks}\label{sec:outer}

Recall from the proof of Theorem~\ref{thm:real} that, for
$c_*=(2\sqrt{md})^{-1}$ and $c_*\eps\le r\le\eps$,
\[
 A_r^W(|f|)(x)\le\left(\frac{\eps}{r}\right)^m A_\eps^W(|f|)(x)
 \le c_*^{-m}A_\eps^W(|f|)(x).
\]
It suffices, then, to bound the average over the disk of radius
$\eps$. In real codimensions one and two we assume only that the
field is Lipschitz. For codimension one this gives another proof of
Long's sharp radius bound \cite[Corollary 1.2 and Theorem 1.6]{Long}.
In arbitrary codimension we impose the hypotheses of
Theorem~\ref{thm:real} in a single chart.

\begin{theorem}[The largest disk]\label{outer:theorem}
Let $d=1$ or $2$, $m\ge d$, $n=m+d$, and let $x\mapsto W_x$ be a field of
real $m$-planes on $\R^n$ with $L_W=\Lip(P)$ in operator norm. For $0<\eps<\infty$
with $\eps L_W\le1$ one has
\begin{equation}\label{eq:largest-max}
 \left\|\sup_{\eps/2\le r\le \eps} A_r^W(|f|)\right\|_2
           \lesssim_m \|f\|_2 .
\end{equation}
\end{theorem}

\begin{proposition}[The largest disk in one chart]\label{outer:chart}
Let $m\ge d\ge1$ and let $x\mapsto W_x$ be a Lipschitz field
of $m$-planes in $\R^{m+d}$. Suppose that on a Borel set $E$
the planes are graphs in fixed orthogonal coordinates, with
$\|U(x)\|\le1$, and that \eqref{eq:model} holds on $E$ under
the geometric hypotheses of Theorem~\ref{thm:disk}, allowing
$k=0$. Then
\begin{equation}\label{eq:chart-max}
 \|\one_E A_\eps^W(|f|)\|_2\lesssim\|f\|_2
 \qquad\text{whenever }\eps>0\text{ and }\eps L_W\le1 .
\end{equation}
The constant depends only on the dimensions and the geometric
data of the chart.
\end{proposition}

The proof of Theorem~\ref{outer:theorem} occupies the first three
subsections. We prove Proposition~\ref{outer:chart} without using
the spherical estimate, treating $k=0$ in
Subsection~\ref{sec:outer-transverse} and $k\ge1$ in
Subsection~\ref{sec:outer-parameter}.

\subsection*{Reduction to a single disk}
For $\eps/2\le r\le\eps$, the preceding comparison gives
$A_r^W(|f|)\le2^m A_\eps^W(|f|)$. Set
\[
 W^\eps_x=W_{\eps x},\qquad f_\eps(x)=f(\eps x).
\]
Then
\begin{equation}\label{eq:disk-scaling}
 A_\eps^W(|f|)(\eps x)=A_1^{W^\eps}(|f_\eps|)(x),
 \qquad L_{W^\eps}=\eps L_W\le1.
\end{equation}
Since $\|f_\eps\|_2=\eps^{-n/2}\|f\|_2$, we may assume that
$\eps=1$ and $L_W\le1$.

Write $P(x)$ for the orthogonal projection onto $W_x$ and set
$Q(x)=I-P(x)$. Let $\sigma_x$ denote normalized surface measure on
the unit sphere $S(W_x)$ of $W_x$. By polar coordinates,
\[
 A_1^W f(x)=m\int_0^1 t^{m-1}
       \int_{S(W_x)} f(x+tp)\,d\sigma_x(p)\,dt.
\]
For fixed $t$ and $y$, Lemma~\ref{outer:directions} bounds the
number of sets needed to cover the directions $p$ for which
$y=x+tp$ with $p\in S(W_x)$. We use this bound to prove the
weighted spherical inequality in Lemma~\ref{outer:weighted}.

\subsection{Directions through a fixed point}\label{sec:directions}
Fix $0<t<1$ and $y\in\R^n$. If $y=x+tp$ for a unit vector
$p\in W_x$, then $x=y-tp$. Thus the possible directions form the set
\[
 \Gamma_y=\{p\in S^{n-1}:p\in W_{y-tp}\}.
\]
For $p\in\Gamma_y$, set $T_p=W_{y-tp}\cap p^\perp$ and denote
by $\Pi_p$ the orthogonal projection onto $T_p$. Since
$\Pi_p=P(y-tp)-pp^*$ and $\Lip(P)\le1$, we have
\[
 \|\Pi_p-\Pi_q\|\le t|p-q|+\|pp^*-qq^*\|\le3|p-q|.
\]
In particular, if $p,q$ lie in a cap of radius $s$, the projections
of any chord of the cap onto $T_p$ and $T_q$ differ by $O(s^2)$.

\begin{lemma}[Covering the directions]\label{outer:directions}
Set $R=\sqrt{1-t}$. For $p,q\in\Gamma_y$ at sufficiently small
distance $r=|p-q|$,
\begin{equation}\label{outer:sep}
 |\Pi_p(q-p)|\gtrsim Rr+r^2 .
\end{equation}
For every $0<s\le1$, $\Gamma_y$ can be covered by sets of the form
\begin{equation}\label{outer:boxes}
 \{q\in\Gamma_y: |q-p|\le C s,\ |\Pi_p(q-p)|\le C s^2\},
 \qquad p\in\Gamma_y .
\end{equation}
The number needed is $O_m(s^{-(d-1)-2(m-1)})$. When $m=d=2$
we can take $O(s^{-3+\nu})$ for some absolute $0<\nu<1$.
\end{lemma}

\begin{proof}
\emph{Two directions.}
For $p,q\in S^{n-1}$, set $r=|p-q|$ and $\mathcal P_p=P(y-tp)$.
Every unit vector in $W_{y-tq}$ makes an angle at most $tr$
with $W_{y-tp}$. To see this, divide the segment from $y-tq$ to
$y-tp$ into $N$ equal parts, with $N>tr$. Project the vector
successively onto the planes at the division points, normalizing
after each projection. Since $\Lip(P)\le1$, each unit vector is
within $tr/N$ of the next plane. The sum of the angles is at most
$N\arcsin(tr/N)$. Letting $N\to\infty$ gives the bound $tr$.

Now let $p,q\in\Gamma_y$ and let $\phi$ be the angle between
$p$ and $q$. Set
\[
 a=\langle p,q\rangle=\cos\phi=1-r^2/2,\qquad b=\Pi_p q.
\]
Since $\mathcal P_p q=ap+b$, the angle estimate gives, for small $r$,
\[
 |b|^2\ge\cos^2(tr)-\cos^2\phi
       =\sin(\phi+tr)\sin(\phi-tr).
\]
Now $\phi=2\arcsin(r/2)\ge r+r^3/24$, as follows by integrating
$(1-u^2)^{-1/2}\ge1+u^2/2$. Thus
\[
 |b|^2\gtrsim r\big((1-t)r+r^3\big)=R^2r^2+r^4.
\]
This proves \eqref{outer:sep}, since $\Pi_p(q-p)=b$. If $m=1$,
then $T_p=\{0\}$, so each sufficiently small cap contains at
most one point of $\Gamma_y$. This proves the lemma in that case.

For $m\ge2$ we also need
\begin{equation}\label{outer:tilt}
 |\Pi_p q+\Pi_q p|\lesssim r|\Pi_p q|.
\end{equation}
Let $e$ be a unit vector in $T_q$. Since $q+se\in W_{y-tq}$
for every real $s$, we have
\[
 0\le|\mathcal P_p(q+se)|^2-\cos^2(tr)(1+s^2)
 \le |b|^2+2s\langle ap+b,e\rangle+r^2s^2.
\]
In the last inequality we used $a^2\le\cos^2(tr)$ and
$|\mathcal P_p e|^2-\cos^2(tr)\le\sin^2(tr)\le r^2$.
The quadratic on the right is nonnegative for every $s$. Hence
$|\langle ap+b,e\rangle|\le r|b|$. Taking the supremum over $e$
gives
\[
 |a\Pi_q p+\Pi_q b|\le r|b|.
\]
Since $\Pi_p b=b$, we have $|\Pi_q b-b|\le3r|b|$. Thus
$a|\Pi_q p+b|\le(4r+1-a)|b|$, which proves \eqref{outer:tilt}
since $a=1-r^2/2$.

\smallskip\noindent
\emph{Projection along a line.}
Fix a small cap centered at $p_0\in\Gamma_y$. Choose orthogonal
coordinates so that $p_0$ is the last coordinate vector and the
$w$ axes span $T_{p_0}$. Write
\[
 p=\frac{(z,1)}{\sqrt{1+|z|^2}},\qquad
 z=(h,u,w)\in\R\times\R^{d-1}\times\R^{m-1}.
\]
When $d=1$, omit $u$. Let $G$ be the set of coordinates $z$ of
points of $\Gamma_y$ in the cap. For $z,z'\in G$ corresponding
to $p,q$, respectively, write $\Delta h=h'-h$ and similarly for
other differences. From now on, set $r=|z-z'|\approx|p-q|$.

Let $H(h,u,w,v)=w$ and set $L_z=H\Pi_p H^*$. At $p_0$ this
matrix is the identity. Thus $L_z$ and the restriction of $H$
to $T_p$ are uniformly invertible on the cap. Define
\[
 a_z=L_z^{-1}H\Pi_p(1,0,0,0),\qquad
 b_z u=L_z^{-1}H\Pi_p(0,u,0,0).
\]
Both coefficients are Lipschitz in $z$ and vanish at the center.
Since $\Pi_p(z,1)=0$, we have
\[
 H\Pi_p q=C_{z,z'}\ell_z(z'),\qquad
 C_{z,z'}=\frac{L_z}{\sqrt{1+|z'|^2}},\qquad
 \ell_z(z')=\Delta w+a_z\Delta h+b_z\Delta u.
\]
It follows from \eqref{outer:sep} and \eqref{outer:tilt} that
\begin{equation}\label{outer:drift}
 |\ell_z(z')|\gtrsim r^2,\qquad
 |\Delta a\,\Delta h+\Delta b\,\Delta u|\lesssim r|\ell_z(z')|.
\end{equation}
Indeed, $|\Pi_p q|\approx|\ell_z(z')|$, which gives the first
inequality. For the second, apply $H$ to $\Pi_p q+\Pi_q p$ and use
$\|C_{z,z'}-C_{z',z}\|\lesssim r$. This gives
\[
 |C_{z',z}(\ell_z(z')+\ell_{z'}(z))|
 \le |H(\Pi_p q+\Pi_q p)|
     +\|C_{z,z'}-C_{z',z}\|\,|\ell_z(z')|
 \lesssim r|\ell_z(z')|.
\]
The sum in parentheses is $-\Delta a\,\Delta h-\Delta b\,\Delta u$.

Project $z$ along $(1,0,-a_z)$ onto the plane $h=0$. Write
\[
 \pi(z)=(u,v),\qquad v=w+h a_z.
\]
We claim that $|\Delta a|\lesssim|\Delta\pi|$. By the definition
of $\ell_z$, we have $r\lesssim|\Delta h|+|\Delta u|+|\ell_z(z')|$.
Since $|\Delta a|+\|\Delta b\|\lesssim r$, it follows from
\eqref{outer:drift} that
\[
 r|\Delta a|
 \lesssim|\Delta a\,\Delta h|+r\big(|\Delta u|+|\ell_z(z')|\big)
 \lesssim r\big(|\Delta u|+|\ell_z(z')|\big).
\]
For $r>0$, divide by $r$ and use
\[
 \ell_z(z')=\Delta v+b_z\Delta u-h'\Delta a.
\]
For a sufficiently small cap we can absorb the term involving
$|h'||\Delta a|$ on the left. Hence $A(\pi(z))=a_z$ defines a
Lipschitz function on $\pi(G)$. Extend each coordinate of $A$ to
the whole plane with the same Lipschitz bound.

\smallskip\noindent
\emph{Counting the sets in \eqref{outer:boxes}.}
On the projection plane use coordinates centered at $\pi(z)$,
\begin{equation}\label{outer:section}
 \mathsf U_z(\eta,\omega)=\eta-u,\qquad
 \mathsf V_z(\eta,\omega)=\omega-v+b_z(\eta-u)-h(A(\eta,\omega)-a_z).
\end{equation}
Take the cap small enough that $|h|\Lip(A)\le1/4$. The map
$(\eta,\omega)\mapsto(\mathsf U_z,\mathsf V_z)$ is uniformly bi-Lipschitz.
Indeed, given $(U,V)$, set $\eta=u+U$ and solve
\[
 \omega=v+V-b_z U+h\big(A(\eta,\omega)-a_z\big).
\]
The right-hand side is a contraction in $\omega$ with constant
at most $1/4$ and is uniformly Lipschitz in $(U,V)$. Hence the
unique solution is a Lipschitz function of $(U,V)$.

For $(\mathsf U,\mathsf V)=(\mathsf U_z,\mathsf V_z)(\pi(z'))$, we have
\[
 \mathsf U=\Delta u,\qquad
 \mathsf V=\Delta v+b_z\Delta u-h\Delta a=\ell_z(z')+\Delta h\,\Delta a.
\]
Also $|\Delta a|\lesssim|\Delta\pi|\lesssim |\mathsf U|+|\mathsf V|$. Thus
\eqref{outer:drift} gives
\begin{equation}\label{eq:direction-error}
 r^2\lesssim|\ell_z(z')|\le |\mathsf V|+r|\Delta a|
       \lesssim |\mathsf V|+r|\mathsf U|,
 \qquad r\lesssim |\mathsf U|+\sqrt{|\mathsf V|}.
\end{equation}
In particular, $\pi$ is injective on $G$.

Set
\[
 D_s(z)=\{|\mathsf U_z|<s,\ |\mathsf V_z|<s^2\},\qquad
 D_s=\bigcup_{z\in G}D_s(z).
\]
Each $D_s(z)$ has measure comparable to $s^{d-1+2(m-1)}$.
If $\pi(z')\in D_s(z)$ and $0<s\le1$, the preceding estimates give
$r\lesssim s$ and $|\ell_z(z')|\lesssim s^2$.

We also claim that for $0<s\le1$,
\begin{equation}\label{outer:overlap}
 D_s(z)\cap D_s(z')\ne\varnothing
 \ \Longrightarrow\ r\lesssim s,\qquad D_s(z')\subset D_{Cs}(z).
\end{equation}
By \eqref{outer:section},
\[
 \Lip(\mathsf V_z-\mathsf V_{z'})\le\|\Delta b\|+|\Delta h|\Lip(A)\lesssim r.
\]
Let $\zeta$ belong to the intersection. Since $\mathsf U_z-\mathsf U_{z'}$ is
constant, $|\mathsf U_z(\pi(z'))|\le2s$. Also $|\zeta-\pi(z')|\lesssim s$
by the bi-Lipschitz bound. Comparing $\mathsf V_z-\mathsf V_{z'}$ at these two
points, we obtain
\[
 |\mathsf V_z(\pi(z'))|\le |\mathsf V_z(\zeta)|+|\mathsf V_{z'}(\zeta)|+Crs
                 \lesssim s^2+rs.
\]
Hence $r^2\lesssim s^2+rs$, so $r\lesssim s$. For any
$\zeta'\in D_s(z')$ we have $|\zeta'-\zeta|\lesssim s$. Comparing
$\mathsf V_z-\mathsf V_{z'}$ at $\zeta'$ and $\zeta$ gives
$|\mathsf V_z(\zeta')|\lesssim s^2+rs\lesssim s^2$, while
$|\mathsf U_z(\zeta')|\le3s$. This proves \eqref{outer:overlap}.

Choose a maximal disjoint family of sets $D_s(z)$. By
\eqref{outer:overlap}, the corresponding sets $D_{Cs}(z)$ cover
$\pi(G)$. If $\pi(z')\in D_{Cs}(z)$, then
\[
 |p-q|\lesssim s,\qquad
 |\Pi_p(q-p)|\approx|\ell_z(z')|\lesssim s^2.
\]
We therefore obtain a cover as in \eqref{outer:boxes} with at most
$C_m s^{-(d-1)-2(m-1)}|D_s|$ members. Since $D_s$ is contained
in a fixed bounded set, this proves the first bound on the cap.
It remains to show that $|D_s|\lesssim s^\nu$ when $m=d=2$.

\smallskip\noindent
\emph{A missing rectangle when $m=d=2$.}
Both $\mathsf U_z$ and $\mathsf V_z$ are now scalar. Fix $z\in G$, and let
$\zeta_\tau$ be the point with coordinates
\[
 \mathsf U_z(\zeta_\tau)=s,\qquad \mathsf V_z(\zeta_\tau)=\tau,\qquad
 -Ks^2\le\tau\le Ks^2.
\]
We show that some $\zeta_\tau$ lies outside $D_{\epsilon s}$.
Here $K$ is a large absolute constant, $0<s\le s_0(K)$ and
$0<\epsilon<1/2$ will be chosen below.

Suppose that $\zeta_\tau\in D_{\epsilon s}(z')$. Then
$|\Delta u-s|<\epsilon s$, so $r\ge s/2$. Since $\zeta_\tau$
also belongs to $D_{2\sqrt K s}(z)$, \eqref{outer:overlap} gives
$r\lesssim\sqrt K s$ provided $2\sqrt K s_0\le1$. As
$|\zeta_\tau-\pi(z')|\lesssim\epsilon s$, we have
\[
 |\mathsf V_z(\pi(z'))-\tau|
 \le |\mathsf V_{z'}(\zeta_\tau)|
       +\Lip(\mathsf V_z-\mathsf V_{z'})|\zeta_\tau-\pi(z')|
 \lesssim\epsilon^2s^2+r\epsilon s
 \lesssim\sqrt K\epsilon s^2.
\]
Since $|\tau|\le Ks^2$, taking $Ks_0\le1$ gives
\[
 |\Delta a|\lesssim|\Delta u|+|\mathsf V_z(\pi(z'))|
 \lesssim s+Ks^2\lesssim s.
\]
It follows from \eqref{outer:drift} and
$\ell_z(z')=\mathsf V_z(\pi(z'))-\Delta h\,\Delta a$ that
\begin{equation}\label{eq:missing-lower}
 |\ell_z(z')|\gtrsim s^2,\qquad
 |\ell_z(z')-\tau|\lesssim\sqrt K s^2.
\end{equation}

Assign to a covered point $\zeta_\tau$ the sign of $\ell_z(z')$.
Choose $K$ large enough that the endpoints, if covered, have
opposite signs. To see that the sign is well defined, suppose that
$\zeta_\tau$ also belongs to $D_{\epsilon s}(z'')$. By
\eqref{outer:overlap},
\[
 |z'-z''|\lesssim\epsilon s,\qquad
 \pi(z'')\in D_{C\epsilon s}(z'),\qquad
 |\ell_{z'}(z'')|\lesssim\epsilon^2s^2.
\]
Since
\[
 \ell_z(z'')-\ell_z(z')
 =\ell_{z'}(z'')+(a_z-a_{z'})(h''-h')+(b_z-b_{z'})(u''-u'),
\]
we have
\[
 |\ell_z(z'')-\ell_z(z')|
 \lesssim\epsilon^2s^2+|z-z'||z'-z''|
 \lesssim\sqrt K\epsilon s^2.
\]
Choose $\epsilon$ so small that this bound is less than the lower
bound for $|\ell_z(z')|$. The two signs must then agree. For each
sign, the set of $\tau$ covered by rectangles of that sign is
relatively open in $[-Ks^2,Ks^2]$ by continuity of
$\tau\mapsto\zeta_\tau$. These two disjoint nonempty open sets
cannot cover the interval. Hence $\zeta_{\tau_0}\notin D_{\epsilon s}$
for some $\tau_0$.

Consider the rectangle
\[
 |\mathsf U_z-s|<bs,\qquad |\mathsf V_z-\tau_0|<b^2s^2.
\]
For $b>0$ sufficiently small, it is disjoint from $D_{bs}$.
Indeed, set $B=3\sqrt K$ and take $Bs_0\le1$. The rectangle lies
in $D_{Bs}(z)$ for $b<1$. If a point $\zeta$ of the rectangle
belonged to $D_{bs}(z')$, then \eqref{outer:overlap} at scale
$Bs$ would give $r\lesssim_K s$. Since
$|\zeta-\zeta_{\tau_0}|\lesssim bs$, we would have
\[
 |\mathsf U_{z'}(\zeta_{\tau_0})|\le2bs,\quad
 |\mathsf V_{z'}(\zeta_{\tau_0})|
 \le |\mathsf V_{z'}(\zeta)|+|\mathsf V_z(\zeta)-\tau_0|
     +\Lip(\mathsf V_z-\mathsf V_{z'})|\zeta-\zeta_{\tau_0}|
 \le 2b^2s^2+C_Kbs^2.
\]
Choosing $2b<\epsilon$ and $2b^2+C_Kb<\epsilon^2$ would place
$\zeta_{\tau_0}$ in $D_{\epsilon s}(z')$, a contradiction.

The rectangle has area comparable to $b^3s^3$. Thus for each $z$
and $0<s\le s_0$,
\[
 |D_{Bs}(z)\setminus D_{bs}|\gtrsim s^3.
\]
Choose a maximal disjoint family of sets $D_{Bs}(z)$. By
\eqref{outer:overlap}, their enlargements $D_{CBs}(z)$ cover
$D_{Bs}$. Hence the sum of their areas is comparable to $|D_{Bs}|$.
Summing the preceding lower bound over this family gives
\begin{equation}\label{eq:volume-step}
 |D_{bs}|\le(1-\gamma)|D_{Bs}|
\end{equation}
for some absolute $0<\gamma<1$. Set $s_j=Bs_0(b/B)^j$ and choose
$0<\nu<1$ so small that $1-\gamma\le(b/B)^\nu$. Iterating, we obtain
\begin{equation}\label{eq:volume-iterate}
 |D_{s_j}|\le(1-\gamma)^j|D_{Bs_0}|\lesssim s_j^\nu.
\end{equation}
By monotonicity, $|D_s|\lesssim s^\nu$ for $0<s\le1$. This proves
the improved bound on the cap. A bounded number of such caps
suffice to cover $\Gamma_y$.
\end{proof}

\smallskip\noindent
\emph{A consequence on $S^3$.}
When $m=d=2$, Lemma~\ref{outer:directions} gives
\begin{equation}\label{outer:belt}
 \sigma\{q\in S^3:|Q(y-tq)q|\le u\}\lesssim u^{(1+\nu)/3},
 \qquad 0<u<1,
\end{equation}
where $\sigma$ is normalized surface measure on $S^3$.

It suffices to consider small $u$. Set $s=C u^{1/3}$ with $C$
a sufficiently large absolute constant. Fix $q$ in the set on
the left of \eqref{outer:belt}. Its angle with $W_{y-tq}$ is at
most $\arcsin u$. If $p$ lies in the closed spherical cap of
angular radius $s$ about $q$, the angle estimate at the beginning
of the proof of Lemma~\ref{outer:directions} gives
\[
 \angle(q,W_{y-tp})\le\arcsin u+t|p-q|
        \le\arcsin u+2\sin(s/2)\le s.
\]
The last inequality follows from
$2\sin(s/2)=s-s^3/24+O(s^5)$ and $s^3=C^3u$.
Thus $P(y-tp)q\ne0$, and the continuous map
\[
 p\longmapsto\frac{P(y-tp)q}{|P(y-tp)q|}
\]
sends the closed cap into itself. Since the cap is homeomorphic
to a closed ball, Brouwer's fixed point theorem gives a fixed
point $p$. Then $p\in\Gamma_y$ and $\Pi_p q=0$, since $P(y-tp)q$
is a multiple of $p$.

Choose a set in \eqref{outer:boxes} containing $p$, with center
$p_0$. Then $|q-p_0|\le|q-p|+|p-p_0|\lesssim s$ and
\[
 |\Pi_{p_0}(q-p_0)|
 \le\|\Pi_{p_0}-\Pi_p\|\,|q-p|+|\Pi_{p_0}(p-p_0)|
 \lesssim s^2,
\]
since $\Pi_p(q-p)=0$. To estimate the measure of this region,
take $p_0=e_4$ and $T_{p_0}=\R e_1$. Write
$q=(v,\sqrt{1-|v|^2})$ with $v\in\R^3$. Then
$|v_1|\lesssim s^2$ and $|v_2|,|v_3|\lesssim s$. The surface
measure has bounded density with respect to $dv$ here, so the
region has measure $O(s^4)$. Summing over the $O(s^{-3+\nu})$
sets in the cover gives $O(s^{1+\nu})$, as required in
\eqref{outer:belt}.

\subsection{A weighted spherical inequality}
For $p\in S(W_x)$, define
\begin{equation}\label{outer:direction-map}
 L_{x,p}u=(\partial_u P)(x)p,\qquad u\in W_x^\perp,
\end{equation}
where $\partial_u P$ denotes the directional derivative introduced
in \emph{Notation and conventions} on page~\pageref{notation:derivative}.
We set $(\partial_u P)(x)=0$ if $P$ is not differentiable at $x$.

Differentiating $P^2=P$ gives
\[
 P(x)(\partial_u P)(x)P(x)=0.
\]
Since $P(x)p=p$, it follows that $L_{x,p}$ maps $W_x^\perp$ into itself.
For $0<t<1$, set
\begin{equation}\label{outer:sphere-jacobian}
 J_t(x,p)=\det_{W_x^\perp}(I+tL_{x,p}).
\end{equation}
Since $\|L_{x,p}\|\le L_W\le1$, the determinant is nonzero for
$0\le t<1$. It is positive throughout this interval by continuity,
since it equals $1$ at $t=0$.

\begin{lemma}[Weighted spherical averages]\label{outer:weighted}
For $0<t<1$ and every nonnegative Borel function $f$,
\begin{equation}\label{outer:push}
 \int_{\R^n}\int_{S(W_x)} f(x+tp)J_t(x,p)\,d\sigma_x(p)\,dx
 \lesssim_m (1-t)^{-\beta}\int_{\R^n}f(y)\,dy ,
\end{equation}
where $\beta=0$ for $d=1$, $\beta=1/2$ for $d=2$, $m\ge3$, and
$\beta=(1-\nu)/2<1/2$ for $m=d=2$.
\end{lemma}

\begin{proof}
Set $R=\sqrt{1-t}$. We change variables from $(x,p)$ to
\[
 (y,P_Fp),\qquad y=x+tp,
\]
where $F$ is a fixed $(m-1)$-plane close to $T=W_x\cap p^\perp$.
To choose $F$, divide $\R^n\times\R^n$ into half-open grid cubes
of diameter $cR$, with $c>0$ small. In each cube $C$ meeting
$\{(x,p):p\in S(W_x)\}$, choose one such pair $(x_0,p_0)$ and set
$F=F_C=W_{x_0}\cap p_0^\perp$. For every such pair $(x,p)$ in $C$,
\[
 \|P_F-P_T\|\le \|P(x_0)-P(x)\|+\|p_0p_0^*-pp^*\|
 \le 3cR.
\]
The change of variables is one-to-one on this part of $C$.
Indeed, if two pairs have the same image, their directions $p,q$
belong to $\Gamma_y$ and $P_F(q-p)=0$. Since $P_T=\Pi_p$,
\begin{equation}\label{eq:chart-projection}
 |\Pi_p(q-p)|\le 3cR|q-p|.
\end{equation}
For $c$ sufficiently small, \eqref{outer:sep} gives $q=p$.
The two centers then coincide, since both equal $y-tp$.

\smallskip\noindent
\emph{The Jacobian.}
Project an orthonormal basis of $W_{x_0}$ onto $W_x$ and apply
Gram--Schmidt. Since $\|P(x)-P(x_0)\|\le cR$, this gives a
Lipschitz orthonormal frame near the centers in $C$. Write
$p=E(x)\omega$, where $E(x):\R^m\to W_x$ is the corresponding
isometry and $\omega\in S^{m-1}$.

At a point of differentiability, set $Bu=(\partial_u P)(x)p$ for $u\in\R^n$.
Differentiating $P(x)p=p$ and $|p|^2=1$ gives
\[
 dp=B\,dx+w,\qquad w=P_Tdp\in T.
\]
For fixed $dx$, the map $d\omega\mapsto w$ is a translation of
the isometry $E(x):\omega^\perp\to T$, so it preserves volume.
We compute the Jacobian in two steps,
\[
 (dx,w)\longmapsto(dy,w)\longmapsto(dy,P_Fdp).
\]
Since $dy=(I+tB)\,dx+tw$, the first Jacobian is $\det(I+tB)$.
The range of $B$ lies in $W_x^\perp$, and its restriction to
$W_x^\perp$ is $L_{x,p}$ by \eqref{outer:direction-map}. Thus
$\det(I+tB)=J_t(x,p)$ by \eqref{outer:sphere-jacobian}.

For the second Jacobian, we need only vary $w$ with $dy=0$.
Then $dx=-t\,dp$. Since $B\,dx$ and $w$ are orthogonal,
\[
 |dp|^2=|B\,dx|^2+|w|^2\le t^2|dp|^2+|w|^2.
\]
It follows that $R|dp|\le |w|$, and hence
\[
 |P_Fdp-w|=|(P_F-P_T)dp|\le 3cR|dp|\le 3c|w|.
\]
The singular values of $w\mapsto P_Fdp$ therefore lie in
$[1-3c,1+3c]$. Including the dimensional factor from the normalization
of surface measure, we obtain an absolute Jacobian comparable to
$J_t(x,p)$.

\smallskip\noindent
\emph{The images at fixed $y$.}
For each cube $C$, set
\[
 E_C(y)=\{P_{F_C}p:p\in\Gamma_y,\ (y-tp,p)\in C\}.
\]
The pairs $(x,p)$ with $p\in S(W_x)$ form a closed set. Its
intersection with $C$ is $\sigma$-compact, so its image under the
change of variables is Borel. Applying the area formula on each
cube and then Fubini's theorem, we bound the left side of
\eqref{outer:push} by a dimensional constant times
\[
 \int_{\R^n} f(y)\sum_C |E_C(y)|_{m-1}\,dy,
\]
where $|\cdot|_{m-1}$ denotes volume in $F_C$, with counting
measure when $m=1$.

Cover $\Gamma_y$ by the sets in \eqref{outer:boxes} with $s=R$.
Fix one such set with center $p$. As $q$ ranges over this set,
the pairs $(y-tq,q)$ have diameter $O(R)$ and hence meet only
$O_m(1)$ cubes. If $(y-tq,q)\in C$, then
\[
 \|P_{F_C}-\Pi_p\|
 \le \|P_{F_C}-\Pi_q\|+\|\Pi_q-\Pi_p\|
 \le 3cR+3|q-p|\lesssim R.
\]
Consequently,
\[
 |P_{F_C}(q-p)|
 \le |\Pi_p(q-p)|+\|P_{F_C}-\Pi_p\|\,|q-p|\lesssim R^2.
\]
In each of these cubes the projected points lie in a ball of
radius $O(R^2)$ about $P_{F_C}p$. Thus each covering set contributes
at most $C_m R^{2(m-1)}$ to the sum. By Lemma~\ref{outer:directions},
\begin{equation}\label{eq:image-sum}
 \sum_C |E_C(y)|_{m-1}
 \lesssim_m R^{2(m-1)}R^{-(d-1)-2(m-1)}=R^{1-d},
\end{equation}
with an additional factor $R^\nu$ when $m=d=2$.
In all cases the bound is $O_m(R^{-2\beta})$. Since
$R^{-2\beta}=(1-t)^{-\beta}$, this proves \eqref{outer:push}.
\end{proof}

\subsection{From spheres to disks}

\begin{proof}[Proof of Theorem~\ref{outer:theorem}]
Take $\gamma=1/4$ if $d=1$ or if $d=2$ and $m\ge3$. When $m=d=2$,
take $\gamma=1/2+\nu/4$. In each case,
\[
 \max\{0,d-(m+1)/2\}<\gamma<1-\beta.
\]
For $e\in W_x^\perp$ define $\widetilde D_e:W_x\to W_x^\perp$ by
$\widetilde D_e v=(\partial_e P)(x)v$. The family depends linearly on $e$ and
$\|\widetilde D_e\|\le |e|$. By the general estimate following
\eqref{eq:jac-moment}, the lower bound on $\gamma$ gives
\begin{equation}\label{outer:recip}
 \int_{W_x\cap B(0,1)}\frac{(1-|v|)^\gamma}
 {\det_{W_x^\perp}(I+[e\mapsto \widetilde D_e v])}\,dv\lesssim_m 1 .
\end{equation}
At $v=tp$ the denominator equals $J_t(x,p)$. Thus in polar
coordinates on $W_x$, \eqref{outer:recip} becomes
\[
 \int_0^1 t^{m-1}\int_{S(W_x)}
 \frac{(1-t)^\gamma}{J_t(x,p)}\,d\sigma_x(p)\,dt\lesssim_m 1.
\]
Since $\sigma_x$ is normalized, we also have
\[
 A_1^W(|f|)(x)=m\int_0^1 t^{m-1}\int_{S(W_x)}
 |f(x+tp)|\,d\sigma_x(p)\,dt.
\]
Applying Cauchy--Schwarz with weight $J_t(x,p)/(1-t)^\gamma$
and using the preceding bound for its reciprocal, we obtain
\begin{equation}\label{eq:disk-point}
 (A_1^W(|f|)(x))^2
 \lesssim_m\int_0^1\frac{t^{m-1}}{(1-t)^\gamma}
 \int_{S(W_x)}|f(x+tp)|^2 J_t(x,p)\,d\sigma_x(p)\,dt .
\end{equation}
Integrating in $x$ and applying \eqref{outer:push} to $|f|^2$ gives
\begin{equation}\label{eq:disk-square}
 \|A_1^W(|f|)\|_2^2
 \lesssim_m \|f\|_2^2\int_0^1 \frac{t^{m-1}}{(1-t)^{\gamma+\beta}}\,dt
 \lesssim_m \|f\|_2^2,
\end{equation}
since $\gamma+\beta<1$. For $1/2\le r\le1$ we have
$A_r^W(|f|)\le 2^m A_1^W(|f|)$. Taking the supremum over these
radii and undoing the dilation proves the theorem.
\end{proof}

\subsection{The largest disk under a transversality assumption}
\label{sec:outer-transverse}

Let $m\ge d\ge1$ and let $W_x$ be a Lipschitz field of $m$-planes
in $\R^{m+d}$. Write $P_x=P(x)$ and $Q_x=I-P_x$. We regard the
restriction $Q_x|_{W_z}$ as a linear map from $W_z$ to $W_x^\perp$. Set
\begin{equation}\label{outer:plane-distances}
 \delta(x,z)=\|P_x-P_z\|,\qquad
 \eta(x,z)=\smin(Q_x|_{W_z}).
\end{equation}
Since the adjoint of $Q_x|_{W_z}$ is $P_z|_{W_x^\perp}$,
Definition~\ref{def:transversality} gives
\begin{equation}\label{outer:eta-min}
 \eta(x,z)=\min_{\substack{u\in W_x^\perp\\|u|=1}}|P_zu|.
\end{equation}

The singular values of $Q_x|_{W_z}$ are unchanged if we interchange
$x$ and $z$. Indeed, set
\[
 B=Q_x|_{W_z^\perp},
\]
which we regard as a linear map from $W_z^\perp$ to $W_x^\perp$.
Its adjoint is $B^*=Q_z|_{W_x^\perp}$. Since $P_z+Q_z=I$ and $Q_x$
acts as the identity on $W_x^\perp$, we have
\begin{equation}\label{outer:normal-product}
 Q_xP_zQ_x=Q_x-Q_xQ_zQ_x=I-BB^*
 \qquad\text{on }W_x^\perp.
\end{equation}
The eigenvalues of this operator are the squares of the singular
values of $Q_x|_{W_z}$. Interchanging $x$ and $z$ gives $I-B^*B$
on $W_z^\perp$. The operators $BB^*$ and $B^*B$ have the same
nonzero eigenvalues with multiplicity. Since both spaces have
dimension $d$, zero also has the same multiplicity for both operators.

Moreover, expanding both sides and using $P_x^2=P_x$ and $P_z^2=P_z$,
we obtain
\[
 (P_x-P_z)^2=P_x+P_z-P_xP_z-P_zP_x=P_xQ_zP_x+Q_xP_zQ_x.
\]
The two terms on the right act on the orthogonal subspaces $W_x$
and $W_x^\perp$, respectively. Since $P_x-P_z$ is self-adjoint and
$\|A^*A\|=\|AA^*\|=\|A\|^2$, we have
\[
 \delta(x,z)^2=\max\{\|Q_zP_x\|^2,\|Q_xP_z\|^2\}.
\]
These are the squared norms of $Q_z|_{W_x}$ and $Q_x|_{W_z}$,
which have the same singular values by the preceding paragraph. Hence
\[
 \delta(x,z)=\|Q_xP_z\|.
\]
Thus $\delta(x,z)$ and $\eta(x,z)$ are the largest and smallest
singular values of $Q_x|_{W_z}$, respectively.

\begin{proposition}[The largest disk for transverse plane fields]\label{outer:transverse}
Let $E\subset\R^{m+d}$ be Borel. Suppose that for some $\kappa>0$
\begin{equation}\label{outer:pair}
 \eta(x,z)\ge\kappa\delta(x,z)\qquad (x,z\in E).
\end{equation}
Then $\|\one_E A_\eps^W(|f|)\|_2\lesssim_{m,d,\kappa}\|f\|_2$
whenever $0<\eps<\infty$ and $\eps L_W\le1$.
\end{proposition}

Suppose that $W_x$ and $W_z$ are the graphs of $U_x$ and $U_z$ in
the same coordinates. Set
\begin{equation}\label{outer:graph-bases}
 E_x=\begin{pmatrix}I\\ U_x\end{pmatrix}(I+U_x^*U_x)^{-1/2},
 \qquad
 F_z=\begin{pmatrix}-U_z^*\\ I\end{pmatrix}(I+U_zU_z^*)^{-1/2}.
\end{equation}
The columns of the first factors span $W_x$ and $W_z^\perp$,
respectively. Since the second factors are invertible, multiplication
by them does not change the column spaces. Moreover, direct
computation gives
\[
 E_x^*E_x=I_m,\qquad F_z^*F_z=I_d.
\]
Thus the columns of $E_x$ and $F_z$ form orthonormal bases of $W_x$
and $W_z^\perp$, respectively.

Since $Q_z=F_zF_z^*$, for every $u\in\R^m$ we have
\[
 Q_z(E_xu)=F_z(F_z^*E_x)u.
\]
Thus, with respect to these orthonormal bases, the matrix of
$Q_z|_{W_x}$ is
\begin{equation}\label{outer:frame-matrix}
 F_z^*E_x=(I+U_zU_z^*)^{-1/2}(U_x-U_z)(I+U_x^*U_x)^{-1/2}.
\end{equation}
In particular, its largest and smallest singular values are
$\delta(x,z)$ and $\eta(x,z)$, respectively.

Suppose that $\|U_x\|,\|U_z\|\le1$. Since the eigenvalues of
$U_zU_z^*$ and $U_x^*U_x$ lie in $[0,1]$, the eigenvalues of both
factors multiplying $U_x-U_z$ in \eqref{outer:frame-matrix} lie
in $[1/\sqrt2,1]$. For either factor $A$, we have
\[
 \frac{1}{\sqrt2}|v|\le |Av|\le |v|.
\]
By the min--max characterization of singular values, multiplication
on the left by $A$ decreases each singular value by at most a factor
of $\sqrt2$. The same holds for multiplication on the right by
passing to the adjoint. Hence
\begin{equation}\label{outer:frames}
 \delta(x,z)\le\|U_x-U_z\|\le2\delta(x,z),\qquad
 \eta(x,z)\le\smin(U_x-U_z)\le2\eta(x,z).
\end{equation}

\smallskip\noindent
\emph{Reduction to shells.}
By dilation we may assume that $\eps=1$ and $L_W\le1$.
The Grassmannian is compact, so finitely many charts suffice to
write the planes as graphs of linear maps of norm at most one.
Fix a chart and restrict attention to $x\in E$ with $W_x$ in
this chart. Let $H$ denote the orthogonal projection onto the
horizontal coordinate space $\R^m$.

It also suffices to consider centers in a single unit cube $Q$.
For $x\in Q$, the average $A_1^W f(x)$ depends only on $f$ in the
$1$-neighborhood of $Q$. These neighborhoods have bounded overlap
as $Q$ ranges over the unit grid, so we can sum the squared
estimates over $Q$.

For each dyadic $0<h\le1/8$, set
\begin{equation}\label{outer:shell-set}
 I_h=[1-2h,1-h],\qquad S_x=\{x+v:v\in W_x,\ |v|\in I_h\},
\end{equation}
and define
\begin{equation}\label{outer:shell-operator}
 T_h f(x)=\int_{S_x} f\,d\HH^m.
\end{equation}
The intervals $I_h$ cover $[3/4,1)$ with disjoint interiors.
We shall estimate $T_h$ for each $h$ and sum the resulting bounds.
The region $|v|\le3/4$ will be treated separately.

\smallskip\noindent
\emph{A local estimate for a shell.}
Let $E$ be a Borel set of centers in the chosen coordinate chart
and unit cube. For $\sqrt h\le\rho\le1$, set
\begin{equation}\label{outer:horizontal-volume}
 \Lambda_\rho(E)=\big|\{a\in\R^m:\dist(a,HE)\le\rho\}\big|_m.
\end{equation}
Thus $\Lambda_\rho(E)$ is the $m$-dimensional Lebesgue measure
of the $\rho$-neighborhood of the horizontal projection of $E$.

We shall prove a slightly more general estimate, which will also
be used in Subsection~\ref{sec:outer-parameter}. In fact, we need
the transversality condition
\[
 \eta(x,z)\ge\kappa\delta(x,z)
\]
only for the following two classes of pairs, where $K\ge1$ is fixed.
\begin{enumerate}
\item For almost every $x\in E$, the inequality holds for all
$z\in E$ sufficiently close to $x$.
\item The inequality holds for all $x,z\in E$ such that $\delta(x,z)\ge K\rho$.
\end{enumerate}
Under these two assumptions, we claim that
\begin{equation}\label{outer:local-shell}
 \|\one_E T_h\|_{2\to2}^2\lesssim_{\kappa,K}
 \left(\frac{\rho}{\sqrt h}\right)^{md}h^\alpha
 \min\{h,\Lambda_\rho(E)\}+\frac{h}{\rho^2}\Lambda_\rho(E).
\end{equation}
We may always take $\alpha=0$. We may take $\alpha=1/2$ if $m>d$,
or if for almost every $x\in E$ there exists a vertical unit vector
$\xi_0\in\{0\}\times\R^d$ such that
\[
 (\partial_{\xi_0}P)(x)=0.
\]

In \eqref{outer:local-shell} the first term bounds the contribution
of pairs of slopes in neighboring cubes and the second that of
all other pairs. We retain the factor involving $\Lambda_\rho(E)$
in each term to sum over the parameter cubes in
Subsection~\ref{sec:outer-parameter}.

\begin{proof}[Proof of \eqref{outer:local-shell}]
\emph{One small chart.}
Let $F\subset E$ be a Borel set such that
$\|P_x-P_*\|\le\sqrt h/16$ on $F$, where $P_*$ is a fixed
orthogonal projection of rank $m$. Set
\[
 W_*=\operatorname{ran}P_*,\qquad N_*=\ker P_*.
\]
For $v\in W_x$ we have $|(I-P_*)v|\le(\sqrt h/16)|v|$.
Thus $P_*|_{W_x}$ is invertible onto $W_*$, and $W_x$ is the graph
over $W_*$ of
\[
 B_x=(I-P_*)(P_*|_{W_x})^{-1},\qquad \|B_x\|\le\sqrt h/8.
\]
Since $\|B_x\|,\|B_z\|\le\sqrt h/8$, the eigenvalues of the two
factors multiplying $B_x-B_z$ in \eqref{outer:frame-matrix} lie in
$\big[(1+h/64)^{-1/2},1\big]$. Applying the same
singular value comparison as in \eqref{outer:frames}, we obtain
\begin{equation}\label{eq:graph-lip}
 \|B_x-B_z\|\le(1+h/64)\delta(x,z)
 \le(1+h/64)|x-z|,\qquad x,z\in F.
\end{equation}

The slope is a smooth function of the projection in this chart.
Fix a density point $x$ of $F$ where $P$ is differentiable and the
first transversality assumption holds. For $\xi\in\R^{m+d}$, set
$D_\xi=\partial_\xi B_x$. Taking $z=x+r\xi+o(r)$ in $F$ and
letting $r\to0$, we obtain
\begin{equation}\label{eq:chart-slope-derivative}
 \|D_\xi\|\le(1+h/64)|\xi|,\qquad
 \smin(D_\xi)\gtrsim_\kappa\|D_\xi\|.
\end{equation}
Indeed, for $z$ sufficiently close to $x$,
\[
 \smin(B_x-B_z)\ge\eta(x,z)\ge\kappa\delta(x,z)
 \ge\frac{\kappa}{1+h/64}\|B_x-B_z\|.
\]

Writing $v=t+B_xt$ with $t\in W_*$, we have
$|t|^2\le |v|^2\le(1+h/64)|t|^2$. Hence $|v|\in I_h$ implies
\[
 t\in R_h=\{t\in W_*:1-3h\le|t|\le1-h\}.
\]
For fixed $t\in R_h$, set $\Phi_t(x)=x+t+B_xt$. Since
$(1+h/64)|t|\le1-h/2$, we have
\[
 |\Phi_t(x)-\Phi_t(z)|
 \ge |x-z|-\|B_x-B_z\|\,|t|
 \ge(h/2)|x-z|.
\]
In particular, $\Phi_t$ is injective on $F$. Its derivative is
block triangular in $W_*\oplus N_*$, with the identity on the
first diagonal block. Define the linear map $L_{x,t}$ on $N_*$ by
\[
 L_{x,t}e=D_e t,\qquad e\in N_*.
\]
The second diagonal block is $I+L_{x,t}$. Thus the Jacobian of
$\Phi_t$ is
\[
 J_x(t)=\det_{N_*}(I+L_{x,t})>0,
\]
where positivity follows from $\|L_{x,t}\|\le(1+h/64)|t|<1$.

We first prove that, for almost every $x\in F$,
\begin{equation}\label{outer:shell-inverse}
 \int_{R_h}J_x(t)^{-1}\,dt\lesssim_\kappa h^\alpha
\end{equation}
with the choices of $\alpha$ in \eqref{outer:local-shell}.
By \eqref{eq:polar},
\[
 J_x(t)^{-1}=\int_{S(N_*)}|e+D_e t|^{-d}\,d\sigma(e),
\]
where $\sigma$ denotes normalized surface measure.

Fix $e\in S(N_*)$ and set $L_e=\|D_e\|$. If $L_e=0$, the integral
in $t$ is $|R_h|\lesssim h$. Otherwise $D_e$ has rank $d$.
Let $H_e=(\ker D_e)^\perp$ in $W_*$, and denote by $P_{H_e}$
the orthogonal projection onto $H_e$. Let $w\in H_e$ be the
unique solution of $D_e w=-e$. In particular, $L_e|w|\ge1$.

Write $t=u+r\omega$ with $u\in\ker D_e$, $r\ge0$ and
$\omega\in S(H_e)$. Then $P_{H_e}t=r\omega$, so $r=|P_{H_e}t|$.
Since $\smin(D_e)\gtrsim_\kappa L_e$, we have
\[
 |e+D_e t|=|D_e(r\omega-w)|
 \gtrsim_\kappa L_e|r\omega-w|
 =L_e|w|\left|\omega-\frac{rw}{|w|^2}\right|
 \ge\left|\omega-\frac{rw}{|w|^2}\right|.
\]
Here $r/|w|\le L_e r\le(1+h/64)(1-h)<1$.
Recall that the Poisson kernel of the unit ball has integral one,
that is,
\[
 \int_{S^{d-1}}\frac{d\sigma(\omega)}{|\omega-a|^d}
 =\frac1{1-|a|^2},\qquad |a|<1.
\]
For $d=1$ this follows by averaging over the two points of $S^0$.
Consequently,
\[
 \int_{S(H_e)}\frac{d\sigma(\omega)}{|e+rD_e\omega|^d}
 \lesssim_\kappa\frac1{1-r^2/|w|^2}
 \le\frac1{1-L_e^2r^2}.
\]
Since membership in $R_h$ depends only on $|u|$ and $r$, we obtain
\[
 \int_{R_h}\frac{dt}{|e+D_e t|^d}
 \lesssim_\kappa\int_{R_h}\frac{dt}{1-L_e^2|P_{H_e}t|^2}.
\]
The denominator is bounded below by
$1-(1+h/64)^2(1-h)^2\gtrsim h$. Since $|R_h|\lesssim h$,
averaging in $e$ gives \eqref{outer:shell-inverse} with $\alpha=0$.

For the two cases in which $\alpha=1/2$, we use the elementary
estimate
\[
 \int_{S^{j-1}}\frac{d\sigma(\omega)}
 {h+|\langle \omega,q\rangle|^2}\lesssim_j h^{-1/2},
 \qquad |q|\ge1/2.
\]
Indeed, after a rotation the density of the first coordinate is
bounded on $[-1/2,1/2]$ when $j\ge2$, and
$\int_\R(h+s^2)^{-1}\,ds=\pi/\sqrt h$. For $j=1$ the integral is
bounded by an absolute constant.

If $m>d$, choose a unit vector $q\in\ker D_e$. Since $q$ is
perpendicular to $H_e$, we have
\[
 |P_{H_e}t|^2\le |t|^2-|\langle t,q\rangle|^2.
\]
It follows that
\[
 1-L_e^2|P_{H_e}t|^2
 \ge 1-(1+h/64)^2\big(|t|^2-|\langle t,q\rangle|^2\big)
 \gtrsim h+|\langle t,q\rangle|^2.
\]
Since $|t|\ge5/8$ on $R_h$, integrating first in the direction of
$t$ and then over the radial interval of length $2h$ gives
$O_\kappa(\sqrt h)$, uniformly in $e$.

Finally, suppose that $(\partial_{\xi_0}P)(x)=0$ for a vertical
unit vector $\xi_0$. Then $D_{\xi_0}=0$. Since the original slopes
have norm at most one,
\[
 |P_{N_*}\xi_0|\ge |Q_x\xi_0|-\|P_x-P_*\|
 \ge1/\sqrt2-\sqrt h/16>1/2.
\]
By linearity, $D_e=D_{e-\langle e,\xi_0\rangle\xi_0}$, so that
\[
 L_e\le(1+h/64)\sqrt{1-|\langle e,\xi_0\rangle|^2}.
\]
It follows that
\begin{equation}\label{eq:shell-gap}
 1-L_e^2|P_{H_e}t|^2\gtrsim h+|\langle e,\xi_0\rangle|^2.
\end{equation}
This time we apply the spherical estimate in $e$, with
$q=P_{N_*}\xi_0$, and use $|R_h|\lesssim h$. This proves
\eqref{outer:shell-inverse} with $\alpha=1/2$ in both cases.

\smallskip\noindent
\emph{The estimate on $F$.}
The area factor for the graph of $B_x$ is bounded uniformly in $x$.
Thus, by Cauchy--Schwarz and \eqref{outer:shell-inverse},
\[
 |T_h f(x)|^2
 \lesssim\left(\int_{R_h}\frac{dt}{J_x(t)}\right)
           \int_{R_h}|f(\Phi_t(x))|^2J_x(t)\,dt
 \lesssim_\kappa h^\alpha\int_{R_h}|f(\Phi_t(x))|^2J_x(t)\,dt .
\]
Integrating over $F$ and changing variables $y=\Phi_t(x)$, we obtain
\begin{equation}\label{outer:smallchart}
 \|\one_F T_h f\|_2^2
 \lesssim_\kappa h^\alpha\int_{R_h}\int_{\Phi_t(F)} |f(y)|^2\,dy\,dt
 \lesssim_\kappa h^\alpha\min\{h,\Lambda_\rho(E)\}\|f\|_2^2.
\end{equation}
To see the last inequality, fix $y$ and set
\[
 R_h(y)=\{t\in R_h:y\in\Phi_t(F)\}.
\]
The set of pairs $(y,t)$ with $t\in R_h(y)$ is Borel, since it is
the image of $F\times R_h$ under the injective Borel map
$(x,t)\mapsto(\Phi_t(x),t)$. Clearly $|R_h(y)|_m\lesssim h$.
Also, if $y=\Phi_t(x)$ for some $x\in F$, then
\[
 Hy-Ht=Hx+HB_xt,\qquad |HB_xt|\le\sqrt h/8\le\rho.
\]
The restriction of $H$ to $W_*$ is uniformly invertible. Indeed,
for $t\in W_*$ and any $x\in F$,
\[
 |Ht|\ge |H(t+B_xt)|-|HB_xt|
 \ge \frac{|t+B_xt|}{\sqrt2}-\frac{\sqrt h}{8}|t|
 \ge\frac12|t|.
\]
Changing variables from $t$ to $Hy-Ht$ therefore gives
$|R_h(y)|_m\lesssim\Lambda_\rho(E)$. This proves
\eqref{outer:smallchart}. Since finitely many such charts cover
$E$ for each fixed $h$, the operator $T=\one_E T_h$ is bounded on
$L^2$ for fixed $h$.

\smallskip\noindent
\emph{Pairs separated in angle.}
Let $\mu_x$ be the restriction of $\HH^m$ to $S_x$ and let
$\varphi_\zeta$ be a nonnegative even approximate identity of
mass one supported in $B(0,\zeta)$. Set
\[
 K_\zeta(x,z)=\iint\varphi_\zeta(y-y')\,d\mu_x(y)\,d\mu_z(y').
\]
For nonnegative $g_1,g_2\in L^2(E)$, we have
\[
 \iint_{E\times E} K_\zeta(x,z)g_1(x)g_2(z)\,dx\,dz
 =\langle\varphi_\zeta*T^*g_1,T^*g_2\rangle
 \longrightarrow\langle T^*g_1,T^*g_2\rangle
 \qquad\text{as }\zeta\downarrow0.
\]
Indeed, testing against continuous functions of compact support
shows that the measure $\int_E g_i(x)\mu_x\,dx$ has density
$T^*g_i\in L^2$.

For each $x\in E$ and $0<\zeta\le\rho\le\theta\le1$, we claim that
\begin{equation}\label{outer:row}
 \int_{\{z\in E:\ \eta(x,z)\ge\kappa\theta,\ \delta(x,z)\le2\theta\}}
 K_\zeta(x,z)\,dz\lesssim_\kappa \frac{h}{\rho\theta}\Lambda_\rho(E).
\end{equation}
Write $N=W_x^\perp$ and $z=x+v+b$, where $v\in W_x$ and $b\in N$.
Extending the integral over $S_x$ to the whole plane $x+W_x$ gives
\[
 K_\zeta(x,z)\le
 \int_{W_z}\one_{I_h}(|t|)\,\psi(b+Q_xt)\,dt,\qquad
 \psi(\beta)=\int_{W_x}\varphi_\zeta(w+\beta)\,dw .
\]
Here $\psi$ is supported in $|\beta|\le\zeta$ and
$\int_N\psi(\beta)\,d\beta=1$. Since $\|Q_x|_{W_z}\|=\delta(x,z)$,
the integrand vanishes for $|b|>3\theta$ when $\delta(x,z)\le2\theta$.

\smallskip\noindent
\emph{Proof of \eqref{outer:row}.}
Let $Z$ denote the set of $z$ in \eqref{outer:row} for which
$|b|\le3\theta$. For $z\in Z$ set
\[
 A=Q_x|_{W_z},\qquad A^*=P_z|_N,\qquad
 G=AA^*=Q_xP_zQ_x|_N .
\]
The map $A$ is onto $N$, since $\smin(A)\ge\kappa\theta$.
For fixed $\beta\in N$ set
\[
 X=G^{-1}(b-\beta),\qquad
 F=\langle b-\beta,X\rangle=|P_zX|^2.
\]
The vector $-P_zX$ solves $At=\beta-b$ and is perpendicular to
$\ker A=W_z\cap W_x$. Thus every solution has the form
\[
 t=-P_zX+u,\qquad u\in W_z\cap W_x,\qquad |t|^2=F+|u|^2.
\]
The Jacobian of $A$ on $(\ker A)^\perp$ in $W_z$ is
$\sqrt{\det G}\ge(\kappa\theta)^d$. Changing variables to
$\beta=b+At$ in these $d$ directions, we obtain
\[
 K_\zeta(x,z)\lesssim_\kappa\theta^{-d}\int_N\psi(\beta)
 \int_{\R^{m-d}}\one_{J_h}(F+|u|^2)\,du\,d\beta,
 \qquad J_h=[(1-2h)^2,(1-h)^2].
\]
Since only $|u|$ occurs in the inner integral, we can use the same
$\R^{m-d}$ for all $z$. When $m=d$ the inner integral means
evaluation at $u=0$.

Fix $\beta$ in the support of $\psi$. Write $X=X(z)$, $F=F(z)$ and set
\[
 R(z,u)=F(z)+|u|^2,\qquad
 D=\{(z,u):z\in Z,\ R(z,u)\in J_h\}.
\]
We estimate $|D|$ by constructing disjoint images of $D$ with
measures comparable to $|D|$.

We may assume $0<\kappa\le1$. Let $Z^*$ be the closed
$\kappa\rho/2$-neighborhood of $Z$. Both $\delta(x,z)$ and
$\eta(x,z)=\min_{e\in N,\,|e|=1}|P_ze|$ are $1$-Lipschitz in $z$.
Hence on $Z^*$,
\[
 \eta(x,z)\ge\kappa\theta/2,\qquad
 \delta(x,z)\le3\theta,\qquad |b|\le4\theta,\qquad
 \dist(Hz,HE)\le\rho.
\]
In particular, $G$ is invertible there. For fixed $b$, the map
$v\mapsto Hz=Hx+Hv+Hb$ on $W_x$ has Jacobian bounded below,
since $W_x$ is the graph of $U_x$ and $\|U_x\|\le1$. Integrating
first in $v$ and then in $b$, we obtain
\begin{equation}\label{eq:shell-z}
 |Z^*|\lesssim\theta^d\Lambda_\rho(E).
\end{equation}

On $Z^*$ we have
\begin{equation}\label{eq:shell-x}
 |X|\lesssim_\kappa\theta^{-1},\qquad
 \Lip(X|_{Z^*})\lesssim_\kappa\theta^{-2}.
\end{equation}
Indeed, $\|G^{-1}\|\lesssim_\kappa\theta^{-2}$ and
$|b-\beta|\le5\theta$, which gives the first bound. Since
$G=(P_z|_N)^*(P_z|_N)$ and $\|P_z|_N\|=\delta(x,z)$, we have
\[
 \|G(z)-G(z')\|\le6\theta|z-z'|,\qquad z,z'\in Z^*.
\]
The second bound follows by subtracting the identities
$G(z)X(z)=b-\beta$ and $G(z')X(z')=b'-\beta$.

Set $s=8h$ and consider the map
\[
 \Phi(z,u)=\big(z+sX(z),\sqrt{1+s}\,u\big).
\]
Write $(z',u')=\Phi(z,u)$ and use primes for the corresponding
values of $X,F$ and $R$. We claim that, whenever $z,z'\in Z^*$,
\[
 R'\ge(1+s)R\qquad\text{if }R'\le1.
\]
Indeed, since $X\in N$, we have $b'=b+sX$. If $R'\le1$, then
$\sqrt{F'}\le1$ and
\[
 F+s|X|^2
 =\langle b'-\beta,X\rangle
   =\langle P_{z'}X',P_{z'}X\rangle
 \le \sqrt{F'F}+s|X|\,|Q_zX|.
\]
For the last inequality we wrote $X=P_zX+Q_zX$ and used
$\|P_{z'}Q_z\|\le\|P_{z'}-P_z\|\le s|X|$. Since
\[
 2|X|\,|Q_zX|\le |X|^2+|Q_zX|^2=2|X|^2-F,
\]
it follows that
\begin{equation}\label{eq:shell-growth}
 F+s|X|^2\le\frac{F'+F}{2}+s|X|^2-\frac{sF}{2}.
\end{equation}
Thus $F'\ge(1+s)F$. Together with $|u'|^2=(1+s)|u|^2$,
this proves the claim.

As long as the centers stay in $Z^*$, every positive iterate
of a point of $D$ has $R>1$. Otherwise, starting at an iterate
with $R\le1$ and applying the claim backwards, we would obtain
$R\le(1+s)^{-1}$ at the initial point. This contradicts $R\in J_h$,
since $(1+8h)(1-2h)^2>1$ for $0<h\le1/8$.

Choose $c_\kappa>0$ sufficiently small and set
\[
 M=\left\lfloor\frac{c_\kappa\rho\theta}{s}\right\rfloor.
\]
For $(z,u)\in D$, write $(z_j,u_j)=\Phi^j(z,u)$. By induction,
for $0\le j\le M$ we have
\[
 |z_j-z|\le C_\kappa js/\theta\le C_\kappa c_\kappa\rho\le\kappa\rho/2,\qquad
 |u_j|\le(1+s)^{j/2}\le e^{js/2}\le2.
\]
In particular, by the choice of $c_\kappa$ all the $z_j$ lie in
$Z^*$. If $M\ge1$, the Lipschitz bound for $X$ gives
\[
 |\Phi(z,u)-\Phi(\tilde z,\tilde u)|
 \ge(1-C_\kappa s/\theta^2)|(z,u)-(\tilde z,\tilde u)|
\]
for $z,\tilde z\in Z^*$. Since $Ms/\theta^2\le c_\kappa\rho/\theta
\le c_\kappa$, the lower bound for the ratio of distances under
$\Phi^j$ is at least
\[
 (1-C_\kappa s/\theta^2)^j\ge1-C_\kappa js/\theta^2\ge1/2.
\]
It follows that $|\Phi^j(D)|\gtrsim |D|$. Moreover, injectivity
and the fact that no point of $D$ returns to $D$ show that the sets
$D,\Phi(D),\ldots,\Phi^M(D)$ are pairwise disjoint. All of them
lie in $Z^*\times\overline{B(0,2)}$. Consequently,
\begin{equation}\label{eq:shell-count}
 \frac{\rho\theta}{h}|D|\lesssim_\kappa(M+1)|D|
 \lesssim |Z^*|\lesssim\theta^d\Lambda_\rho(E).
\end{equation}
Substituting this estimate into the bound for $K_\zeta$ and using
$\int_N\psi(\beta)\,d\beta=1$ proves \eqref{outer:row}.

\smallskip\noindent
\emph{Summation.}
Partition the space of slopes $\R^{d\times m}$ into half-open
cubes of side length $\ell=\sqrt h/(16\sqrt{md})$. For each cube
$C$ set $E_C=\{x\in E:U_x\in C\}$. If $x,z\in E_C$, then
by \eqref{outer:frames},
\[
 \|P_x-P_z\|\le\|U_x-U_z\|\le\sqrt{md}\,\ell=\sqrt h/16.
\]
Thus \eqref{outer:smallchart} applies to every nonempty $E_C$,
with $P_*$ equal to any one of the projections on $E_C$.

We write $C\sim C'$ if the distance between $C$ and $C'$ in the
maximum norm on the matrix entries is less than $2K\rho$. Since
$\rho\ge\sqrt h$, each $C$ has at most $C_K(\rho/\sqrt h)^{md}$
such neighbors. Let $g\in L^2(E)$ be nonnegative and set
$g_C=g\one_{E_C}$. We write
\[
 \|T^*g\|_2^2=\sum_{C,C'}\langle T^*g_C,T^*g_{C'}\rangle.
\]
By Cauchy--Schwarz, the sum over neighboring cubes is at most
\[
 \begin{aligned}
 \frac12\sum_{C\sim C'}\big(\|T^*g_C\|_2^2+\|T^*g_{C'}\|_2^2\big)
 &\lesssim_K\left(\frac{\rho}{\sqrt h}\right)^{md}
                   \sum_C\|T^*g_C\|_2^2\\
 &\lesssim_{\kappa,K}\left(\frac{\rho}{\sqrt h}\right)^{md}
 h^\alpha\min\{h,\Lambda_\rho(E)\}\|g\|_2^2.
 \end{aligned}
\]
Here we used \eqref{outer:smallchart} by duality and the fact that
the sets $E_C$ are disjoint.

If $C\not\sim C'$, $x\in E_C$ and $z\in E_{C'}$, then some entry of
$U_x-U_z$ has absolute value at least $2K\rho$. Hence
\[
 \delta(x,z)\ge\tfrac12\|U_x-U_z\|\ge K\rho,
 \qquad \eta(x,z)\ge\kappa\delta(x,z)
\]
by \eqref{outer:frames} and the second transversality assumption.
Set $\mathcal D_{\mathrm{off}}=\bigcup_{C\not\sim C'} E_C\times E_{C'}$.
For each fixed $x$, divide the integral in $z$ over $(x,z)\in\mathcal D_{\mathrm{off}}$
according to $\theta\le\delta(x,z)<2\theta$, where $\theta=2^j\rho$
and $j\ge0$. Since $\eta(x,z)\ge\kappa\theta$ on each such set,
\eqref{outer:row} gives
\[
 \int_{\{z:(x,z)\in\mathcal D_{\mathrm{off}}\}}K_\zeta(x,z)\,dz
 \lesssim_\kappa\sum_{\substack{j\ge0\\2^j\rho\le1}}
 \frac{h}{2^j\rho^2}\Lambda_\rho(E)
 \lesssim_\kappa\frac h{\rho^2}\Lambda_\rho(E).
\]
By symmetry the same estimate holds with $x$ and $z$ interchanged.
Schur's test and passage to the limit as $\zeta\downarrow0$ yield
\[
 \sum_{C\not\sim C'}\langle T^*g_C,T^*g_{C'}\rangle
 =\lim_{\zeta\downarrow0}\iint_{\mathcal D_{\mathrm{off}}}
 K_\zeta(x,z)g(x)g(z)\,dx\,dz
 \lesssim_\kappa \frac h{\rho^2}\Lambda_\rho(E)\|g\|_2^2.
\]
Combining the two estimates and using $|T^*g|\le T^*|g|$ for
arbitrary $g\in L^2(E)$, we obtain \eqref{outer:local-shell}
by duality.
\end{proof}

\begin{proof}[Proof of Proposition~\ref{outer:transverse}]
Set $\tau=1/(2md+4)$ and choose $\rho$ dyadic with
$h^{1/2-\tau}\le\rho<2h^{1/2-\tau}$. Since \eqref{outer:pair}
holds for all $x,z\in E$ and $E$ lies in a unit cube, we may use
\eqref{outer:local-shell} with $K=1$, $\alpha=0$ and
$\Lambda_\rho(E)\lesssim1$. Thus
\[
 \|\one_E T_h\|_{2\to2}^2
 \lesssim_\kappa
 \left(\frac{\rho}{\sqrt h}\right)^{md}h+\frac h{\rho^2}
 \lesssim_\kappa h^{1-md\tau}+h^{2\tau}
 \lesssim_\kappa h^{2\tau}.
\]
The norms are summable over dyadic $h\le1/8$ since $\tau>0$.

Since the intervals $I_h$ cover $[3/4,1)$, it remains to consider
$|v|\le3/4$. Use the same finite collection of small charts as in
the proof of \eqref{outer:smallchart} for $h=1/8$. On each chart
$F$, write $v=t+B_xt$. Recall that $D_e=\partial_e B_x$ for
$e\in N_*$. Since $|t|\le|v|\le3/4$, applying
\eqref{eq:chart-slope-derivative} with $h=1/8$ gives
\[
 |D_e t|\le(1+1/512)|e|\,|t|\le\tfrac45|e|.
\]
As before, $\Phi_t$ is injective on $F$ and its Jacobian is at
least $5^{-d}$. Minkowski's inequality and the change of variables
$y=\Phi_t(x)$ give
\[
 \left\|\one_F(x)\int_{\substack{v\in W_x\\|v|\le3/4}}
 |f(x+v)|\,dv\right\|_2
 \lesssim\int_{\substack{t\in W_*\\|t|\le3/4}}
 \|\one_F(f\circ\Phi_t)\|_2\,dt
 \lesssim\|f\|_2.
\]
Combining these bounds, summing over the charts and unit cubes,
and undoing the dilation proves Proposition~\ref{outer:transverse}.
\end{proof}

\begin{proof}[Proof of Proposition~\ref{outer:chart} for $k=0$]
Since $V$ is constant, $U(x)-U(z)=S(x)-S(z)\in\Sspace$ for all
$x,z\in E$. By \eqref{eq:free} and \eqref{outer:frames},
\begin{equation}\label{eq:chart-angle}
 \eta(x,z)\ge\tfrac12\smin(U(x)-U(z))
 \ge\tfrac{\lambda}{2}\|U(x)-U(z)\|
 \ge\tfrac{\lambda}{2}\delta(x,z).
\end{equation}
Thus Proposition~\ref{outer:transverse} applies with $\kappa=\lambda/2$.
\end{proof}

\begin{remark}[Sharpness for intrinsic disks]\label{outer:sharpness}
The examples below show that $\eps L_W\le1$ is sharp even under
\eqref{outer:pair}. For $\eps L_W>1$, the average $A_\eps^W F$ can
be infinite on a set of positive measure for some nonnegative
$F\in L^2$, so even the weak type $(2,2)$ inequality fails.

We extend Long's example from Remark~\ref{rem:planar-sharp}
(see also \cite[Section 7.2]{Long}).
For $\K\in\{\R,\C,\Quat\}$ write $s=\dim_\R\K$. For $y=(a,b)\in\K^2$
let
\[
 v(y)=(a+(1-\operatorname{Re}a)_+,b),\qquad \ell_y=v(y)\K .
\]
The map $v$ is nearest point projection onto a half-space. Since
$|v|\ge1$, normalization projects $v$ onto the closed unit ball.
Both maps are nonexpansive. For unit columns $u,u'$,
$\|P_{u\K}-P_{u'\K}\|\le|u-u'|$ since $|uq-u'q|=|u-u'|$ whenever
$q\in\K$ and $|q|=1$.
For $y=0$, $y'=(0,t)$ with $t$ real the projection distance is
$|t|/\sqrt{1+t^2}$. Letting $t\to0$ shows that the projection onto
$\ell_y$ and the unit field $v/|v|$ both have Lipschitz constant one.

Write $w$ for the coordinates after $y$. In the two families we take
\[
 \begin{array}{lll}
 \K^n=\K^2\oplus\K^{n-2},& W_{(y,w)}=\ell_y\oplus\K^{n-2},& n\ge2,\\
 \R^{m+d}=(\R^2)^d\oplus\R^{m-d},&
 W_{(y,w)}=\ell_y^{\oplus d}\oplus\R^{m-d},&\K=\R,\ m\ge d.
 \end{array}
\]
Both have $L_W=1$ by the direct sum formula for projections.
In the second family all $d$ lines depend on the first planar
coordinate $y$. By interchanging axes in all factors at once when
necessary, we obtain two charts with slopes
$r[I_d\ \,0]$, $|r|\le1$, so $k=0$ and \eqref{eq:free} holds with
$\lambda=1$ on the span of $[I_d\ \,0]$.

For $\eps>1$ take $F(y,w)=1/(|y|^s\log(1/|y|))$ on
$0<|y|<e^{-1}$, $|w|<2\eps$, and zero elsewhere.
In the $2s$ real coordinates of $y$, the radial integral for
$\|F\|_2^2$ is a constant times
$\int_0^{e^{-1}}dr/(r\log^2(1/r))<\infty$. If $\operatorname{Re}a>1$,
$|y|<\eps$ and $|w|<\eps$, then $v(y)=y$ and the disk contains
a product of a neighborhood of $0$ in $y\K$ and a relative
neighborhood of $w$ in the remaining directions. Integrating over
the first factor gives $\int_0^{r_0}dr/(r\log(1/r))=\infty$ for
some $0<r_0<e^{-1}$. Thus $A_\eps^W F=\infty$ on a set of positive
measure. Dilation gives the examples for all $L_W>0$ and
$\eps>1/L_W$.
\end{remark}

\subsection{The largest disk for a varying horizontal parameter}
\label{sec:outer-parameter}

\begin{proof}[Proof of Proposition~\ref{outer:chart} for $k\ge1$]
As before, replacing $W_x$ by $W_{\eps x}$ and $E$ by $\eps^{-1}E$,
we may assume that the radius is one and $\Lip(P)\le1$.
Write $x=(a_x,b_x)$ in the original graph coordinates, let
$Hx=a_x$ and set $p(a)=\pi(\eps a)$. After dilation the slope on
$E$ takes the form
\[
 U(x)=V(p(a_x))+S(x),\qquad S(x)\in\Sspace,
\]
where we continue to use $S$ for the rescaled function.
We may assume that $|E|>0$.

We first show that for almost every $x\in E$ and all $z\in E$
sufficiently close to $x$,
\begin{equation}\label{outer:local-pair}
 |p(a_x)-p(a_z)|\lesssim\|U(x)-U(z)\|\le2|x-z|,
 \qquad \eta(x,z)\gtrsim\delta(x,z).
\end{equation}
By \eqref{eq:marked-union}, $A_s$ is the union of the marked
cubes of side length $s$. These cubes satisfy the Carleson packing
condition by Proposition~\ref{prop:codes}. For this family
$\mathcal F$, \eqref{eq:family-union} gives $B_s=A_s$.
Thus \eqref{eq:lift} gives, for every unit cube $I\subset\R^m$,
\begin{equation}\label{eq:marked-finite}
 \sum_{s\le1}|I\cap\pi^{-1}(A_s)|\lesssim|I|.
\end{equation}
It follows that $\pi(a)$ belongs to only finitely many $A_s$,
$s\le1$, for almost every $a\in\R^m$. By dilation and Fubini's
theorem, the same is true of $p(a_x)$ for almost every $x\in E$.

Fix such an $x$. If $p(a_x)\ne p(a_z)$, choose the dyadic number
$s$ such that
\[
 s/2<|p(a_x)-p(a_z)|\le s.
\]
Since $p$ is continuous, $p(a_x)\notin A_s$ whenever $z$ is
sufficiently close to $x$. Applying \eqref{eq:ret} with
$u=p(a_x)$, $v=p(a_z)$ and $T=S(z)-S(x)$, we obtain
\[
 |p(a_x)-p(a_z)|\lesssim\smin(U(z)-U(x)),\qquad
 \|U(z)-U(x)\|\lesssim\smin(U(z)-U(x)).
\]
If $p(a_x)=p(a_z)$, the second inequality follows from
\eqref{eq:free}. In either case, \eqref{outer:local-pair} follows
from \eqref{outer:frames} and $\Lip(P)\le1$.

We next show that $\Lip(p)\lesssim1$ uniformly in $\eps$.
Choose a density point $x$ of $E$ satisfying \eqref{outer:local-pair}.
Let $I\times J$ be the cube of side length $r$ centered at $x$ in
$\R^m\times\R^d$. For all sufficiently small $r$,
\eqref{outer:local-pair} gives
\[
 p\big(H(E\cap(I\times J))\big)\subset B(p(a_x),Cr).
\]
Writing $B=B(p(a_x),Cr)$ and applying \eqref{eq:ainfty} to the cube
$\eps I$ and the map $\pi$, we obtain
\[
 1\lesssim\frac{|E\cap(I\times J)|}{|I|\,|J|}
 \le\frac{|I\cap p^{-1}(B)|}{|I|}
 =\frac{|\eps I\cap\pi^{-1}(B)|}{|\eps I|}
 \lesssim\left(\frac{|B|_k}{(\eps r)^k}\right)^\gamma
 \lesssim\eps^{-k\gamma}.
\]
Since $k\ge1$, we have $\eps\lesssim1$, and consequently
$\Lip(p)=\eps\Lip(\pi)\lesssim1$.

We now restrict $E$ to a unit cube and choose $h,\tau,\rho$ as in
the proof of Proposition~\ref{outer:transverse}. For each dyadic
cube $I\subset\R^k$ of side length $\rho$, set
\[
 E_I=\{x\in E:p(a_x)\in I\}.
\]
We claim that
\begin{equation}\label{outer:horizontal-sum}
 \sum_{\ell_I=\rho}\Lambda_\rho(E_I)\lesssim1 .
\end{equation}
Indeed, since $\Lip(p)\lesssim1$,
\[
 \dist(a,HE_I)\le\rho\quad\Longrightarrow\quad
 \dist(p(a),I)\lesssim\rho.
\]
For fixed $a$, only boundedly many dyadic cubes $I$ of side
length $\rho$ satisfy this inequality. All the $\rho$-neighborhoods
of $HE_I$ lie in a fixed enlargement of the horizontal unit cube.
Integrating the count in $a$ gives \eqref{outer:horizontal-sum}.

For each $E_I$, the first transversality assumption in
\eqref{outer:local-shell} follows from \eqref{outer:local-pair}
with some $\kappa_0>0$ independent of $I$ and $h$. For the second,
let $x,z\in E_I$. Since $p(a_x),p(a_z)\in I$, \eqref{eq:onegrid}
gives $\|V(p(a_x))-V(p(a_z))\|\le D_0\rho$. Thus
\[
 \begin{aligned}
 2\eta(x,z)&\ge\smin(U(x)-U(z))\\
 &\ge\smin(S(x)-S(z))-D_0\rho\\
 &\ge\lambda\|S(x)-S(z)\|-D_0\rho\\
 &\ge\lambda\delta(x,z)-(1+\lambda)D_0\rho.
 \end{aligned}
\]
Here we used \eqref{outer:frames}, \eqref{eq:free} and
$\|S(x)-S(z)\|\ge\|U(x)-U(z)\|-D_0\rho$. Choose
$K\ge\max\{1,2(1+\lambda)D_0/\lambda\}$. If $\delta(x,z)\ge K\rho$,
then $\eta(x,z)\ge(\lambda/4)\delta(x,z)$. Both assumptions
therefore hold with $\kappa=\min\{\kappa_0,\lambda/4\}$.

To take $\alpha=1/2$ in \eqref{outer:local-shell}, it remains
to consider $m=d$. Since $k\ge1$, \eqref{eq:bigproj} gives
$\dim\Sspace\le m-k<d$. For fixed $a$,
\[
 U(a,b)-U(a,b')=S(a,b)-S(a,b')\in\Sspace
 \quad\text{whenever }(a,b),(a,b')\in E.
\]
As in Subsection~\ref{sec:fullrange}, differentiation at density
points of the vertical sections of $E$ gives
$D_bU(x)(\R^d)\subset\Sspace$ for almost every $x\in E$.
Since $\dim\Sspace<d$, the kernel of $D_bU(x)$ contains a unit
vector $\xi_0$. The projection $P_x$ depends smoothly on $U(x)$,
so $(\partial_{\xi_0}P)(x)=0$.

The sets $E_I$ are pairwise disjoint. Applying
\eqref{outer:local-shell} to each $E_I$ with $\alpha=1/2$ and
using \eqref{outer:horizontal-sum}, we obtain
\[
 \|\one_E T_h\|_{2\to2}^2
 \le\sum_{\ell_I=\rho}\|\one_{E_I}T_h\|_{2\to2}^2
 \lesssim
 \left[\left(\frac{\rho}{\sqrt h}\right)^{md}h^{1/2}
       +\frac h{\rho^2}\right]\sum_{\ell_I=\rho}\Lambda_\rho(E_I)
 \lesssim h^{1/2-md\tau}+h^{2\tau}\lesssim h^{2\tau},
\]
where $1/2-md\tau=2\tau$ by our choice of $\tau$.

We sum over dyadic $h\le1/8$ and estimate the integral over
$|v|\le3/4$ as in the proof of Proposition~\ref{outer:transverse}.
This proves the bound on each unit cube. The $1$-neighborhoods
of these cubes have bounded overlap, so we can sum the squared
bounds over the cubes. Undoing the dilation gives
\begin{equation}\label{eq:disk-final}
 \|\one_E A_\eps^W(|f|)\|_2\lesssim\|f\|_2.
\end{equation}
This completes the proof of Proposition~\ref{outer:chart}.
\end{proof}

\subsection*{Declaration of AI Assistance}
The authors shared their ideas with OpenAI’s ChatGPT-Astra and used it to develop parts of the mathematical arguments, investigate potential counterexamples, and revise the exposition. The authors have independently verified all arguments and results presented in this paper and take full responsibility for its mathematical content.

\subsection*{Acknowledgments}
  Li was partially supported by NSF Grant 2350101.

\end{document}